\documentclass[12pt]{article}
\usepackage{amsmath}
\usepackage{graphicx}
\usepackage{enumerate}
\usepackage{url}

\usepackage[a4paper, lmargin=2.7cm, rmargin=2.5cm, bottom=2.5cm, top=2.3cm]{geometry}
\usepackage{amsmath, amsthm, amssymb}
\usepackage{graphicx}
\graphicspath{{figures/}{sections/01-intro/figures/}{sections/02-assumptions/figures/}{sections/03-cluster-size/figures/}{sections/04-manifold/figures/}{sections/05-extensions/figures/}{sections/06-proofs/figures/}{sections/07-appendix/figures/}}
\usepackage[round]{natbib}
\usepackage{float}

\usepackage{setspace} %

\usepackage{subcaption}
\newtheorem{theorem}{Theorem}[section]
\newtheorem{lemma}[theorem]{Lemma}
\newtheorem{remark}[theorem]{Remark}
\newtheorem{corollary}[theorem]{Corollary}
\newtheorem{proposition}[theorem]{Proposition}

\theoremstyle{definition}

\newtheorem{definition}[theorem]{Definition}

\usepackage{xcolor}

\usepackage[hidelinks]{hyperref}

\usepackage{letltxmacro}
\LetLtxMacro{\mdots}{\dotsm}

\newcommand{\mybar}[1]{\makebox[0pt]{$\phantom{#1}\overline{\phantom{#1}}$}#1}

\let\originalleft\left
\let\originalright\right
\renewcommand{\left}{\mathopen{}\mathclose\bgroup\originalleft}
\renewcommand{\right}{\aftergroup\egroup\originalright}

\newcommand{\var}{\text{var}}
\newcommand{\cov}{{\rm cov}}

\renewcommand{\dotsm}{1,\dots,m}

\newcommand{\conv}{\longrightarrow}

\usepackage{tabstackengine}
\setstackEOL{;}%
\setstackTAB{.}%
\setstacktabbedgap{1ex}%
\setstackgap{L}{1.0\normalbaselineskip}%

\let\pmatrix\parenMatrixstack

\allowdisplaybreaks
\usepackage{enumitem}
\usepackage{dsfont}

\newlist{todo}{itemize}{2}
\setlist[todo]{label=$\square$}
\usepackage{pifont}

\title{The asymptotic distribution of the size of a superthreshold cluster in a non-stationary Gaussian random field}
\author{Samuel Davenport}
\date{1 December 2026}

\begin{document}

\maketitle

\begin{abstract}
Let $ Y $ be a mean-zero, unit-variance $ D $-dimensional $ C^3 $ Gaussian random field on a domain $ S\subset \mathbb{R}^D $ for some $ D \in \mathbb{N}$. Given $ t_0 \in \text{int}(S) $ at which $Y$ is locally non-degenerate and a cluster defining threshold $ u \in \mathbb{R}$, let $ \lambda(c_u(t_0)) $ be the extent of the component of the excursion set of $ Y $ above $ u $ that contains $ t_0 $ and let $  v(c_u(t_0)) $ be its volume. We show, that conditional on $ Y $ having a maximum at $ t_0 $ with height greater than $ u $, the horizontal window distributions of $ u^2 \lambda(c_u(t_0))^{2/D} $ and $ u^{\frac{2(D+1)}{D+2}} v(c_u(t_0))^{\frac{2}{D+2}} $ both converge to an exponential distribution as $ u \rightarrow \infty $. This extends results due to \cite{Nosko1988} to non-stationary Gaussian random fields. We then further extend these results to Riemannian manifolds. \\
\textit{Keywords:} Random Field Theory, cluster inference, non-stationarity. 
\end{abstract}

\section{Introduction}

\onehalfspacing
The asymptotic distribution of the extent of a cluster of a random field above a threshold has a wide range of applications and in particular has been used to perform clustersize inference in neuroimaging via a framework set up in \cite{Friston1994}. Up until now this distribution has only been known for stationary random fields. While \cite{Friston1994}'s inference framework has been validated for isotropic Gaussian random fields \citep{Hayasaka2003}, recent work \citep{Eklund2016} has called into question stationarity assumptions in neuroimaging data. \cite{Eklund2016} tested the performance of clustersize inference using resting state fMRI data and showed that the failure of stationarity (and other) assumptions \citep[see e.g.][]{Davenport2023conv} was the cause of highly inflated clusterwise false positive rates. As such it is of great interest to obtain the distribution of the size of a cluster above a threshold under non-stationarity. 	

Existing approaches to provide a clustersize distributions in non-stationary random fields \citep{Hayasaka2004, Worsley1999b} rely on deforming space to stationarity. While these approaches help to account for local non-stationarity, they do not provide rigorous theoretical results (based on horizontal windowing (HW) conditioning) and instead rely on heuristics to obtain approximate clustersize distributions. %

The original results for the asymptotic distribution of the size of a cluster above a threshold date back to \cite{Nosko1969}. Under stationarity he stated results showing that the powers of the cluster size above a threshold for Gaussian random fields are asymptotically exponential. This was formalized in \cite{Wilson1982}, \cite{Wilson1988} and \cite{Nosko1988} and extended by \cite{Aronowich1986} to 1D $ \chi^2 $ random fields and then by \cite{Cau1999} to multidimensional $\chi^2, t $ and $ f $-fields. Crucially all of these results strongly rely on the assumption of stationarity. See \cite{Adler2010} and \cite{Adler1981} for an overview of this theory. %

Recently, under minimal assumptions, \cite{Cheng2015} obtained the asymptotic distribution of the supra-threshold height of a peak of a non-stationary Gaussian field conditional on observing that peak at a given location. Their work extended peak-height results, due to \cite{Nosko1969} and \cite{Belyaev1967} (see also \cite{Adler1981} Chapter 6.8), which were originally derived under stationarity and ergodicity assumptions. 

In this paper we extend the cluster size results of \cite{Nosko1969}, \cite{Nosko1988} and \cite{Wilson1988} to non-stationary Gaussian fields. Our approach will be to establish a functional limit theorem which shows that the field around a high maximum takes the shape of an elliptic paraboloid. We will then combine this result with the asymptotics of \cite{Cheng2015} to obtain an asymptotic distribution for the size of a cluster as the cluster defining threshold goes to infinity.  %

This paper is laid out as follows. In Section \ref{S:deriv2} we set out the assumptions that we will require. We then introduce the notion of HW distributions which are needed for conditioning on events that have zero probability. We show that the height distribution of a peak in a Gaussian random field above a threshold is asymptotically exponential and that HW-conditional on observing a peak above a threshold $ u $ we have convergence of the first and second derivative as $ u \rightarrow \infty$. Section \ref{S:Gform} proves an asymptotic functional limit theorem regarding the field around a peak and proves asymptotic results for the size and volume of a super-threshold cluster as the threshold goes to infinity. Section \ref{SS:manifold} extends these results to random fields on a $C^3$ Riemannian manifold. Section \ref{SCE:proofs} contains the proofs. Appendix \ref{SS:extraHW} shows that the results do not depend on the shape of the sets that are used to define the HW distributions. 

The majority of this work was completed during the author's PhD (See Chapter 4 of \citep{DavenportThesis})in 2019-2020. And the author is particularly grateful to Thomas Nichols for inspiring the project and to Keith Worsley.

\section{Assumptions and HW distributions}\label{S:deriv2}
\subsection{Assumptions}
Let $ Y:S \rightarrow \mathbb{R} $ to be a mean-zero, unit variance real Gaussian random field on a probability space $ \mathcal{P} = (\Omega, \mathcal{F}, \mathbb{P}) $ with bounded domain $ S \subset \mathbb{R}^D $ with non-empty interior, for some dimension $ D \in \mathbb{N} $, where $ \mathbb{N} $ denotes the set of positive integers. Let $ \text{int}(S) $ denote the interior of $ S  $ and note that since $ S $ is bounded, $ \text{diam}(S) := \sup_{s,t \in S} \left\lVert s -t  \right\rVert < \infty$. We assume throughout that the probability space $\mathcal{P}$ is complete. This ensures, by the measurable projection theorem, that the events which we consider (such as the event that $Y$ has a local maximum within a given Borel set) are measurable. We will assume that $Y$ is almost surely at least $C^2$ and for $ t \in S $ let
\begin{align*}
\nabla_i Y(t) &:= \frac{\partial Y(t)}{\partial t_i} \text{ for } 1 \leq i \leq D \text{ and } \nabla Y(t) =  \nabla|_t Y = (\nabla_1 Y(t), \dots,  \nabla_D Y(t),\\
\nabla^2_{ij} Y(t)  &:= \frac{\partial^2 Y(t)}{\partial t_i t_j} \text{ for } 1 \leq i,j \leq D \text{ and } \nabla^2 Y(t) = (\nabla^2 Y_{ij}(t))_{1\leq i,j \leq D}.
\end{align*}
When we additionally assume that $Y$ is three times differentiable we shall write 
\begin{align*}
	 \nabla_{ijk} Y(t)  := \frac{\partial^3 Y(t)}{\partial t_i t_j t_k} \text{ for } 1 \leq i,j,k \leq D.
\end{align*}
For $ t \in S $ and $ r > 0 $ where for $ r > 0 $, $ B_{r}(t) = \lbrace t \in S: ||t - t_0|| < r \rbrace$ is the $D$-dimensional open ball centred $t$ and write $ \mybar{B}_r(t) $ to denote its closure. We shall moreover let $ \Lambda(t) = \cov(\nabla^T Y(t)) $ and take $\kappa(t) = \det(\Lambda(t))^{1/2}$ for all $t \in S$. We will also require the following generalization of $C^2$ differentiability.
\begin{definition}\label{def:c2plus}
	We say that a random field $f:S \rightarrow \mathbb{R}$ is $C^{2+}$ if 
	$f$ is almost surely $C^2$ on $S$ and for any \( t_0 \in \text{int}(S) \), there exist positive constants \( L \), \( \eta \) and \( \delta \) such that
	$$
	\mathbb{E} ( \nabla^2_{ij}f(t) - \nabla^2_{ij}f(s) )^2 \leq L ||t - s||^{\eta}, \quad \forall t,s \in B_{\delta}(t_0), \quad i,j = 1, \dots, D.
	$$
\end{definition}
Note that $f$ being $C^3$ implies that $f$ is $C^{2+}$ - \cite{Cheng2015} remarked that this was the case under the additional requirement that $S$ was compact however we are able to avoid this condition by requiring $t_0$ to lie within the interior of $S$ in the definition. In what follows we shall say that a random field $Y$ is a $C^3$ random field if $Y$ has sample paths which are almost surely $C^3$ differentiable. In order to establish our results we shall additionally require local non-degeneracy of the field and its derivatives, a notion which we formalize in the following definition. 
\begin{definition}\label{ass:tame}
	(Local non-degeneracy) We define $Y$ to be \textit{locally non-degenerate} at $t_0 \in \text{int}(S)$ if there exists $\gamma > 0$ such that for every $ s, t \in B_\gamma(t_0) $ with $ s \not= t $, the Gaussian random vector
	\begin{equation}\label{eq:eq}
		(Y(s), \nabla Y(s), Y_{jk}(s), Y(t), \nabla Y(t), Y_{jk}(t), 1 \leq j \leq k \leq D)
	\end{equation}
	is non-degenerate in the sense that the joint covariance matrix is positive definite.
\end{definition}
Note that local non-degeneracy is weaker than the global non-degeneracy assumption of \cite{Cheng2015}, their condition (C2), which instead requires non-degeneracy of \eqref{eq:eq} to hold for all $s, t \in S$ for which $s \not= t$. The local version presented here is in fact sufficient because non-degeneracy is only necessary in the immediate vicinity of potential maxima.

\subsection{HW distributions}\label{SS:HW}
The event that $ Y $ has a local maximum at a point $ t_0 \in \text{int}(S)$ can be written as  
\begin{equation}\label{eq:lm}
\mathcal{M}(t_0, Y) := \left\lbrace \nabla Y(t_0) = 0 \text{ and } \nabla^2 Y(t_0) \prec 0 \right\rbrace 
\end{equation}
This event has probability zero and so in order to condition on it we will rely on HW (horizontal window) distributions as in \cite{Cau1999} and \cite{Cheng2015}. See \cite{Kac1959} for a discussion of the motivation behind using horizontal as opposed to vertical windowing. These have previously in the literature almost exclusively been defined under stationarity. \cite{Cheng2015a} introduced a non-stationary version of these distributions which we extend here. 

In particular given $ u \in \mathbb{R} $ we will want to condition on observing a maximum above a threshold $ u $ at $ t_0 $: conditioning on the event
\begin{equation*}
\mathcal{M}_u(t_0, Y) := \mathcal{M}(t_0, Y) \cap \left\lbrace Y(t_0) > u \right\rbrace.
\end{equation*}
In order to do so, for $ T \subset S $ let 
\begin{equation*}
\mathcal{M}(T, Y) := \bigcup_{t \in T} \mathcal{M}(t, Y).
\end{equation*}
In what follows (except in Section \ref{SS:manifold} where it becomes necessary) we shall take the dependence on $Y$ to be implicit for convenience and write $\mathcal{M}(t_0) := \mathcal{M}(t_0, Y), \mathcal{M}_u(t_0) :=  \mathcal{M}_u(t_0, Y)$ and $\mathcal{M}(T) := \mathcal{M}(T, Y) $. 
\begin{definition}\label{def:HW}
	(HW conditional probability) Given $ A \in \mathcal{F} $, we define the probability of $ A $ HW-conditional on $ \mathcal{M}_u(t_0) $ to be 
	\begin{align*}
		\mathbb{P}\left( A \, || \, \mathcal{M}_u(t_0) \right) :&= \limsup_{r\rightarrow 0} \mathbb{P}\left( A \, | \, \mathcal{M}(B_r(t_0)), Y(t_0) > u  \right)\\
		&=\limsup_{r\rightarrow 0}  \frac{\mathbb{P}\left( A \cap \mathcal{M}(B_r(t_0)), Y(t_0) > u \right)}{\mathbb{P}\left(\mathcal{M}(B_r(t_0)), Y(t_0) > u\right)}.
	\end{align*}
\end{definition}
As we establish in Lemma \ref{lem:P} the functional $\mathbb{P}\left( \cdot \, || \, \mathcal{M}_u(t_0) \right)$ is a monotone, finitely sub-additive set function with total mass 1 which is well defined for all $A \in \mathcal{F}$.  Note that we use lim sup in Definition \ref{def:HW} rather than the limit (as in \cite{Cheng2015}) as the limit is not always guaranteed to be defined and so the functional based solely on the limit would not assign HW probabilities to all events. We will also make use of the $\liminf$ probability which we write as
	\begin{equation*}
			\mathbb{P}_{\inf}\left( A \, || \, \mathcal{M}_u(t_0) \right) := \liminf_{r\rightarrow 0} \mathbb{P}\left( A \, | \, \mathcal{M}(B_r(t_0)), Y(t_0) > u  \right)
	\end{equation*}
The two are linked and allow us to characterize complementary probabilities.
\begin{lemma}\label{lem:compchar}
	Let $A, B \in \mathcal{F}$ be events. Then the following hold.
	\begin{enumerate}
		\setlength{\itemsep}{0pt}\setlength{\parsep}{0pt}
		\item (Complements) The two HW probabilities are ordered and each determines the other:
		\begin{align*}
			\mathbb{P}_{\inf}\left( A \, || \, \mathcal{M}_u(t_0) \right) &\leq \mathbb{P}\left( A \, || \, \mathcal{M}_u(t_0) \right),\\
			\mathbb{P}\left( A \, || \, \mathcal{M}_u(t_0) \right) &= 1 - \mathbb{P}_{\inf}\left( A^C \, || \, \mathcal{M}_u(t_0) \right),\\
			\mathbb{P}_{\inf}\left( A \, || \, \mathcal{M}_u(t_0) \right) &= 1 - \mathbb{P}\left( A^C \, || \, \mathcal{M}_u(t_0) \right).
		\end{align*}\par\vspace{-5pt}
		\item (Intersections) We have
		\begin{align*}
			\mathbb{P}\left( A\cap B \, || \, \mathcal{M}_u(t_0) \right) &\geq \mathbb{P}\left( A \, || \, \mathcal{M}_u(t_0) \right) - \mathbb{P}\left( B^C \, || \, \mathcal{M}_u(t_0) \right),\\
			\mathbb{P}_{\inf}\left( A\cap B \, || \, \mathcal{M}_u(t_0) \right) &\geq \mathbb{P}_{\inf}\left( A \, || \, \mathcal{M}_u(t_0) \right) - \mathbb{P}\left( B^C \, || \, \mathcal{M}_u(t_0) \right).
		\end{align*}\par\vspace{-5pt}
		\item (Monotonicity) If $A \subseteq B$, then $\mathbb{P}_{\inf}\left( A \, || \, \mathcal{M}_u(t_0) \right) \leq \mathbb{P}_{\inf}\left( B \, || \, \mathcal{M}_u(t_0) \right).$
	\end{enumerate}
\end{lemma}
Let $ (V_u)_{u \in \mathbb{R}},V$ be a sequence of real random variables on $ (\Omega, \mathcal{F}, \mathbb{P}) $, then we say that $ V_u $ converges HW in probability to $ V $, HW-conditional on $ \mathcal{M}_u(t_0) $, and write $V_u \underset{hw}{\overset{\mathbb{P}}{\longrightarrow}} V$
(where $ t_0 $ is taken to be implicit) if for all $ \delta > 0 $, 
\begin{equation*}
\lim_{u \rightarrow \infty} \mathbb{P}\left(\left\lVert V_u -V \right\rVert > \delta \, || \, \mathcal{M}_u(t_0) \right) = 0.
\end{equation*}
We observe that
\begin{equation*}
\mathcal{M}(B_r(t_0)) = \left\lbrace \mu(B_r(t_0)) \geq 1 \right\rbrace .
\end{equation*}
where for $ T \subset S $, $ \mu(T) $ is the number of local maxima of $ Y $ that lie within $ T. $ In order to evaluate HW probabilities we will take advantage of the fact that on a small ball the number of local maxima that occur is zero or one with high probability. As a result the probability of at least one maximum occurring is close to the expected number of local maxima. The following lemma, which is a generalization of part of the proof of \cite{Cheng2015}'s Theorem 2.1, formalizes this. 
\begin{lemma}\label{lem:order}
	Suppose that $ Y $ is a mean-zero unit variance $C^{2+}$ Gaussian random field on $ S \subset \mathbb{R}^D $ which is locally non-degenerate at $t_0 \in \text{int}(S)$. Then, given $ A \in \mathcal{F}$, as $ r \rightarrow 0 $ we have
	\begin{equation*}
	\mathbb{E}\left[  \mu(B_r(t_0))1[A]\right] - \mathbb{P}\left(\mu(B_r(t_0)) \geq 1, A\right) =  o(r^{D}).
	\end{equation*}
\end{lemma}
This result will prove to be very useful in our context as the expected number of maxima is a well studied quantity and we can take advantage of results of \cite{Adler2007}, such as the Kac-Rice formula, in order to evaluate and bound quantities of the form $\mathbb{P}\left(\mu(B_r(t_0)) \geq 1, A\right) $. This will, in particular, allow us to calculate HW distributions. 

The proof of Lemma \ref{lem:order} is the key place where local non-degeneracy is required as it is a necessary condition for the application of Lemma 4.1 of \cite{Cheng2015} which provides the order for the factorial moment of the number of critical points within a small region. 
\begin{remark}\label{rmk:indep}
	(Invariance of HW-distributions on the shape of the decreasing open sets) Note that the definition of HW distributions used above implicitly takes the balls $B_r(t_0)$ to be defined as balls of the Euclidean metric of radius $r$. However Lemma \ref{lem:order} and the results in the following sections also hold for HW distributions defined in terms of any decreasing collection of open sets $V = (V_r(t_0))_{r \in \mathbb{R}^+}$ such that diam$(V_r(t_0)) \asymp r$ and vol$(V_r(t_0)) \asymp r^D$ as $r \rightarrow 0$ (i.e. vol$(V_r(t_0))$ is bounded above and below by constant multiples of $r^D$) and $\cap_{r \in \mathbb{R}^+} V_r(t_0) = t_0.$ We lay this out explicitly in Appendix \ref{SS:extraHW}. Since all of the results follow through we avoid any explicit dependence on the choice of sets in the following sections, however when it will be needed (e.g. in Section \ref{SS:manifold}) we can make this dependence explicit by writing $\mathbb{P}_{V}$ and $\mathbb{P}_{V, \inf}$.
\end{remark}

\subsection{HW convergence of the field and its derivatives}\label{SS:HW2}
At high thresholds the (scaled) distribution of the excess height of an excursion above the threshold is asymptotically exponential. This result is stated in \cite{Cheng2015} without a detailed explanation as a consequence of their Corollary 2.4. As this result will be key in what follows we make it precise in the following results. In order to show this we in fact need to obtain the following modification of the results of \cite{Cheng2015} (the crucial difference being that our statement allows $ w $ to depend on $ u $).
\begin{proposition}\label{prop:Chenggen}
	Suppose that $ Y $ is a mean-zero unit variance $C^{2+}$ Gaussian random field on $ S \subset \mathbb{R}^D $ which is locally non-degenerate at $t_0 \in \text{int}(S)$.  Then as $ u \rightarrow \infty $, given $ w = w(u) \geq 0, $
	\begin{equation*}
	\mathbb{P}\left( Y(t_0) > u + w \, || \, \mathcal{M}_u(t_0)\right) = \frac{(u+w)^{D-1}e^{-(u+w)^2/2}(1 + O((u+w)^{-2}))}{u^{D-1}e^{-u^2/2}(1 + O(u^{-2}))}.
	\end{equation*}
\end{proposition}
The proof is given in Section \ref{proof:Chenggen}. Using this proposition we can prove the following characterization of the (scaled) limiting excess height distribution.
\begin{proposition}\label{lem:expdist}
	Suppose that $ Y $ is a mean-zero unit variance $C^{2+}$ Gaussian random field on $ S \subset \mathbb{R}^D $ which is locally non-degenerate at $t_0 \in \text{int}(S)$.  Then given $ x \geq 0$,
	\begin{equation*}
	\lim_{u \rightarrow \infty} \mathbb{P}\left( u(Y(t_0)-u) > x \, || \, \mathcal{M}_u(t_0) \right) \conv e^{-x}.
	\end{equation*}
	Furthermore, as $u \rightarrow \infty$, $	u^{-1}Y(t_0) \underset{hw}{\overset{\mathbb{P}}{\longrightarrow}} 1.$
\end{proposition}
\begin{proof}
	By Proposition \ref{prop:Chenggen}, as $ u \rightarrow \infty $,
	\begin{align*}
	\mathbb{P}\left( u(Y(t_0)-u) > x \, ||\,  \mathcal{M}_u(t_0) \right) &= \mathbb{P}\left( Y(t_0) - u > x/u  \, ||\, \mathcal{M}_u(t_0)\right)\\
	&=\frac{\left( \frac{x}{u} + u \right)^{D-1}e^{-(u+x/u)^2/2}(1 + O((u+x/u)^{-2}))}{u^{D-1}e^{-u^2/2}(1 + O(u^{-2}))}\conv e^{-x}. 
	\end{align*}
	As such the first result follows. Moreover for each $ \delta > 0 $, as $ u \rightarrow \infty, $
	\begin{align*}
	\mathbb{P}\left( \frac{Y(t_0)}{u} > 1 + \delta \, \Big|\Big|\,  \mathcal{M}_u(t_0) \right) &= \frac{(\delta u+u)^{D-1}e^{-(\delta u+u)^2/2}(1+O((u+\delta u)^{-2}))}{u^{D-1}e^{-u^2/2}(1+O(u^{-2}))} \\
	&\sim (1+\delta)^{D-1} e^{-(\delta^2 u^2 + 2\delta u^2)/2} \conv 0.
	\end{align*}
	The second result then follows as $ Y(t_0) > u $ on the event $ \mathcal{M}_u(t_0) $.
\end{proof}
\begin{remark}\label{rmk:both}
	Propositions \ref{prop:Chenggen} and \ref{lem:expdist} generalize the peak height results of \cite{Nosko1969} in that stationarity is no longer required for them to be valid. As in \cite{Cheng2015} these results apply when using the limit rather than $\limsup$ in Definition \ref{def:HW} and so hold for both $\mathbb{P}$ and $\mathbb{P}_{\inf}$.  
\end{remark}
We will make use of this exponential distribution in Section \ref{S:Gform} when we bound components of the excursion set using inner and outer ellipsoids whose volumes are proportional to the scaled height. 

First however we need to investigate what the first and second derivatives are doing in the neighbourhood of the peak. To do so, given a symmetric matrix $A \in \mathbb{R}^{D\times D}$ write $\mathbf{vech}( A ) = (\, A_{11}, \ldots, A_{D1}, A_{22}, \ldots, A_{D2}, \ldots, A_{D-1D-1}, A_{DD-1}, A_{DD}\,)^T $ to denote it's half vectorization. Let $\Delta = \cov(\mathbf{vech}(\nabla^2 Y), \nabla^T Y) $ and $ \Omega = \cov(\mathbf{vech}(\nabla^2 Y)) $, both pointwise. Then for all $ t \in S, $ we have
	\begin{equation*}
	\pmatrix{Y(t);\nabla Y(t); 	\mathbf{vech}(\nabla^2 Y(t))} \sim N\left( 0, \pmatrix{1. 0. -\mathbb{V}(\Lambda(t))^T; 0.\Lambda(t).\Delta(t)^T;-	\mathbf{vech}(\Lambda(t)).\Delta(t).\Omega(t)} \right)
	\end{equation*}
and as such, using Gaussian conditioning (see e.g. Lemma \ref{lem:grf}), we have
\begin{align*}
	&\mathbf{vech}(\nabla^2 Y(t)) \, | \, Y(t) = y, \nabla Y(t) = 0 \\
&\hspace{1cm} \sim N\left( -y\mathbf{vech}(\Lambda(t)), \Omega(t) -	\mathbf{vech}(\Lambda(t))	\mathbf{vech}(\Lambda(t))^T - \Delta(t)\Lambda(t)^{-1}\Delta(t)^T\right).
\end{align*}
If $ t_0 $ is a maximum of $ Y $, then $ \nabla Y(t_0) = 0 $. As such as the peak height, $ Y(t_0) $, goes to infinity we would expect that $\nabla^2 Y(t_0)/Y(t_0)$ would converge to  $-\Lambda(t_0)$. To formalize this we need to show this result holds HW-conditional on $ t_0 $ being a maximum, which we do as follows. 
\begin{proposition}\label{prop:deriv2}
	Suppose that $ Y $ is a mean-zero unit variance $C^3$ Gaussian random field on $ S \subset \mathbb{R}^D $ which is locally non-degenerate at $t_0 \in \text{int}(S)$. Then HW-conditional on $ \mathcal{M}_u(t_0) $, as $ u \rightarrow \infty$, 
	\begin{equation*}
	\nabla^2 Y(t_0)/Y(t_0) \underset{hw}{\overset{\mathbb{P}}{\longrightarrow}} -\Lambda(t_0)%
	\end{equation*}
	and in particular,
	\begin{equation*}
	\nabla^2 Y(t_0)/u \underset{hw}{\overset{\mathbb{P}}{\longrightarrow}} -\Lambda(t_0).
	\end{equation*}
\end{proposition}

Because the derivative is zero at the maximum, following similar arguments we obtain the following result.
\begin{proposition}\label{prop:deriv1}
	Suppose that $ Y $ is a mean-zero unit variance $C^3$ Gaussian random field on $ S \subset \mathbb{R}^D $ which is locally non-degenerate at $t_0 \in \text{int}(S)$. Then HW-conditional on $ \mathcal{M}_u(t_0) $, $ \nabla Y(t_0) \underset{hw}{\overset{\mathbb{P}}{\longrightarrow}} 0 $ as $ u \rightarrow \infty$.
\end{proposition}

Propositions \ref{prop:deriv2} and \ref{prop:deriv1} are important because they allow us to characterize how the field behaves HW conditional on there being a peak at a given point of a given height. In order to establish our upcoming results we will also need the following lemma which establishes HW convergence of the third derivatives above a function which increases at a faster than linear rate. 
\begin{lemma}\label{nabla3}
	Assume that $Y$ is a unit-variance mean-zero almost surely $C^3$ Gaussian random field. Let $f: \mathbb{R} \rightarrow \mathbb{R}$ be a function for which $ f(u) = \omega(u) $ as $u \rightarrow \infty$. Assume that $Y$ is locally non-degenerate at $t_0$ (with respect to $B_\gamma(t_0), \gamma > 0$). Then for each $1 \leq i,j,k \leq D$, for any compact set $S'$ such that $B_\rho(t_0) \subseteq S' \subset B_\gamma(t_0)$ for some $\rho > 0$, we have 
	\begin{equation*}
		\lim_{u \rightarrow \infty} \mathbb{P}\left( \sup_{s \in S'} \left| \nabla^3_{ijk}Y(s) \right| > f(u) \, \Big|\Big| \, \mathcal{M}_u(t_0) \right) = 0. 
	\end{equation*}
\end{lemma}

\section{Asymptotic distribution of the size of a cluster above a threshold}\label{S:Gform}
In this section we will establish our main results given the results of the previous sections. In particular we shall derive asymptotic HW distributions for the extent and volume of a cluster above a threshold in a mean-zero unit-variance $C^3$ Gaussian random field.
\subsection{Functional limit theorem for the exceedance}
In order to proceed we require the following functional limit theorem which is established by leveraging Propositions \ref{prop:deriv2} and \ref{prop:deriv1} as well as Lemma \ref{nabla3}. 
\begin{theorem}\label{thm:flim}
	Suppose that $ Y $ is a mean-zero unit variance $C^3$ Gaussian random field on $ S \subset \mathbb{R}^D $. Assume that $ t_0  \in \text{int}(S) $ and that $Y$ is locally non-degenerate at $t_0$. Let $ E \subset \mathbb{R}^D $ be a bounded Borel set which contains $t_0$, then for any $ \eta > 0 $ we have
	\begin{multline*}
	\lim_{u \rightarrow \infty} \mathbb{P}\left.\left( \sup_{t \in E} \left| u(Y(t_0 + (t - t_0)/u) - Y(t_0)) + \frac{1}{2}(t - t_0)^T\Lambda(t_0) (t - t_0) \right| > \eta \,  \, \Big|\Big| \,  \mathcal{M}_{u}(t_0) \right)\right. \\
	= 0.
	\end{multline*}
\end{theorem}
\begin{proof}
	In order to simplify notation assume, without loss of generality (shifting $S$ if necessary), that $t_0 = 0$. Then, by local non-degeneracy there exists some $\gamma > 0$ such that \eqref{eq:eq} holds on $B_\gamma(0) \subseteq S$. Take $ u $ large enough so that $u^{-1}\text{diam}(E) < \gamma/2$. The set $ E $ is bounded so this is always possible and in particular it follows that the probabilities in the limit above are well-defined for large enough $ u $ (as $tu^{-1} \in S$). Then,
	\begin{align}
	\mathbb{P}&\left.\left( \sup_{t \in E} \left|  u(Y(t/u) - Y(0)) + \frac{1}{2}t^T\Lambda(0) t  \right| >\eta\,  \Big|\Big| \mathcal{M}_{u}(0) \right)\right. \label{al:1}\\
	&\leq \mathbb{P}\left.\left( \sup_{t \in E} \left|  u(Y(t/u) - Y(0)) -t^T\nabla Y(0) -  \frac{t^T\nabla^2Y(0)t}{2u}   \right| > \frac{\eta}{3} \, \Big|\Big| \, \mathcal{M}_{u}(0) \right)\right.\label{eq:firstterm}\\
	&\hspace{0.1cm}+\mathbb{P}\left.\left( \sup_{t \in E}\left| \nabla Y(0)t\right| > \frac{\eta}{3} \, \Big|\Big| \, \mathcal{M}_{u}(0) \right)\right. + \mathbb{P}\left( \sup_{t \in E}\left| \frac{1}{2}t^T \Lambda(0) t + \frac{1}{2}\frac{t^T\nabla^2 Y(0)t}{u} \right| > \frac{\eta}{3} \, \Big|\Big| \, \mathcal{M}_{u}(0)  \right).\label{eq:secondterms}
	\end{align}
	The remainder of the proof involves showing that each of these terms tends to zero as $ u \rightarrow \infty$. For each of the last two probabilities we can get rid of the supremum over $ E $  as it is less than or equal to the value attained at some $ t \in \mybar{B}_{\text{diam}(E)}(0)  $. For instance, taking $ h = \text{diam}(E) $,
	\begin{equation}
	1\left[ \sup_{t \in E} \nabla Y(0) t > \frac{\eta}{3} \right]
	\leq
	1\left[ \left\lVert \nabla Y(0) \right\rVert h  > \frac{\eta}{3}\right].
	\end{equation}
	As such the second term converges to 0 by applying Proposition \ref{prop:deriv1}. It similarly follows that the final term converges to zero by applying Proposition \ref{prop:deriv2}. Showing that the first term converges to zero is slightly more difficult and requires Taylor expanding the field, bounding the remainder using the supremum of the third derivatives and applying Lemma \ref{nabla3}, see Section \ref{proof:flim} for details. 
\end{proof}

\begin{remark}
	As a historical remark the original formulae for the asymptotic cluster extent and volume distributions (under stationarity) were first written down by Nosko in the later 1960s. However, as remarked in \cite{Adler1981}, these results were not formally proven due to the lack of a functional limit theorem. Nosko subsequently formally proved these results in his \cite{Nosko1988} paper and the required functional limit theorem under stationarity. Our Theorem \ref{thm:flim} established the non-stationary version of the functional limit theorem which is needed to pave the way for the non-stationary asymptotic cluster extent and volume results (Theorems \ref{thm:33} and \ref{thm:clustervolume}) in the next two sections.
\end{remark}
\subsection{Asymptotic cluster extent distribution}\label{SS:CE}
Let us define the excursion set
\begin{equation*}
C_u = \left\lbrace t \in S: Y(t) > u  \right\rbrace,
\end{equation*}
and given $t_0 \in \text{int}(S)$, let $ c_u(t_0)$ be the connected component of $ C_u $ that contains $t_0$. %
In this section we will show that $ \lambda(c_u(t_0)) $ is asymptotically exponential in nature, up to appropriate scaling, where $ \lambda $ is the Lebesgue measure on $ \mathbb{R}^D $. To do so we will use the results of the previous section to bound $ c_u(t_0) $ with an inner and an outer elliptic paraboloid whose volumes are a function of the scaled height above the threshold. This bounding approach was used in \cite{Wilson1988} and \cite{Cau1999} to obtain their results on cluster size distributions, which were obtained under the assumption of stationarity. Scaling space, we obtain the following.
\begin{theorem}\label{thm:Cvbound}
	Suppose that $ Y $ is a mean-zero unit variance $C^3$ Gaussian random field on $ S \subset \mathbb{R}^D $ which is locally non-degenerate (Definition \ref{ass:tame}) at $t_0 \in \text{int}(S)$. Let $ E \subset \mathbb{R}^D $ be a bounded Borel convex set which contains $t_0$. Given $ \epsilon > 0 $, for $ u \in \mathbb{R} $, define the sets
	\begin{equation*}
	F_{u,\epsilon}^{\pm}(t_0, E) = \left\lbrace t \in E: u(Y(t_0) - u) \pm\epsilon > \frac{1}{2}(t-t_0)^T\Lambda(t_0) (t-t_0)\right\rbrace
	\end{equation*}
	and let $	C^*_{u}(t_0, E) = \left\lbrace t \in E: t_0 + (t - t_0)/u \in S \text{ and } Y(t_0 + (t - t_0)/u) > u \right\rbrace.$ Define\\ $ c_{u}^*(t_0, E) $ to be the connected component of $ C_u^*(t_0, E) $ that contains $t_0$. Then
	\begin{equation*}
	\lim_{u \rightarrow \infty}\mathbb{P}_{\inf}\left( F_{u, \epsilon}^{-}(t_0, E) \subseteq C^*_{u}(t_0, E) \subseteq F_{u,\epsilon}^{+}(t_0, E) \, || \, \mathcal{M}_{u}(t_0)\right) = 1
	\end{equation*}
	and
	\begin{equation*}
	\liminf_{u \rightarrow \infty}\mathbb{P}_{\inf}\left( F_{u, \epsilon}^{-}(t_0, E)  \subseteq c^*_u(t_0, E)  \subseteq C^*_{u}(t_0, E) \subseteq F_{u,\epsilon}^{+}(t_0, E) \, || \, \mathcal{M}_{u}(t_0)\right) \geq e^{-\epsilon}.
	\end{equation*}
\end{theorem}
\begin{proof}
	Without loss of generality (shifting $S$ if necessary), assume that $t_0 = 0$. Then given $ \epsilon, \delta > 0 $, applying Theorem \ref{thm:flim}, choose $ U > 0$ such that $ t_0 + (t - t_0)U^{-1} \in S $ for all $ t \in E $ and such that for all $ u \geq U $,
	\begin{equation*}
	\mathbb{P}\left( \sup_{t \in E} \left| u(Y(t_0 + (t-t_0)/u) - Y(t_0)) + \frac{1}{2}(t-t_0)^T\Lambda(t_0) (t-t_0)  \right| > \epsilon \, \Big|\Big| \,\mathcal{M}_{u}(t_0) \right) < \delta
	\end{equation*}
	and in particular
	\begin{equation*}
		\mathbb{P}_{\inf}\left( \sup_{t \in E} \left| u(Y(t_0 + (t-t_0)/u) - Y(t_0)) + \frac{1}{2}(t-t_0)^T\Lambda(t_0) (t-t_0)  \right| \leq \epsilon \, \Big|\Big| \mathcal{M}_{u}(t_0) \right) > 1- \delta.
	\end{equation*}
	by Lemma \ref{lem:compchar}. Then $ t \in C^*_{u}(t_0, E) \implies $
	\begin{equation*}
u(Y(t_0 + (t-t_0)/u) - Y(t_0)) + \frac{1}{2}(t-t_0)^T\Lambda(t_0) (t-t_0) > u( u - Y(t_0)) +  \frac{1}{2}(t-t_0)^T\Lambda(t_0)(t-t_0)
	\end{equation*}
	so with (liminf) HW probability greater than $ 1- \delta $,
	\begin{equation*}
	\epsilon > u(u - Y(t_0)) +  \frac{1}{2}(t-t_0)^T\Lambda(t_0)(t-t_0)
	\end{equation*}
	and in particular $ t \in F_{u,\epsilon}^{+}(t_0, E) $.
	Similarly, given $ t \in  F_{u, \epsilon}^{-}(t_0, E)$ we have
	\begin{equation*}
	-\epsilon > u(u - Y(t_0)) + \frac{1}{2}(t-t_0)^T\Lambda(t_0)(t-t_0)
	\end{equation*}
	so with (liminf) HW probability greater than $ 1 - \delta $,
	\begin{equation*}
u(Y(t_0 + (t-t_0)/u) - Y(t_0)) + \frac{1}{2}(t-t_0)^T\Lambda(t_0) (t-t_0)  > u(u -Y(t_0))+  \frac{1}{2}(t-t_0)^T\Lambda(t_0)(t-t_0)
	\end{equation*} 
	so $ Y(t_0 + (t-t_0)/u) \geq u$ i.e. $t \in C^*_{u}(t_0, E)$. It follows that, taking $ u $ large enough, we can ensure that 
	\begin{equation}\label{stat}
	\mathbb{P}_{\inf}\left( F_{u, \epsilon}^{-}(t_0, E) \subseteq C^*_{u}(t_0, E) \subseteq F_{u,\epsilon}^{+}(t_0, E)   \, || \, \mathcal{M}_{u}(t_0)\right)
	\end{equation}
	is as close to 1 as we like. Since $ F_{u, \epsilon}^{-}(t_0,E) $ is connected (it is the intersection of the convex set $E$ with an ellipsoid centred at $t_0$), on the event $F_{u, \epsilon}^{-}(t_0, E) \subseteq C^*_{u}(t_0, E) \subseteq F_{u,\epsilon}^{+}(t_0, E) $, we have $ F_{u, \epsilon}^{-}(t_0, E) \subseteq  c^*_{u}(t_0, E) $ if $ F_{u, \epsilon}^{-}(t_0, E) $ contains $t_0$ which happens if and only if $ u(Y(t_0) - u) > \epsilon $. So the second result follows by taking the limit as $ u \rightarrow \infty$ and applying Proposition \ref{lem:expdist}.
\end{proof}

Given $ h > 0 $ and $t_0 \in \text{int}(S)$, let $ E(h) = \left\lbrace t \in \mathbb{R}^D: h \geq (t - t_0)^T\Lambda(t_0)(t-t_0)/2 \right\rbrace $ be a series of compact ellipsoids centred at $t_0$. Given $ \epsilon > 0 $, applying Proposition \ref{lem:expdist} it follows that, as $ u \rightarrow \infty $,
\begin{align*}
\mathbb{P}\left( u(Y(t_0) - u) + \epsilon \geq h/2  \, || \, \mathcal{M}_u(t_0) \right) &= \mathbb{P}\left(  u(Y(t_0) - u) \geq h/2 - \epsilon \, || \, \mathcal{M}_u(t_0) \right) \rightarrow e^{-h/2 + \epsilon}.
\end{align*}
So taking large enough $ U $ and $ h $, we can ensure that this conditional probability is as small as we like. We can in particular choose $U$ such that for all $u \geq U$, $$\mathbb{P}\left( u(Y(t_0) - u) + \epsilon \geq h/2  \, || \,\mathcal{M}_u(t_0) \right) < e^{-h/2 + \epsilon} + \epsilon$$ and that applying Theorem \ref{thm:Cvbound}  (with $ E = E(h) $), 
	\begin{equation*}
	\mathbb{P}_{\inf}\left( F_{u, \epsilon}^{-}(t_0, E(h))  \subseteq c^*_u(t_0, E(h))  \subseteq C^*_{u}(t_0, E(h)) \subseteq F_{u, \epsilon}^{+}(t_0, E(h)) \, || \, \mathcal{M}_{u}(t_0)\right) \geq e^{-\epsilon} - \epsilon.
\end{equation*}
 Now, $ u(Y(t_0) - u) + \epsilon < h/2 $ implies that $ F_{u, \epsilon}^{+}(t_0, E(h)) \subset E(h/2) $, as such for $u \geq U$,
\begin{align*}
	\mathbb{P}_{\inf}\left(  F_{u, \epsilon}^{+}(t_0, E(h)) \subset E(h/2) \, || \,  \mathcal{M}_u(t_0)\right) &\geq 	\mathbb{P}_{\inf}\left(  u(Y(t_0) - u) + \epsilon < h/2\, || \,  \mathcal{M}_u(t_0)\right)\\
	&> 1 - (e^{-h/2 + \epsilon} + \epsilon).
\end{align*}
It follows that for all $ \epsilon > 0 $, taking $u > U$, we can ensure that,
\begin{align*}
	\mathbb{P}&\left( \left(F_{u, \epsilon}^{-}(t_0, E(h)) \subseteq c^*_u(t_0, E(h)) \subseteq F_{u, \epsilon}^{+}(t_0, E(h)) \subset E(h/2)\right)^C  \, || \, \mathcal{M}_{u}(t_0)\right)\\
	&=\mathbb{P}\Big( \left(F_{u, \epsilon}^{-}(t_0, E(h)) \subseteq c^*_u(t_0, E(h)) \subseteq F_{u, \epsilon}^{+}(t_0, E(h)) \right)^C\\
	&\hspace{4cm}\cup \left( F_{u, \epsilon}^{+}(t_0, E(h)) \subset E(h/2) \right)^C \, || \, \mathcal{M}_{u}(t_0)\Big)\\
	&\hspace{0.3cm}\leq \mathbb{P}\left( \left(F_{u, \epsilon}^{-}(t_0, E(h)) \subseteq c^*_u(t_0, E(h)) \subseteq F_{u, \epsilon}^{+}(t_0, E(h)) \right)^C \, || \, \mathcal{M}_{u}(t_0)\right)\\
	&\hspace{4cm}+ \mathbb{P}\left( \left( F_{u, \epsilon}^{+}(t_0, E(h)) \subset E(h/2) \right)^C \, || \, \mathcal{M}_{u}(t_0)\right)\\
	&\hspace{0.3cm}\leq 1 - \mathbb{P}_{\inf}\left( F_{u, \epsilon}^{-}(t_0, E(h)) \subseteq c^*_u(t_0, E(h)) \subseteq F_{u, \epsilon}^{+}(t_0, E(h)) \, || \, \mathcal{M}_{u}(t_0)\right)\\
	&\hspace{4cm}+ 1 - \mathbb{P}_{\inf}\left(F_{u, \epsilon}^{+}(t_0, E(h)) \subset E(h/2) \, || \, \mathcal{M}_{u}(t_0)\right)\\
	&\hspace{0.3cm}\leq (1 - e^{-\epsilon} + \epsilon) + e^{-h/2 + \epsilon} + \epsilon = 1 - (e^{-\epsilon} -e^{-h/2 + \epsilon} - 2\epsilon)
\end{align*}
In particular this implies that
\begin{align*}
	&\mathbb{P}_{\inf}\left( F_{u, \epsilon}^{-}(t_0, E(h)) \subseteq c^*_u(t_0, E(h)) \subseteq F_{u, \epsilon}^{+}(t_0, E(h)) \subset E(h/2)  \, || \, \mathcal{M}_{u}(t_0)\right)\\
	 &\hspace{0.3cm} = 1 - \mathbb{P}\left( \left(F_{u, \epsilon}^{-}(t_0, E(h)) \subseteq c^*_u(t_0, E(h)) \subseteq F_{u, \epsilon}^{+}(t_0, E(h)) \subset E(h/2)\right)^C  \, || \, \mathcal{M}_{u}(t_0)\right)\\
	 &\hspace{0.3cm}\geq e^{-\epsilon} -e^{-h/2 + \epsilon} - 2\epsilon = 1 - \delta_h(\epsilon),
\end{align*}
where $ \delta_h(\epsilon) = 1 - (e^{-\epsilon} - e^{-h/2 + \epsilon} - 2\epsilon) $. On the event $$F_{u, \epsilon}^{-}(t_0, E(h)) \subseteq c^*_u(t_0, E(h)) \subseteq F_{u, \epsilon}^{+}(t_0, E(h)) \subset E(h/2),$$ $ c^*_u(t_0, E(h)) \subset E(h/2)$ and so the connected component of $$C^*_{u}(t_0, \mathbb{R}^D) =  \left\lbrace t \in \mathbb{R}^D: t_0 + (t - t_0)/u \in S \text{ and } Y(t_0 + (t - t_0)/u) > u \right\rbrace$$
which contains $t_0$, lies within $ E(h/2) $ (to see this, let $K$ denote this component. Since $c^*_u(t_0, E(h))$ is connected, lies in $C^*_{u}(t_0, \mathbb{R}^D)$ and contains $t_0$, it is contained in $K$. The set $c^*_u(t_0, E(h))$ is closed in $C^*_{u}(t_0, \mathbb{R}^D)$, as it is a connected component of $C^*_{u}(t_0, \mathbb{R}^D) \cap E(h)$ and $E(h)$ is closed. It is also open: for $u$ large enough that $t_0 + (E(h) - t_0)/u \subset \text{int}(S)$ (we take $U$ large enough that this holds for all $u \geq U$, which is possible as $E(h)$ is bounded and $t_0 \in \text{int}(S)$), the set $C^*_{u}(t_0, \mathbb{R}^D) \cap \text{int}(E(h))$ is open in $\mathbb{R}^D$, so its connected components are open, and $c^*_u(t_0, E(h)) \subset E(h/2) \subset \text{int}(E(h))$ is one of them. As $K$ is connected it follows that $c^*_u(t_0, E(h)) = K$). As such $s \in c_u(t_0)$ if and only if $su \in c_u^*(t_0, E(h))$. In particular on this inner event,
\begin{equation*}
\lambda(c_{u})= \lambda(c^*_u(t_0, E(h)))/u^D.
\end{equation*}
As such,
\begin{equation}\label{eq:finprob}
\liminf_{u \rightarrow \infty} \mathbb{P}_{\inf}\left( \lambda(F_{u, \epsilon}^{-}(t_0, E(h))) \leq \lambda(c_u)u^D \leq \lambda(F_{u, \epsilon}^{+}(t_0, E(h)))  \, || \, \mathcal{M}_{u}(t_0)\right) \geq 1 - \delta_h(\epsilon).
\end{equation}
It is possible to express $ \lambda(F^{\pm}_{u, \epsilon}(t_0, E(h))) $ as a function of $ u(Y(t_0) - u) $ which has an asymptotic exponential HW distribution. This leads to the following theorem.

\begin{theorem}\label{thm:33}
	Suppose that $ Y $ is a mean-zero unit variance $C^3$ Gaussian random field on $ S \subset \mathbb{R}^D $ which is locally non-degenerate (Definition \ref{ass:tame}) at $t_0 \in \text{int}(S)$. Then for all $ x \geq 0, $
	\begin{equation*}
	\lim_{ u \rightarrow \infty} \mathbb{P}\left( u^D 2^{-D/2}(\omega_D)^{-1}\kappa(t_0)\lambda(c_u) \geq x \,||\, \mathcal{M}_u(t_0) \right) = \exp(-x^{2/D}),
	\end{equation*}
	where $ \omega_D $ is the volume of the unit ball in $ \mathbb{R}^D. $
\end{theorem}
\begin{proof}
 	For $ a > 0 $, the area of the base of the relevant elliptic paraboloid is 
	\begin{equation*}
	\lambda\left( \left\lbrace t: a \geq \frac{1}{2}(t - t_0)^T\Lambda(t_0) (t - t_0) \right\rbrace \right) = (2a)^{D/2}\omega_D\det(\Lambda(t_0))^{-1/2}.
	\end{equation*}
	So, arguing as for \eqref{eq:finprob} on the event $F_{u, \epsilon}^{-}(t_0, E(h)) \subseteq c^*_u(t_0, E(h)) \subseteq F_{u, \epsilon}^{+}(t_0, E(h)) \subset E(h/2)$ (on which the sets $F_{u, \epsilon}^{\pm}(t_0, E(h))$ are not truncated by $E(h)$), it follows that for all $ \epsilon > 0 $,
	\begin{align}\label{eq:limdist}
	\liminf_{u \rightarrow \infty}\mathbb{P}_{\inf}\left(\omega_D2^{D/2}\right.&(u(Y(t_0)-u)-\epsilon)^{D/2}\det(\Lambda(t_0))^{-1/2} <  u^{D}\lambda(c_u)\\
	&\left.< \omega_D2^{D/2}(u(Y(t_0)-u)+\epsilon)^{D/2}\det(\Lambda(t_0))^{-1/2} \, || \, \mathcal{M}_{u}(t_0)\right) \geq 1 - \delta_h(\epsilon).
	\end{align}
	Here $(u(Y(t_0)-u)-\epsilon)^{D/2}$ is taken to be zero when $u(Y(t_0)-u) < \epsilon$, and the inequalities are not strict. The result then follows by setting $ h = h(\epsilon) = \epsilon^{-1} $ (or any function of $ \epsilon $ that converges to $ \infty $ as $ \epsilon \rightarrow 0 $) and taking the limit as $ \epsilon \rightarrow 0$ and applying Proposition \ref{lem:expdist}. To see this formally, let
	\begin{equation*}
	A_{\epsilon} = \left\lbrace  \left| \left(u^D \omega_D^{-1} 2^{-D/2}\det(\Lambda(t_0))^{1/2}\lambda(c_u)  \right)^{2/D}  - u(Y(t_0) - u) \right| \leq \epsilon\right\rbrace.
	\end{equation*} 
	Then \eqref{eq:limdist} implies that $ \liminf_{u \rightarrow \infty} \mathbb{P}_{\inf}\left( A_{\epsilon} \, || \, \mathcal{M}_{u}(t_0)\right) \geq 1 - \delta_{\epsilon^{-1}}(\epsilon) $ and in particular that $\limsup_{u \rightarrow \infty} \mathbb{P}\left( A_{\epsilon}^C \, || \, \mathcal{M}_{u}(t_0)\right) \leq \delta_{\epsilon^{-1}}(\epsilon)$. Now,
	\begin{align*}
	&\mathbb{P}\left( u^D 2^{-D/2}(\omega_D)^{-1}\det(\Lambda(t_0))^{1/2}\lambda(c_u) \geq x \,||\, \mathcal{M}_u(t_0) \right) \\
	&\hspace{1.5cm}\leq \mathbb{P}\left( u^D 2^{-D/2}(\omega_D)^{-1}\det(\Lambda(t_0))^{1/2}\lambda(c_u) \geq x, A_{\epsilon} \,||\, \mathcal{M}_u(t_0) \right) + \mathbb{P}\left( A_{\epsilon}^C|| \mathcal{M}_{u}(t_0)\right) \\
	&\hspace{1.5cm}\leq \mathbb{P}\left( \left( u^D 2^{-D/2}(\omega_D)^{-1}\det(\Lambda(t_0))^{1/2}\lambda(c_u) \right)^{2/D} \geq x^{2/D}, A_{\epsilon} \,||\, \mathcal{M}_u(t_0) \right) +\delta_{\epsilon^{-1}}(\epsilon)\\
	&\hspace{1.5cm}\leq \mathbb{P}\left( u(Y(t_0)-u) \geq x^{2/D} - \epsilon\,||\, \mathcal{M}_u(t_0) \right) + \delta_{\epsilon^{-1}}(\epsilon) \conv e^{\epsilon - x^{2/D}}  +\delta_{\epsilon^{-1}}(\epsilon)
	\end{align*}
	as $ u \rightarrow \infty $ by Proposition \ref{lem:expdist}. Moreover 
	\begin{align*}
		&\mathbb{P}\left( u^D 2^{-D/2}(\omega_D)^{-1}\det(\Lambda(t_0))^{1/2}\lambda(c_u) \geq x \,||\, \mathcal{M}_u(t_0) \right)\\
		 &\hspace{2cm} \geq \mathbb{P}\left( u^D 2^{-D/2}(\omega_D)^{-1}\det(\Lambda(t_0))^{1/2}\lambda(c_u) \geq x, A_\epsilon \,||\, \mathcal{M}_u(t_0) \right) \\
		 &\hspace{2cm} \geq \mathbb{P}\left( \left( u^D 2^{-D/2}(\omega_D)^{-1}\det(\Lambda(t_0))^{1/2}\lambda(c_u) \right)^{2/D} \geq x^{2/D}, A_{\epsilon} \,||\, \mathcal{M}_u(t_0) \right)  \\
		&\hspace{2cm} \geq \mathbb{P}\left( u(Y(t_0)-u) \geq x^{2/D} + \epsilon, A_{\epsilon} \,||\, \mathcal{M}_u(t_0) \right) \\
		&\hspace{2cm} \geq  \mathbb{P}\left( u(Y(t_0)-u) \geq x^{2/D} + \epsilon \,||\, \mathcal{M}_u(t_0) \right) -  \mathbb{P}\left( A_\epsilon^C \,||\, \mathcal{M}_u(t_0) \right).
	\end{align*}
	where the last inequality follows by applying Lemma \ref{lem:compchar}. Now, $ \delta_{\epsilon^{-1}}(\epsilon) = 1 - (e^{-\epsilon} - e^{-\epsilon^{-1}/2 + \epsilon} - 2\epsilon) $ which converges to 0 as $ \epsilon \rightarrow 0 $. As such taking the limit as $ \epsilon $ tends to zero we obtain the result.
	
\end{proof}

This result establishes that in the limit as $u \rightarrow \infty$, HW conditional on there being a maximum at $t_0$, $u^{2}\lambda(c_u)^{2/D}$ has an exponential distribution. This generalizes the cluster extent results of \cite{Nosko1969c}, \cite{Wilson1988} and \cite{Nosko1988} to non-stationary Gaussian random fields. Taking $ \Lambda $ to be constant throughout $ S $ and applying Theorem \ref{thm:33} we recover the stationary result.

\subsection{Asymptotic cluster volume distribution}
Bounding limiting excursion using an elliptic paraboloid allows us to bound the superthreshold volume of the cluster,
\begin{equation*}
	v(c_u) := \int_{c_u} Y(t) - u \,dt,
\end{equation*}
in addition to its extent, conditional on an excursion. Formally, we have the following result.

\begin{theorem}\label{thm:clustervolume}
	Suppose that $ Y $ is a mean-zero unit variance $C^3$ Gaussian random field on $ S \subset \mathbb{R}^D $ which is locally non-degenerate (Definition \ref{ass:tame}) at $t_0 \in \text{int}(S)$. Then for all $ x \geq 0, $
	\begin{equation*}
		\lim_{ u \rightarrow \infty} \mathbb{P}\left( (D+2)2^{-(D+2)/2}u^{D+1}(\omega_D)^{-1}\kappa(t_0)v(c_u) \geq x \,||\, \mathcal{M}_u(t_0) \right) = \exp\left(-x^{\frac{2}{D+2}}\right),
	\end{equation*}
	where $ \omega_D $ is the volume of the unit ball in $ \mathbb{R}^D. $
\end{theorem}
\begin{proof}
Without loss of generality suppose that $0 \in \text{int}(S)$ and that $ t_0 = 0. $ Then, combining the argument from the previous section with Theorem \ref{thm:flim}, it follows that we can choose $U$ sufficiently large such that for all $u \geq U$, the HW probability, conditional on $\mathcal{M}_{u}(t_0)$ that both $$\sup_{t \in E(h)} \left| u(Y(t/u) - Y(0)) + \frac{1}{2}t^T\Lambda(0) t  \right| < \epsilon$$
and $$F_{u, \epsilon}^{-}(t_0, E(h))  \subseteq c^*_u(t_0, E(h))  \subseteq C^*_{u}(t_0, E) \subseteq F_{u, \epsilon}^{+}(t_0, E(h)) \subseteq E(h/2)$$
 is at least $1 - \delta_h(\epsilon) - \eta$ for all $\epsilon$ and $\eta$. 
On this event, for all $t \in E(h)$ we have
\begin{align*}
		\epsilon &> u(Y(t/u) - Y(0)) + \frac{1}{2}t^T\Lambda(0) t  = u(Y(t/u) - u) + u^2 - uY(0) + \frac{1}{2}t^T\Lambda(0) t\\
		&>u(Y(t/u) - u) - \left( u(Y(0) - u) - \frac{1}{2}t^T\Lambda(0)t \right).
\end{align*}
and so 
\begin{equation*}
	u(Y(t/u) - u) < u(Y(0) - u) - \frac{1}{2}t^T\Lambda(0)t + \epsilon.
\end{equation*}

Since $ Y(t/u) > u $ for $t \in c^*_u(t_0, E(h)) $ and $c^*_u(t_0, E(h)) \subseteq F_{u, \epsilon}^{+}(t_0, E(h))$ on this joint event we have
\begin{align*}
	\int_{c^*_u(t_0, E(h))} u(Y(t/u) - u)\,dt & < \int_{F_{u, \epsilon}^{+}(t_0, E(h))}\left(u(Y(0) - u) - \frac{1}{2}t^T\Lambda(0)t + \epsilon\right)\,dt\\
	&= \frac{2^{(D+2)/2}}{D+2}\left(u(Y(0) - u) + \epsilon\right)^{\frac{D+2}{2}} \omega_D\det(\Lambda(0))^{-1/2},
\end{align*}
where form of the integral follows from the fact that the volume (above 0) of an elliptic paraboloid of the form $ b -\frac{1}{2} t^T\Lambda(0) t $ is $ \frac{2^{(D+2)/2}}{D+2}b^{\frac{D+2}{2}}\omega_D\det\left(\Lambda(0)\right)^{-1/2} $ by Lemma \ref{epvol}. Now, arguing as in Section \ref{SS:CE} based on matching connected components, it follows that on this joint event the volume of $ c_u $ is
\begin{align*}
	v(c_u) &= u^{-D}\int_{c^*_u(t_0, E(h))} Y(t/u) - u \,dt\\ &\leq \frac{2^{(D+2)/2}}{(D+2)u^{D+1}}\left(u(Y(0) - u) + \epsilon\right)^{\frac{D+2}{2}} \omega_D\det(\Lambda(0))^{-1/2}.
\end{align*}
Arguing symmetrically we find that on this joint event, 
$$	v(c_u) \geq \frac{2^{(D+2)/2}}{(D+2)u^{D+1}}\left(u(Y(0) - u) - \epsilon\right)^{\frac{D+2}{2}} \omega_D\det(\Lambda(0))^{-1/2}.$$
The result then follows by arguing as in the proof of Theorem \ref{thm:33}, taking $ h = h(\epsilon) = \epsilon^{-1} $ and applying Proposition \ref{lem:expdist}.
\end{proof}
This result establishes that in the limit as $u \rightarrow \infty$, HW conditional on there being a maximum at $t_0$, $u^{\frac{2(D+1)}{D+2}}v(c_u)^{\frac{2}{D+2}}$ has an exponential distribution. This result generalizes the cluster volume results of \cite{Nosko1969c} and \cite{Nosko1988} to non-stationary Gaussian random fields. Moreover the result establishes the limit of the HW probability of the event itself rather than the model field. Once again taking $\Lambda$ to be constant and applying Theorem \ref{thm:clustervolume} we recover the result under stationarity. 

\section{Asymptotic properties of a superthreshold cluster of a random field on a manifold}\label{SS:manifold}
\subsection{Assumptions }
Let $ (\mathcal{S}, g) $ be a $ D $-dimensional $ C^3 $ Riemannian manifold without boundary for some $D \in \mathbb{N}$ and some differentiable Riemannian metric $g$. Given a pair $(\mathcal{U}, \varphi)$ for some open set $\mathcal{U} \subseteq \mathcal{S}$ and a function $\varphi:\mathcal{U} \rightarrow \mathbb{R}^D$ which is a homeomorphism onto its image (which is an open subset of $\mathbb{R}^D$), then we refer to $(\mathcal{U}, \varphi)$ as a chart.  Given $f: \mathcal{S} \rightarrow \mathbb{R}$ and a chart $( \mathcal{U}, \varphi)$ we shall write $f^\varphi$ to denote the function $f\circ \varphi^{-1}: \varphi(\mathcal{U}) \rightarrow \mathbb{R} $ for brevity. For each $k \in \mathbb{N}$ say that $f$ is $k$-times (continuously) differentiable ($C^k$) if $f^\varphi$ is $k$-times (continuously) differentiable for all charts $( \mathcal{U}, \varphi) $ belonging to the $C^3$ atlas of $(\mathcal{S}, g) $. We shall moreover refer to a chart $( \mathcal{U}, \varphi)$ as $C^k$ if the function $\varphi \circ \phi^{-1}: \phi(\mathcal{U}) \rightarrow \varphi(\mathcal{U} \cap \mathcal{V})$ is a $C^k$ diffeomorphism (i.e. it is $C^k$ with a $C^k$ inverse) for all charts $(\mathcal{V}, \phi)$ in the $C^3$ atlas of $ (\mathcal{S}, g)$. 

Now let $ Y $ be a Gaussian random field, on a probability space $ \mathcal{P} = (\Omega, \mathcal{F}, \mathbb{P}) $, with domain $\mathcal{S}$. In this section we shall establish asymptotic properties of superthreshold excursions of $Y$ which are analogous to those from the previous section. We first extend the notion of $C^{2+}$ to the manifold $\mathcal{S}$ as follows. 
\begin{definition}
	We say that a random field $f: \mathcal{S} \rightarrow \mathbb{R}$ is $C^{2+}$ if $f$ is almost surely twice continuously differentiable and for any \( t_0 \in \text{int}(\mathcal{S}) \), there exists
	a $C^3$-chart $ (\,\mathcal{U}, \varphi \,) $ around
	$ t_0 $, an open set $W \subseteq \varphi(\mathcal{U})$ for which $\varphi(t_0) \in W$ and positive constants \( L \) and \( \eta \) such that
	$$
	\mathbb{E} ( \nabla^2_{ij} f^\varphi(x) - \nabla^2_{ij} f^\varphi(y) )^2 \leq L || x - y||^{\eta}, \quad \forall x,y \in W, \quad i,j = 1, \dots, D.
	$$
\end{definition}
Note that this definition is not chart specific as if it holds in one $C^3$ chart containing $t_0 \in \text{int}(\mathcal{S}) $, then it holds for all other $C^3$ charts containing $t_0$ (see Lemma 1 of \cite{Davenport2022moments}). Moreover, as for Definition \ref{def:c2plus}, $f$ being $C^3$ implies that $f$ is $C^{2+}$.  In what follows we shall assume that $Y$ is either a $C^{2+}$ or $C^3$ random field i.e. that $Y$ has sample paths which are almost surely $C^{2+}$ or $C^3$ differentiable respectively. We shall also require the following analogue of Definition \ref{ass:tame}. 
\begin{definition}\label{assumption:2}
	(Local non-degeneracy in a chart) We say that $Y$ is locally non-degenerate at $s\in \mathcal{S}$ if there exists
	a $C^3$-chart $ (\,\mathcal{U}, \varphi \,) $ around
	$ s $  and an open set $W \subseteq \varphi(\mathcal{U})$, for which $\varphi(s) \in W$, such that for each $ (x, y) \in W \times W $ with $x \neq y$,  the vector
	$$	\Big(Y^{\varphi}(x), \nabla Y^{\varphi}(x),
	\mathbf{vech}\big( \nabla^2{Y^{\varphi}}(x) \big)^T, Y^{\varphi}(y), \nabla Y^{\varphi}(y),
	\mathbf{vech}\big( \nabla^2{Y^{\varphi}}(y) \big)^T \,\Big)^T $$
	is non-degenerate in the sense that its covariance matrix is positive definite.
\end{definition}
Note that this definition, similarly to Definition \ref{ass:tame}, is weaker than global non-degeneracy (condition (C2') of \cite{Cheng2015}) in the sense that it does not require non-degeneracy to hold across the entire manifold. Moreover, as noted in Remark 2 of \cite{Davenport2022moments}, condition (C2') is stated in terms of a fixed collection of orthonormal vector fields and so, unlike the chart based condition used here, it need not hold for the restriction of the field to a submanifold. Moreover, as the following lemma establishes, by extending Lemma 1 of \cite{Davenport2022moments}, Definition \ref{assumption:2} is not tied to any particular chart: if it holds for a given $C^3$  chart containing $s$ then it holds within any possible $C^3$ chart. 
\begin{lemma}\label{lem:chartindep}
	(Local non-degeneracy is not chart specific) Assume that $Y$ is locally non-degenerate at $s \in \mathcal{S}$ with respect to the $C^3$ chart $(\mathcal{U}, \varphi)$. Suppose further that $(\mathcal{V}, \phi)$ is another $C^3$ chart for which $s \in \mathcal{V} \subseteq \mathcal{S}$. Then $Y$ is locally non-degenerate at $s $ with respect to $(\mathcal{V}, \phi)$.
\end{lemma}
The proofs of this lemma and of Lemma \ref{lem:equiv} below are given in Section \ref{proof:chart}.

\subsection{HW distributions on a manifold}
In order to define local maxima on the manifold independent of the individual charts we first define the gradient and Hessian on the manifold. In particular we define the gradient of \( Y \), denoted by \( \nabla Y \), as the unique continuous vector field on \( \mathcal{S} \) such that  
$g(\nabla Y, F) = FY $ for every vector field \( F \). The Hessian of \( Y \), denoted by \( \nabla^2 Y \), is the double differential form defined by  $ \nabla^2 Y(F, G) = FGY - \nabla_F GY $, for vector fields \( F\) and \( G \) and where \( \nabla_F \) is the Levi-Civita connection of \( (\mathcal{S}, g) \). 
Then the event that $ Y $ has a local maximum at a point $ t_0 \in \text{int}(\mathcal{S})$ can be written, analogously to \eqref{eq:lm}, as  
\begin{equation*}
	\mathcal{M}^*(t_0, Y) := \left\lbrace \nabla Y(t_0) = 0 \text{ and } \text{index}(\nabla^2 Y(t_0)) = D \right\rbrace 
\end{equation*}
where $\text{index}(\nabla^2 Y(t_0)) $ denotes the number of negative eigenvalues of the matrix of the bilinear form $\nabla^2 Y(t_0)$ with respect to a basis of the tangent space at $t_0$ which is orthonormal with respect to $g$. We shall also write $\det(\nabla^2 Y(t_0))$ to denote the product of the eigenvalues of this matrix. Any two orthonormal bases are related by an orthogonal matrix and so these quantities do not depend on the choice of orthonormal basis. Moreover, given a $C^3$ chart $(\mathcal{U}, \varphi)$ containing $t_0$ with metric matrix $G^\varphi(t_0)$, when $\nabla Y(t_0) = 0$ the index is equal to the number of negative eigenvalues of $\nabla^2 Y^\varphi(\varphi(t_0))$ (see Lemma \ref{lem:equiv} and its proof) and $\det(\nabla^2 Y(t_0)) = \det(G^\varphi(t_0))^{-1}\det(\nabla^2 Y^\varphi(\varphi(t_0)))$.  

For each $u \in \mathbb{R}$ we shall write $\mathcal{M}_u^*(t_0, Y) =  \lbrace \mathcal{M}^*(t_0, Y), Y(t_0) > u \rbrace$ and for $ T \subseteq \text{int}(\mathcal{S})$ 
let $\mathcal{M}^*(T, Y) := \bigcup_{t \in T} \mathcal{M}^*(t, Y).$ We will also simply write $\mathcal{M}^*(t_0)$, $\mathcal{M}_u^*(t_0)$ and $\mathcal{M}^*(T)$ to denote $\mathcal{M}^*(t_0, Y)$, $\mathcal{M}_u^*(t_0, Y)$ and $\mathcal{M}^*(T, Y)$.  

Following \cite{Cheng2015}, in order to define HW-distributions on the manifold we construct them with respect to balls of the Riemannian metric $g$. To do so let $d_g$ be the distance metric induced by $g$ and for each $ r> 0 $ and $t \in \mathcal{S}$, let $U_r(t) := \lbrace s \in \text{int}(\mathcal{S}): d_g(t, s) < r \rbrace$. HW conditioning can be defined as in Section \ref{SS:HW}, by replacing $B_r(t_0)$ by $U_r(t_0)$. In particular for $\mathcal{A} \in \mathcal{F}$, $t_0 \in \mathcal{S}$ and $u \in \mathbb{R}$, we define
\begin{align*}
	\mathbb{P}_g\left( A \, || \, \mathcal{M}^*(t_0) \right) &:= \limsup_{r\rightarrow 0} \mathbb{P}\left( A \, | \, \mathcal{M}^*(U_{r}(t_0)) \right) \text{ and }\\
	\mathbb{P}_g\left( A \, || \, \mathcal{M}^*_u(t_0) \right) &:= \limsup_{r\rightarrow 0} \mathbb{P}\left( A \, | \, \mathcal{M}^*(U_{r}(t_0)), Y(t_0) > u  \right) 
\end{align*}
to be the probability of $A$ HW conditional on $\mathcal{M}^*(t_0)$ and $ \mathcal{M}^*_u(t_0)$ respectively. HW probabilities with respect to $\liminf$ rather than $\limsup$ can be analogously defined and will be denoted using $	\mathbb{P}_{g, \inf}$. Convergence of HW probabilities with $u$ can be defined analogously to Section \ref{SS:HW} and we shall write $\underset{hw*}{\overset{\mathbb{P}}{\longrightarrow}}$ to denote this instead of $\underset{hw}{\overset{\mathbb{P}}{\longrightarrow}}$. In order to understand HW probability within a chart, we can characterize the local maxima events locally as follows.
\begin{lemma}\label{lem:equiv}
	Let $(\mathcal{U}, \varphi)$ be a $C^3$ chart such that $t_0 \in \mathcal{U} \subseteq \mathcal{S}$. Then $\mathcal{M}^*(t_0, Y) = \mathcal{M}(\varphi(t_0), Y^\varphi)$ and for all $u \in \mathbb{R}$,  $\mathcal{M}_u^*(t_0, Y) = \mathcal{M}_u(\varphi(t_0), Y^\varphi)$.  Moreover given $\mathcal{T} \subseteq \mathcal{U}$,  $\mathcal{M}^*(\mathcal{T}, Y) = \mathcal{M}(\varphi(\mathcal{T}), Y^\varphi)$. 
\end{lemma}
Note that the later expressions in Lemma \ref{lem:equiv} are defined within the image of the chart as in \eqref{eq:lm} rather than on the manifold. This result shows that a point $t_0$ is a local maximum on the manifold if and only if it is a local maximum within each $C^2$ chart containing $t_0$. Lemma \ref{lem:equiv} allows us to establish the following local characterization of HW distributions. 
\begin{lemma}\label{lem:equi}
	(The relationship between HW probabilities on the manifold and within the respective chart.) Given $t_0 \in \text{int}(\mathcal{S})$ suppose that $(\mathcal{V}, \varphi)$ is a $C^3$ chart containing $t_0$. Then for each $A \in \mathcal{F}$,
	\begin{align*}
		\mathbb{P}_g\left( A \, || \, \mathcal{M}^*(t_0) \right) &= \limsup_{r\rightarrow 0} \mathbb{P}\left( A \, | \, \mathcal{M}(\varphi(U_{r}(t_0)), Y^\varphi) \right) \text{ and }\\
		\mathbb{P}_g\left( A \, || \, \mathcal{M}^*_u(t_0) \right) &= \limsup_{r\rightarrow 0} \mathbb{P}\left( A \, | \, \mathcal{M}(\varphi(U_{r}(t_0)), Y^\varphi), Y^\varphi(\varphi(t_0)) > u  \right).
	\end{align*}
\end{lemma}
\begin{remark}
	Lemma \ref{lem:equi} show that HW probability on the manifold of an event $A \in \mathcal{F}$ is in fact the HW probability of the event $A$ conditional on $\mathcal{M}_u(\varphi(t_0), Y\circ \varphi^{-1}(t_0))$ with respect to the sequence of sets $(\varphi(U_r(t_0)))_{r \in \mathbb{R}^+}$ (as formally defined in \eqref{statat}). Moreover the mapped balls have a volume of order $r^D$ (see Lemma \ref{lem:lem2}) so we can use these characterizations, via Remark \ref{rmk:indep} and Appendix \ref{SS:extraHW}, to extend the results of the previous sections to HW versions on the manifold. The analogous version of Lemma \ref{lem:equi} also holds for $\mathbb{P}_{g, \inf}$ by the same logic and is formally stated in Lemma \ref{lem:equi2}. Note that the HW probability of an event does not depend on the choice of chart. As such, when we apply the results of the previous sections to $Y^\varphi$, we can and do assume (restricting the chart to a smaller neighbourhood of $t_0$ if necessary) that $\varphi(\mathcal{U})$ is bounded, as is required in Section \ref{S:deriv2}. 
\end{remark}

\subsection{Asymptotic HW distributions of the field and its derivatives on a manifold}
In this section we generalize the results of Section \ref{SS:HW2} to the manifold setting. To do so we first extend the manifold peak height distribution results of \cite{Cheng2015} to work under more minimal assumptions. In particular we have the following closed forms for the distribution of the peak and the exceedance.
\begin{theorem}\label{manpeakheight}
	Suppose that $ Y $ is an almost surely $C^{2+}$ Gaussian random field on $ \mathcal{S} $ which is locally non-degenerate at $t_0 \in \text{int}(\mathcal{S})$. Then for each $ w \in \mathbb{R}$ the probability that the field exceeds $w$ HW conditional on a local maximum at $t_0$ is 
	\begin{equation*}
			\mathbb{P}_g\left( Y(t_0) >  w\, || \, \mathcal{M}^*(t_0) \right)= \frac{\mathbb{E} \{ |\det \nabla^2 Y(t_0)| \mathbf{1}_{\{ Y(t_0) > w \}}  \mathbf{1}_{\{\text{index}(\nabla^2 Y(t_0))=D\}} | \nabla Y(t_0) = 0 \} }
		{\mathbb{E} \{ |\det \nabla^2 Y(t_0)| \mathbf{1}_{\{\text{index}(\nabla^2 Y(t_0))=D\}} | \nabla Y(t_0) = 0 \}},
	\end{equation*}
	where the expectation is taken with respect to the joint distribution of $Y(t_0)$ and the eigenvalues of $\nabla^2 Y(t_0)$ conditional on $\nabla Y(t_0) = 0$. Moreover the exceedance HW distribution conditional on there being a maximum of height at least $u$ at $t_0$ is, given by
	\begin{align*}
		&\mathbb{P}_g\left( Y(t_0) > u + w \, || \, \mathcal{M}^*_u(t_0) \right)\\
		&\hspace{2cm}= \frac{\mathbb{E} \{ |\det \nabla^2 Y(t_0)| \mathbf{1}_{\{ Y(t_0) > w+u \}} \mathbf{1}_{\{\text{index}(\nabla^2 Y(t_0))=D\}} | \nabla Y(t_0) = 0 \} }
		{\mathbb{E} \{ |\det \nabla^2 Y(t_0)| \mathbf{1}_{\{ Y(t_0) > u \}} \mathbf{1}_{\{\text{index}(\nabla^2 Y(t_0))=D\}} | \nabla Y(t_0) = 0 \}}.
	\end{align*}
	for each $w > 0$. Suppose further that $ Y $ is mean-zero and unit variance. Then for fixed $ w > 0$, as $u \to \infty$, we have 
	\begin{equation*}
		\mathbb{P}_g\left( Y(t_0) > u + w \, || \, \mathcal{M}^*_u(t_0) \right) = \frac{(w+u)^{D-1} e^{-(w+u)^2/2}}{u^{D-1} e^{-u^2/2}} (1 + O(u^{-2})).
	\end{equation*}
\end{theorem}
\begin{proof}
	Let $s_0 = \varphi(t_0)$. Then, applying Lemma \ref{lem:equi} we have
	\begin{align*}
		\mathbb{P}_g\left( Y(t_0) > u + w \, || \, \mathcal{M}^*_u(t_0) \right) &= \limsup_{r\rightarrow 0} \mathbb{P}\left(  Y(t_0) > u + w  \, | \, \mathcal{M}(\varphi(U_{r}(t_0)), Y^\varphi), Y^\varphi(s_0) > u  \right)\\
		&\hspace{-1.5cm}=\limsup_{r\rightarrow 0} \mathbb{P}\left(  Y^\varphi(s_0) > u + w  \, | \, \mathcal{M}(\varphi(U_{r}(t_0)), Y^\varphi), Y^\varphi(s_0) > u  \right)\\
		&\hspace{-1.5cm}=\frac{\mathbb{E} \{ |\det \nabla^2 Y^\varphi(s_0)| \mathbf{1}_{\{ Y^\varphi(s_0) > w+u \}} \mathbf{1}_{\{\nabla^2 Y^\varphi(s_0)) \prec 0 \}} \, | \, \nabla Y^\varphi(s_0) = 0 \} }
		{\mathbb{E} \{ |\det \nabla^2 Y^\varphi(s_0)| \mathbf{1}_{\{ Y^\varphi(s_0) > u \}} \mathbf{1}_{\ \nabla^2 Y^\varphi(s_0)) \prec 0\}}  \, | \, \nabla Y^\varphi(s_0) = 0 \}}\\
		&\hspace{-1.5cm}=\frac{\mathbb{E} \{ |\det \nabla^2 Y(t_0)| \mathbf{1}_{\{ Y(t_0) > w+u \}}  \mathbf{1}_{\{\text{index}(\nabla^2 Y(t_0))=D\}} | \nabla Y(t_0) = 0 \} }
		{\mathbb{E} \{ |\det \nabla^2 Y(t_0)| \mathbf{1}_{\{ Y(t_0) > u \}} \mathbf{1}_{\{\text{index}(\nabla^2 Y(t_0))=D\}} | \nabla Y(t_0) = 0 \}}
	\end{align*}
	Where the second to last equality holds by Theorem \ref{manpeakheight3} since $Y^{\varphi}$ is locally non-degenerate at $s_0$ and $C^{2+}$. The last equality holds because, conditional on $\nabla Y(t_0) = 0$ (equivalently $\nabla Y^\varphi(s_0) = 0$), we have $\det(\nabla^2 Y^\varphi(s_0)) = \det(G^\varphi(t_0))\det(\nabla^2 Y(t_0))$ and $\nabla^2 Y^\varphi(s_0) \prec 0$ if and only if $\text{index}(\nabla^2 Y(t_0)) = D$; the deterministic factor $\det(G^\varphi(t_0)) > 0$ appears in the numerator and the denominator and so cancels. The formula for $\mathbb{P}_g\left( Y(t_0) > w \, || \, \mathcal{M}^*(t_0) \right)$ follows in the same way and the asymptotic formula follows from the corresponding statement of Theorem \ref{manpeakheight3}. 
\end{proof}
\begin{remark}
	Theorem \ref{manpeakheight} generalizes Theorem 3.1 of \cite{Cheng2015} as it no longer requires that the manifold be oriented and only requires local rather than global non-degeneracy. We were able to obtain the first of these generalizations via Lemma \ref{lem:equi}. Peak height distributions are local rather than global and so it is not necessary to apply the Kac-Rice formula on the manifold in order to obtain them which is the origin of these extra assumptions, see \cite{Adler2007}.
\end{remark}

Theorem \ref{manpeakheight} establishes a precise form for the peak height and exceedance HW distributions. However the resulting expressions can be analytically intractable. These expressions can instead be evaluated, as we showed in \cite{Zhao2025peak}, by observing that the numerator and the denominator are the conditional expectations of a joint multivariate Gaussian distribution. As such they can be calculated numerically and used to provide the peak height distributions. 

We require the following further generalization, analogous to Proposition \ref{prop:Chenggen}, in order to allow $w$ to depend on $u$.
\begin{corollary}\label{manpeakheight2}
		Suppose that $ Y $ is a mean-zero unit variance $C^{2+}$ Gaussian random field on $ \mathcal{S} $ which is locally non-degenerate at $t_0 \in \mathcal{S}$. Then as $ u \rightarrow \infty $, given $ w = w(u) \geq 0, $
		\begin{equation*}
			\mathbb{P}_g\left( Y(t_0) > u + w \, || \, \mathcal{M}^*_u(t_0) \right) = \frac{(u+w)^{D-1}e^{-(u+w)^2/2}(1 + O((u+w)^{-2}))}{u^{D-1}e^{-u^2/2}(1 + O(u^{-2}))}.
		\end{equation*}
\end{corollary}
We can use these results to obtain a manifold version of Proposition \ref{lem:expdist}. 
\begin{corollary}\label{thm:peakexpdist}
	Suppose that $ Y $ is a mean-zero unit variance $C^{2+}$ Gaussian random field on $ \mathcal{S} $ which is locally non-degenerate at $t_0 \in \mathcal{S}$.  Then given $ x \geq 0$, as $ u \rightarrow \infty $,
	\begin{equation*}
		\lim_{u \rightarrow \infty} \mathbb{P}_g\left( u(Y(t_0)-u) > x \, || \, \mathcal{M}^*_u(t_0) \right) = e^{-x}.
	\end{equation*}
	Furthermore, as $u \rightarrow \infty$, $	u^{-1}Y(t_0) \underset{hw*}{\overset{\mathbb{P}}{\longrightarrow}} 1.$
\end{corollary}
Corollary \ref{thm:peakexpdist} establishes the asymptotic exponential nature of the exceedance distribution. 
\subsection{Asymptotic superthreshold cluster extent and volume distributions on a manifold}
We are now able to establish analogous results to Theorems \ref{thm:33} and \ref{thm:clustervolume}. In particular let $\text{Vol}_g$ represent the volume element induced by the metric $g$ and define
\begin{equation*}
	\lambda_g(c_u(t_0)) = \int_{c_u(t_0)} \, |\text{Vol}_g|
\end{equation*}
to be the extent of $c_u(t_0)$. And let  $ \omega_D $ once again be the volume of the unit ball in $ \mathbb{R}^D. $ We then have the following asymptotic excursion distributions for cluster extent and volume. Given a chart $(\mathcal{U}, \varphi)$ with coordinates $y_1, \dots, y_n$, for each $s \in \mathcal{U}$, let $G^\varphi(s) \in \mathbb{R}^{D \times D}$ be the metric matrix, i.e. $G_{ij}(s) = g\left( \frac{\partial}{\partial x^i}|_s, \frac{\partial}{\partial x^j}|_s \right)$ for each $1 \leq i, j \leq D$. Moreover let $\Lambda^{\varphi}(s) = \cov(\nabla^T|_{\varphi(s)} Y^{\varphi})$ be the covariance matrix of the derivatives of the field within the chart. We can now generalize $\kappa$ to the manifold setting as follows. 
\begin{lemma}\label{lem:genkappa}
	(Generalized $\kappa$) Given $s \in \mathcal{S}$, let $(\mathcal{U}, \varphi)$ and $(\mathcal{V}, \phi)$ be two differentiable charts which contain $s$. Then $ \det\left( \Lambda^\varphi(s)G^\varphi(s)^{-1}\right) = \det\left( \Lambda^\phi(s)G^\phi(s)^{-1}\right)$. In particular the function $\kappa_g: \mathcal{S} \rightarrow \mathbb{R}$ which sends $s \in \mathcal{S}$ to $\kappa_g(s) = \left(\frac{\det(\Lambda^\varphi(s)}{\det(G^\varphi(s))}\right)^{1/2} $ is well defined and independent of the choice of chart $\varphi$. 
\end{lemma}

At high levels $u$ the clusters of the random field around a point $t_0 \in \text{int}(\mathcal{S})$ get small and so can be shown to lie within any open set around $t_0$ with high HW probability. Given a $C^3$ chart $(\mathcal{U}, \varphi)$ this in particular means that $\varphi(c_u(t_0))$ in $\mathbb{R}^D$ is a cluster of the field $Y^{\varphi}$. In particular we can write it as $c_u(\varphi(t_0),Y^{\varphi})$, which is the connected component of $\left\lbrace y \in  \varphi(\mathcal{U}): Y^{\varphi}(y) > u \right\rbrace$ which contains $\varphi(t_0)$. We establish this formally in the following lemma. 
\begin{lemma}\label{lem:clusterchar}
	Suppose that $ Y $ is a mean-zero unit variance $C^3$ Gaussian random field on $\mathcal{S}$ which is locally non-degenerate at $t_0 \in \text{int}(\mathcal{S})$. Let $(\mathcal{U}, \varphi)$ be a $C^3$ chart such that $t_0 \in \mathcal{U}$. Then for any $\delta, r > 0$ there exists a $U \in \mathbb{R}^+$ such that for all $u \geq U$, we have
	\begin{equation*}
		\mathbb{P}_{g, \inf}\left( c_u(t_0) \subset \mathcal{U}, \varphi(c_u(t_0)) \subset B_r(\varphi(t_0)) \text{ and } \varphi(c_u(t_0)) = c_u(\varphi(t_0), Y^{\varphi}) \, ||\, \mathcal{M}_u^*(t_0) \right) \geq 1 - \delta.
	\end{equation*}
\end{lemma}

Having established these results we are now ready to provide the asymptotic cluster extent distribution of a super-threshold cluster on a manifold. 
\begin{theorem}\label{thm:334}
	Suppose that $ Y $ is a mean-zero unit variance $C^3$ Gaussian random field on $\mathcal{S}$ which is locally non-degenerate at $ t_0 \in \text{int}(\mathcal{S}) $ and let $(\mathcal{U}, \varphi)$ be a $C^3$ chart containing $t_0$. Then for all $ x \geq 0, $
	\begin{equation*}
		\lim_{ u \rightarrow \infty} \mathbb{P}_g\left( u^D 2^{-D/2}(\omega_D)^{-1}\kappa_g(t_0)\lambda_g(c_u) \geq x \,\Big|\Big|\, \mathcal{M}^*_u(t_0) \right) = \exp(-x^{2/D}).
	\end{equation*}
\end{theorem}

Moreover letting
\begin{equation*}
	v_g(c_u) := \int_{c_u} \left( Y- u \right) \, |\text{Vol}_g|
\end{equation*}
be the volume of the superthreshold cluster, we have the following result.
\begin{theorem}\label{thm:clustervolume2}
	Suppose that $ Y $ is a mean-zero unit variance $C^3$ Gaussian random field on $\mathcal{S}$ which is locally non-degenerate for some $ t_0 \in \text{int}(S) $. Then for all $ x \geq 0, $
	\begin{equation*}
		\lim_{ u \rightarrow \infty} \mathbb{P}_g\left( (D+2)2^{-(D+2)/2}u^{D+1}(\omega_D)^{-1}\kappa_g(t_0)v_g(c_u) \geq x \,\Big|\Big|\, \mathcal{M}^*_u(t_0) \right) = \exp\left(-x^{\frac{2}{D+2}}\right).
	\end{equation*}
\end{theorem}
These results establish that the exponential asymptotic nature of the extent and volume of superthreshold clusters also holds on manifolds. 

\section{Proofs}\label{SCE:proofs}

\subsection{Supporting Lemmas}
In this section, we present a series of lemmas that form the core of the proofs of the results of Section \ref{S:deriv2}. 
\subsubsection{Lemmas to help with bounds on critical point evaluations}
The following lemma formalizes part of the proof of \cite{Adler2007}'s Theorem 11.2.6. For $ \epsilon > 0 $, let $ \delta_{\epsilon}:\mathbb{R}^D \rightarrow \mathbb{R}$ be constant on  $ B_{\epsilon}(0) $ and zero elsewhere, normalized so that 
\begin{equation*}
\int_{B_{\epsilon}(0)} \delta_{\epsilon}(t) \, dt  = 1.
\end{equation*}
Then we have the following lemma.
\begin{lemma}\label{lem:adlerconv}
	Let $ V$ and $ W $ be real random vectors (with a well defined joint density) taking values in sets $ \mathcal{X} \subseteq \mathbb{R}^D$ and $ \mathcal{Y} \subseteq \mathbb{R}^m$ respectively (some $ m \in \mathbb{N} $) such that $ B_k(0) \subseteq \mathcal{X}$  for some $ k > 0$. Then a)
	 suppose that the conditional density $ p_{V|W}(\cdot|w) $ is continuous at $ 0 $ for all $ w \in \mathcal{Y}$ and that $ \sup_{v \in B_k(0), w \in \mathcal{Y}} p_{V|W}(v|w) < \infty $.
	Then, given some $ g:\mathcal{Y} \rightarrow \mathbb{R}$, such that $ \mathbb{E}\left[ \left| g(W) \right| \right] < \infty,$ for all $ \epsilon < k $ we have 
	\begin{equation*}
	\mathbb{E}\left[ \delta_{\epsilon}(V)\left| g(W) \right| \right] \leq  \sup_{v \in B_k(0), w \in \mathcal{Y}} p_{V|W}(v|w )\mathbb{E}\left[ \left| g(W) \right| \right] < \infty\text.
	\end{equation*}
	Alternatively 
	b) suppose that the joint density $ p_{V,W}(\cdot,w) $ is continuous at $ 0 $ for all $ w \in \mathcal{Y}$ and that $ \sup_{v \in B_k(0), w \in \mathcal{Y}} p_{V,W}(v,w) < \infty $.
	Then, given some $ g:\mathcal{Y} \rightarrow \mathbb{R}$, such that $\int_{\mathcal{Y}} g(w) \,dw < \infty$, for all $ \epsilon < k $ we have 
	\begin{equation*}
	\mathbb{E}\left[ \delta_{\epsilon}(V)\left| g(W) \right| \right] \leq  \sup_{v \in B_k(0), w \in \mathcal{Y}} p_{V,W}(v,w )\int_{\mathcal{Y}} g(w) \,dw.
	\end{equation*}
	Moreover under both $ a $ and $b $,
	\begin{equation*}
	\lim_{ \epsilon \rightarrow 0 }\mathbb{E}\left[ \delta_{\epsilon}(V)g(W) \right] = \mathbb{E}\left[ g(W)\middle| V = 0 \right]p_V(0).
	\end{equation*}
\end{lemma}
\begin{proof}
	We first assume setting a) and seek to first establish the convergence. As $ \epsilon \rightarrow 0 $
	\begin{align*}
	\mathbb{E}\left[ \delta_{\epsilon}(V)g(W)\right] &= \int_{\mathcal{X} \times \mathcal{Y}} \delta_{\epsilon}(v) g(w) p_{V,W}(v,w)\,dv\,dw\\ 
	&= 
	\int_{\mathcal{Y}} g(w) p_W(w) \int_{\mathcal{X}}\delta_{\epsilon}(v) p_{V|W}(v|w) \,dv \,dw\\
	&\hspace{1cm}\longrightarrow \int_{\mathcal{Y}} g(w) p_{V,W}(0,w) \,dw= \int_{\mathcal{Y}} g(w) p_{W|V}(w|0) \,dw \,p_V(0).
	\end{align*}
	Since, as $ \epsilon \rightarrow 0 $,
	\begin{equation*}
	\int_{\mathcal{X}}\delta_{\epsilon}(v) p_{V|W}(v|w) \,dv \longrightarrow p_{V|W}(0|w) 
	\end{equation*}
	by Lebesgue's Continuity Theorem. Here we have applied the Dominated Convergence Theorem, since 
	\begin{equation*}
		\int_{\mathcal{X}}\delta_{\epsilon}(v) p_{V|W}(v|w) \,dv \leq \sup_{v \in B_0(k), w \in \mathcal{Y}}p_{V|W}(v|w)\int_{\mathcal{X}}\delta_{\epsilon}(v)\,dv = \sup_{v \in B_0(k), w \in \mathcal{Y}}p_{V|W}(v|w)
	\end{equation*} and so we can use 
	\begin{equation*}
	\left| g(w) \right|p_W(w)\times\sup_{v \in B_0(k), w \in \mathcal{Y}}p_{V|W}(v|w)
	\end{equation*}
	as the dominating function. This function is measurable as the product of measurable functions and integrable by assumption. The bound on the integral follows as for any $ \epsilon < k $,
	\begin{align*}
	&\mathbb{E}\left[ \delta_{\epsilon}(V)\left| g(W)  \right|\right] 
	= \int_{\mathcal{X} \times \mathcal{Y}} \delta_{\epsilon}(v) \left| g(w) \right| p_{V,W}(v,w)\,dv\,dw \\
	&\hspace{0.5cm}\leq \int_{\mathcal{Y}} \left| g(w) \right| p_W(w) \int_{\mathcal{X}}\delta_{\epsilon}(v) p_{V|W}(v|w) \,dv \,dw \leq \sup_{v \in B_0(k), w \in \mathcal{Y}} p_{V|W}(v|w )\mathbb{E}\left[ \left| g(W) \right| \right].
	\end{align*}
	This establishes a) and b) follows similarly.
\end{proof}

Note that if $ V $ and $ W $ are non-degenerate Gaussian vectors then $ p_{V|W}(v|w)$ is continuous and bounded and so the conditions of Lemma \ref{lem:adlerconv} are fullfilled. The next result instead provides a useful upper bound on the expected number of critical points multiplied by the indicator of an event.
\begin{lemma}\label{lem:upperbound}
	Suppose that $Y$ is a $C^{2+}$ Gaussian random field on $S$ which is locally non-degenerate at $t_0 \in \text{int}(S)$ and let $0 < r < \gamma'$, where $\gamma'$ is as in Lemma \ref{lem:KR}. Given an event $A \in \mathcal{F}$ we have
	\begin{equation*}
		\mathbb{E}\left[ \mu(B_r(t_0))1\left[A\right]\right] \leq \liminf_{\epsilon \rightarrow 0}\int_{B_r(t_0)} \mathbb{E}\left[ \delta_{\epsilon}(\nabla Y(t))\left| \det(\nabla^2 Y(t)) \right| 1[A]\right] \,dt.
	\end{equation*}
\end{lemma}
\begin{proof}
	By Theorem 11.2.3 from \cite{Adler2007} (applied with the closed set $T = \mybar{B}_r(t_0) \subset B_{\gamma'}(t_0)$, $f = \nabla Y$, $g = \nabla^2 Y$ and $B = \lbrace M : M \prec 0 \rbrace$; its conditions hold almost surely by Lemmas 11.2.10, 11.2.11 and 11.2.12 of \cite{Adler2007}, as in the proof of Lemma \ref{lem:KR}. Lemma 11.2.10 also shows that almost surely no critical point of $Y$ lies on the sphere $\partial B_r(t_0)$, so $\mu(B_r(t_0)) = \mu(\mybar{B}_r(t_0))$ almost surely, and since the sphere has Lebesgue measure zero the integral below may be taken over $B_r(t_0)$) we have $ \mu(B_r(t_0)) = \lim_{\epsilon \rightarrow 0} N_{\epsilon} $, where
	\begin{equation*}
		N_{\epsilon} = \int_{B_r(t_0)} \delta_{\epsilon}(\nabla Y(t)) 1[\nabla^2 Y(t) \prec 0] \left| \det \nabla^2 Y(t) \right| \,dt.
	\end{equation*}
	It follows that
	\begin{equation*}
		\mathbb{E}\left[ \mu(B_r(t_0))1\left[A\right]\right] = \mathbb{E}\left[ \lim_{\epsilon \rightarrow 0}  N_{\epsilon}1\left[A\right]]\right]
		\leq \liminf_{\epsilon \rightarrow 0} \mathbb{E}\left[ N_{\epsilon}1\left[A\right]\right]
	\end{equation*}
	where the inequality holds by Fatou's Lemma. Now,
	\begin{equation*}
		N_{\epsilon} \leq \int_{B_r(t_0)} \delta_{\epsilon}(\nabla Y(t))\left| \det \nabla^2 Y(t) \right| \,dt.
	\end{equation*}
	and so
	\begin{align}
		\mathbb{E}\left[ N_{\epsilon}1[A] \right] &\leq \mathbb{E}\left[ \int_{B_r(t_0)}\delta_{\epsilon}(\nabla Y(t))\left| \det(\nabla^2 Y(t)) \right| \,dt \times 1[A] \right]\\
		&= \int_{B_r(t_0)} \mathbb{E}\left[ \delta_{\epsilon}(\nabla Y(t))\left| \det(\nabla^2 Y(t)) \right| 1[A]\right] \,dt,
	\end{align}
	from which the result follows. Note that we were able to exchange the integral and the expectation by Fubini's Theorem as the integrand is non-negative.
\end{proof}

The next lemma gives the exact form of the Kac-Rice formula which we use for the expected number of local maxima on the event $\lbrace Y(t_0) > v \rbrace$, together with the continuity property which is needed in order to take limits over shrinking sets.
\begin{lemma}\label{lem:KR}
	Suppose that $ Y $ is a $C^{2+}$ Gaussian random field on $ S \subset \mathbb{R}^D $ which is locally non-degenerate at $t_0 \in \text{int}(S)$, with respect to $B_\gamma(t_0)$, some $\gamma > 0$. For $v \in \mathbb{R} \cup \lbrace -\infty \rbrace$ and $t \in B_\gamma(t_0)$ let
	\begin{equation*}
		F_v(t) = \mathbb{E}\left[ \left| \det \nabla^2 Y(t) \right| 1\left[ Y(t_0) > v, \nabla^2 Y(t) \prec 0 \right] \middle| \nabla Y(t) = 0 \right]p_{\nabla Y(t)}(0).
	\end{equation*}
	Then, for every $\gamma'$ with $0 < \gamma' < \min(\gamma, \delta)$ and $\mybar{B}_{\gamma'}(t_0) \subset \text{int}(S)$, where $\delta$ is as in Definition \ref{def:c2plus}, for every open set $V \subseteq B_{\gamma'}(t_0)$,
	\begin{equation*}
		\mathbb{E}\left[ \mu(V) 1\left[ Y(t_0) > v \right] \right] = \int_V F_v(t) \,dt.
	\end{equation*}
	Moreover $F_v$ is continuous at $t_0$. In particular, if $(V_r)_{r \in \mathbb{R}^+}$ is a collection of open sets with positive volume such that $t_0 \in V_r$ for all $r$ and $\text{diam}(V_r) \rightarrow 0$ as $r \rightarrow 0$, then $\text{vol}(V_r)^{-1}\mathbb{E}\left[ \mu(V_r) 1\left[ Y(t_0) > v \right] \right] \rightarrow F_v(t_0)$ as $r \rightarrow 0$.
\end{lemma}
\begin{proof}
	By local non-degeneracy the Gaussian vector
	\begin{equation*}
		Z(t) := (\nabla Y(t), \nabla^2 Y(t), Y(t_0))
	\end{equation*}
	is non-degenerate for every $t \in B_\gamma(t_0)$: for $t \neq t_0$ it is a sub-vector of \eqref{eq:eq} (taking $s = t_0$), and for $t = t_0$ it is a sub-vector of the one point vector $(Y(t_0), \nabla Y(t_0), \nabla^2 Y(t_0))$. Its covariance matrix is continuous in $t$. Let $\gamma'$ be as in the statement.

	\textit{Step 1: compact sets.} Let $T \subset \mybar{B}_{\gamma'}(t_0)$ be compact with a boundary of finite $(D-1)$-dimensional Hausdorff measure (for example a closed cube). We apply Theorem 11.2.1 of \cite{Adler2007} on $T$ with
	\begin{equation*}
		f = \nabla Y, \quad u = 0, \quad g(t) = (\nabla^2 Y(t), Y(t_0)) \in \mathbb{R}^K \quad \text{and} \quad B = \lbrace (M, y) : M \prec 0, \, y > v \rbrace,
	\end{equation*}
	where $K = D(D+1)/2 + 1$. That theorem allows any $\mathbb{R}^K$-valued field $g$, so the fact that the last component of $g$ is constant in $t$ causes no difficulty and there is no need to condition on $Y(t_0)$. The set $B$ is open and its boundary satisfies
	\begin{equation*}
		\partial B \subseteq \left( \lbrace \det M = 0 \rbrace \times \mathbb{R} \right) \cup \lbrace y = v \rbrace,
	\end{equation*}
	which has Hausdorff dimension $K - 1$. The conditions (a) to (g) of that theorem hold, as follows.
	\begin{itemize}
		\item Condition (a) holds as $Y$ is almost surely $C^2$.
		\item Since $T$ is compact and the covariance of $Z(t)$ is continuous and non-degenerate on $T$, conditions (b) to (f) hold, as explained in Section 11.2 of \cite{Adler2007} before their Corollary 11.2.2: the densities in conditions (b), (c) and (e) are Gaussian with covariances that are bounded and uniformly non-degenerate in $t \in T$, the same discussion covers condition (d) (the conditional density of $\det \nabla^2 Y(t)$ given $\nabla Y(t)$), and the moment condition (f) holds as the variances are bounded on $T$.
		\item The $C^{2+}$ condition implies (11.2.5) of \cite{Adler2007} for the components of $\nabla^2 Y$ on $T$, and (11.2.5) holds trivially for the constant component $Y(t_0)$, so condition (g) follows by the Borell-TIS argument given there.
	\end{itemize}
	We cannot quote Corollary 11.2.2 of \cite{Adler2007} directly, since the components of $g$ repeat those of $\nabla f$, so $(f(t), \nabla f(t), g(t))$ has no joint density and the form (11.2.3) of Theorem 11.2.1 is not available. The form (11.2.4) involves only the density of $f(t)$ and a conditional expectation given $f(t)$, and Adler and Taylor apply Theorem 11.2.1 in exactly this way, with an indicator on the index of $\nabla^2 f$, in the proof of their Theorem 11.7.2.\footnote{The proof of Theorem 11.2.1 in \cite{Adler2007} is written in terms of the joint density of $(f(t), \nabla f(t), g(t))$, which does not exist here, and their remark that the densities in the conditions of that theorem are Gaussian does not literally cover condition (d), which concerns the density of $\det \nabla^2 Y(t)$. We follow \cite{Adler2007}, who apply Theorem 11.2.1 in the same way in the proof of their Theorem 11.7.2.} Theorem 11.2.1 of \cite{Adler2007}, in the form (11.2.4), therefore shows that
	\begin{equation*}
		\mathbb{E}\left[ \#\left\lbrace t \in T : \nabla Y(t) = 0, \, \nabla^2 Y(t) \prec 0 \right\rbrace 1\left[ Y(t_0) > v \right] \right] = \int_T F_v(t) \,dt.
	\end{equation*}
	Almost surely $Y$ has no degenerate critical points in $T$ (Lemma 11.2.11 of \cite{Adler2007}), so the number of points on the left hand side is equal to $\mu(T)$. This gives
	\begin{equation*}
		\mathbb{E}\left[ \mu(T) 1\left[ Y(t_0) > v \right] \right] = \int_T F_v(t) \,dt.
	\end{equation*}
	For $v = -\infty$ the same argument applies with $B = \lbrace M \prec 0 \rbrace \times \mathbb{R}$.

	\textit{Step 2: open sets.} Now let $V \subseteq B_{\gamma'}(t_0)$ be open. Then $V$ is a countable union of closed cubes $(Q_n)_{n \in \mathbb{N}}$ with disjoint interiors. By Lemma 11.2.10 of \cite{Adler2007}, applied to $\nabla Y$ on each $\partial Q_n$, almost surely no critical point of $Y$ lies in $\cup_n \partial Q_n$. Moreover each $\partial Q_n$ has Lebesgue measure zero. As such
	\begin{equation*}
		\mu(V) = \sum_{n \in \mathbb{N}} \mu(Q_n) \text{ almost surely} \quad \text{and} \quad \int_V F_v(t) \,dt = \sum_{n \in \mathbb{N}} \int_{Q_n} F_v(t) \,dt.
	\end{equation*}
	Applying the identity of Step 1 on each $Q_n$ and the Monotone Convergence Theorem gives the identity on $V$.

	\textit{Step 3: continuity.} Conditional on $\nabla Y(t) = 0$, the vector $(\nabla^2 Y(t), Y(t_0))$ is Gaussian with a mean and covariance which are continuous in $t$, and with a covariance which is non-degenerate at $t = t_0$. As such its conditional density converges pointwise to the conditional density at $t_0$ as $t \rightarrow t_0$, and is bounded above by a constant multiple of a fixed Gaussian density for $t$ close to $t_0$. Moreover the density $p_{\nabla Y(t)}(0)$ is continuous in $t$, as $\Lambda(t)$ is continuous and positive definite. Since $\left| \det \nabla^2 Y(t) \right|$ is a polynomial in the elements of $\nabla^2 Y(t)$, the Dominated Convergence Theorem implies that
	\begin{equation*}
		F_v(t) \rightarrow F_v(t_0) \quad \text{as } t \rightarrow t_0.
	\end{equation*}
	The final claim follows since $V_r \subseteq \mybar{B}_{\text{diam}(V_r)}(t_0)$, and so
	\begin{equation*}
		\left| \frac{1}{\text{vol}(V_r)}\int_{V_r} F_v(t) \,dt - F_v(t_0) \right| \leq \sup_{t \in \mybar{B}_{\text{diam}(V_r)}(t_0)} \left| F_v(t) - F_v(t_0) \right| \rightarrow 0.
	\end{equation*}
\end{proof}

\begin{lemma}\label{lemlem}
	Given an almost surely continuous random field $Y$ on a compact domain $S \subset \mathbb{R}^D$ and a vector valued random variable $X$ (both defined on the same probability space), suppose that $(Y(t), t \in T)$ is independent of $X$ for all finite subsets $ T \subseteq \mathcal{M}$. Then $\sup_{t\in S} Y(t)$ is independent of $X$. 
\end{lemma}
\begin{proof}
	Since $S$ is a compact subset of $\mathbb{R}^D$, $S$ is separable and so has a countably dense separating set $D$. Moreover, as $S$ is a metric space, there exists an increasing sequence of finite sets $(D_n)_{n \in \mathbb{N}} \subseteq S$ with $\cup_n D_n = D$ . Since $Y$ is almost surely continuous it follows almost surely that 
	\begin{equation*}
		\sup_{t \in S} Y(t) = 	\sup_{t \in D} Y(t) = \lim_{n \rightarrow \infty} \sup_{t \in D_n} Y(t).
	\end{equation*}
	By continuity of the supremum, we have $\sup_{t \in D_n} Y(t)$ is independent of $X$ by the Continuous Mapping Theorem. It follows that $\sup_{t \in S} Y(t)$ is independent of $X$ by applying the Dominated Convergence Theorem to the limits of joint probabilities of sets from the $\sigma$-algebras of $X$ and $(Y(t), t \in D_n)$. 
\end{proof}
Given Lemma \ref{lemlem} we are able to establish the following result which will be crucial in the proofs of Proposition \ref{prop:deriv2} and Lemma \ref{nabla3}. 
\begin{lemma}\label{Wlem}
	Suppose that $Y$ is a mean-zero unit-variance Gaussian random field which is almost surely $C^3$ and locally non-degenerate at $t_0 \in \text{int}(S)$, and let $\gamma$ be as in Definition \ref{ass:tame}. Fix $1 \leq i,j,k \leq D$ and $r > 0$ such that
	\begin{enumerate}
		\item[(i)] $\mybar{B}_r(t_0) \subset B_\gamma(t_0)$, and
		\item[(ii)] the matrix $L_t := \mathbb{E}\left( Y(t_0)\nabla^2 Y(t) \right)$ is invertible for all $t \in B_r(t_0)$.
	\end{enumerate}
	Let $S' \subseteq S$ be a compact set such that $B_r(t_0) \subset S'$. For $t \in \mybar{B}_r(t_0)$ and $s \in S'$ define $a_{t,s}^T \in \mathbb{R}^D$ and $b_s \in \mathbb{R}$ by
	\begin{equation*}
		(a_{t,s}, b_s) = \cov\left(\nabla^3_{ijk} Y(s), (\nabla Y(t), Y(t_0))\right)\cov\left((\nabla Y(t), Y(t_0))\right)^{-1}
	\end{equation*}
	(the coefficient $b_s$ also depends on $t$, a dependence which we suppress in the notation), and let
	\begin{equation*}
		W(t) = W_{ijk}(t) = \sup_{s \in S'} \left| \nabla^3_{ijk}Y(s) - a_{t,s}\nabla Y(t)  -b_s Y(t_0) \right|, \quad B = \sup_{t \in \mybar{B}_r(t_0),\, s \in S'} | b_s |.
	\end{equation*}
	Finally let $V(t) := \nabla^2 Y(t) - Y(t_0)L_t$ and let $p_{\nabla Y(t)}$ denote the density of $\nabla Y(t)$. Then for each $c > 0$ (with the convention that $cB^{-1} = \infty$ if $B = 0$),
	\begin{align*}
		&\limsup_{\epsilon \rightarrow 0} \int_{B_r(t_0)} \mathbb{E}\left[ \delta_{\epsilon}(\nabla Y(t))\left| \det(\nabla^2 Y(t)) \right|1\left[ \sup_{s \in S'} \left| \nabla^3_{ijk}Y(s) \right| > c, Y(t_0) > u \right]  \right] \,dt \\
		&\hspace{1cm}\leq \int_{B_r(t_0)}\mathbb{P}\left(W(t) > c/3 \right) \mathbb{E}\left[|Y(t_0)^D \det(L_t)| 1\left[ Y(t_0) > u \right]  \middle|\nabla Y(t) = 0 \right] p_{\nabla Y(t)}(0) \,dt\\
		&\hspace{1cm}+\int_{B_r(t_0)} \mathbb{E}\left[ \left| \det(\nabla^2 Y(t)) \right|1\left[ |Y(t_0)| > \max(cB^{-1}/3, u)\right]  \middle| \nabla Y(t) = 0 \right] p_{\nabla Y(t)}(0)\,dt\\
		&\hspace{1cm}+\int_{B_r(t_0)} \mathbb{E}\left[ \left|p_t(Y(t_0)) \right|1\left[ Y(t_0) > u \right] | \nabla Y(t) = 0 \right] p_{\nabla Y(t)}(0)\,dt,
	\end{align*}
	where $ p_t $ is a polynomial of degree $ D-1 $ whose coefficients are continuous functions, in $ t $, of the elements of $ L_t $ and $ V(t)$.
\end{lemma}
\noindent A radius $r$ as in Lemma \ref{Wlem} exists, since $L_{t_0} = -\Lambda(t_0)$ is invertible and $L_t$ is continuous in $t$. Condition (i) ensures that the Gaussian vectors $(\nabla Y(t), Y(t_0))$ and $(\nabla Y(t), \nabla^2 Y(t), Y(t_0))$ are non-degenerate for all $t \in \mybar{B}_r(t_0)$, with covariance matrices which are continuous in $t$. In particular the inverses of these covariance matrices, and the conditional densities of $\nabla Y(t)$ given $Y(t_0)$ and given $(\nabla^2 Y(t), Y(t_0))$, are bounded uniformly over $t \in \mybar{B}_r(t_0)$. This is what is needed in order to apply Lemma \ref{lem:adlerconv} and the Dominated Convergence Theorem in the proof.

\begin{proof}
		Given  $ 1\leq i,j,k \leq D$, let $ A = \sup_{s \in S', t \in \mybar{B}_r(t_0)} ||a_{t,s}|| $ and $ B = \sup_{s \in S'} | b_s |$ (with the supremum also taken over $t \in \mybar{B}_r(t_0)$) and observe that these quantities exist (i.e. are not infinite) due to continuity of the covariance structure of $Y$ and compactness of $S'$. To reduce notation, for each $ t \in S'$ we write $W(t) := W_{ijk}(t)$. Moreover we have $$ \nabla^3_{ijk}Y(s) = \nabla^3_{ijk}Y(s) - a_{t,s}\nabla^T Y(t) -b_s Y(t_0) + a_{t,s}\nabla^T Y(t) + b_s Y(t_0) $$
	and so 
	\begin{align*}
		\sup_{s \in S'} \left| \nabla^3_{ijk}Y(s) \right| &\leq \sup_{s \in S'} \left| \nabla^3_{ijk}Y(s) - a_{t,s}\nabla Y(t)  -b_s Y(t_0)\right| + A\left\lVert \nabla Y(t)\right\rVert + B |Y(t_0)|\\
		&\leq W(t)+ A\left\lVert \nabla Y(t)\right\rVert + B |Y(t_0)|.
	\end{align*}
	Note that crucially the choice of these parameters ensures that $\nabla^3_{ijk}Y(s) - a_{t,s}\nabla Y(t)  -b_s Y(t_0)$ is independent of $\nabla Y(t)$ and $Y(t_0)$ for each $t$. In particular it follows that $W(t)$ is independent of $\nabla Y(t)$ and $Y(t_0)$ by invoking Lemma \ref{lemlem} which we apply, for each fixed $t$, to the random field $s \mapsto \nabla^3_{ijk}Y(s) - a_{t,s}\nabla Y(t)  -b_s Y(t_0)$ on $S'$. This field is almost surely continuous in $s$ and any finite collection of its values is independent of $(\nabla Y(t), Y(t_0))$. It follows that, for each $\epsilon > 0$, 
	\begin{align*}
		\int_{B_r(t_0)} \mathbb{E}&\left[ \delta_{\epsilon}(\nabla Y(t))\left| \det(\nabla^2 Y(t)) \right|1\left[ \sup_{s \in S'} \left| \nabla^3_{ijk}Y(s) \right| > c, Y(t_0) > u \right]  \right] \,dt\\
		&\leq \int_{B_r(t_0)} \mathbb{E}\left[ \delta_{\epsilon}(\nabla Y(t))\left| \det(\nabla^2 Y(t)) \right|1\left[ W(t) > c/3, Y(t_0) > u \right]  \right] \,dt\\
		&\hspace{1cm} + \int_{B_r(t_0)} \mathbb{E}\left[ \delta_{\epsilon}(\nabla Y(t))\left| \det(\nabla^2 Y(t)) \right|1\left[ A\left\lVert \nabla Y(t)\right\rVert > c/3, Y(t_0) > u \right]  \right] \,dt\\
		&\hspace{1cm} + \int_{B_r(t_0)} \mathbb{E}\left[ \delta_{\epsilon}(\nabla Y(t))\left| \det(\nabla^2 Y(t)) \right|1\left[ B|Y(t_0)| > c/3, Y(t_0) > u \right]  \right] \,dt.
	\end{align*}
	The middle term above is equal to zero for all sufficiently small $ \epsilon $. Instead for the third term (which is zero if $B = 0$, as $c > 0$), applying Lemma \ref{lem:adlerconv} combined with the Dominated Convergence Theorem (using the upper bound provided in the statement of the lemma),
	\begin{align*}
		&\lim_{\epsilon \rightarrow 0} \int_{B_r(t_0)} \mathbb{E}\left[ \delta_{\epsilon}(\nabla Y(t))\left| \det(\nabla^2 Y(t)) \right|1\left[ B|Y(t_0)| > c/3, Y(t_0) > u \right]  \right] \,dt\\
		&\hspace{0.5cm}\leq  \int_{B_r(t_0)} \lim_{\epsilon \rightarrow 0} \mathbb{E}\left[ \delta_{\epsilon}(\nabla Y(t))\left| \det(\nabla^2 Y(t)) \right|1\left[ |Y(t_0)| > \max(cB^{-1}/3, u)\right]  \right] \,dt \\
		& \hspace{0.5cm}=  \int_{B_r(t_0)} \mathbb{E}\left[ \left| \det(\nabla^2 Y(t)) \right|1\left[ |Y(t_0)| > \max(cB^{-1}/3, u)\right]  \middle| \nabla Y(t) = 0 \right] p_{\nabla Y(t)}(0)\,dt.
	\end{align*}
Returning to the first term, the quantity $ V(t) := \nabla^2 Y(t) -  Y(t_0)L_t$ is independent of $ Y(t_0) $ for all $ t. $ Moreover,
	\begin{equation*}
		\det\left( \nabla^2 Y(t)\right) =\det\left( V(t) + Y(t_0)L_t \right) = \det(L_t)\det\left( Y(t_0)I + L_t^{-1}V(t)\right).
	\end{equation*}
	As such we can write 
	\begin{align*}
		&\int_{B_r(t_0)} \mathbb{E}\left[ \delta_{\epsilon}(\nabla Y(t))\left| \det(\nabla^2 Y(t)) \right|1\left[ W(t) > c/3, Y(t_0) > u \right]  \right] \,dt \\
		&\hspace{0.5cm}=\int_{B_r(t_0)} \mathbb{E}\left[ \delta_{\epsilon}(\nabla Y(t))\left|\det(L_t)\det\left( Y(t_0) + L_t^{-1}V(t)\right) \right|1\left[ W(t) > c/3, Y(t_0) > u \right]  \right] \,dt.
	\end{align*}
	The leading term of this integral (in $Y(t_0)$) is
	\begin{align*}
		\int_{B_r(t_0)} &\mathbb{E}\left[ \delta_{\epsilon}(\nabla Y(t))|Y(t_0)^D \det(L_t)| 1\left[ W(t) > c/3, Y(t_0) > u \right]  \right] \,dt\\
		&\hspace{0.5cm} =\int_{B_r(t_0)} \mathbb{P}\left(W(t) > c/3\right)\mathbb{E}\left[ \delta_{\epsilon}(\nabla Y(t))|Y(t_0)^D \det(L_t)| 1\left[ Y(t_0) > u \right]  \right] \,dt.
	\end{align*}
	Here the equality follows as $W(t)$ is independent of $Y(t_0)$ and $\nabla Y(t)$ by Lemma \ref{lemlem}. Now, applying Lemma \ref{lem:adlerconv}, as $ \epsilon \rightarrow 0, $ 
	\begin{align*}
		&\mathbb{E}\left[ \delta_{\epsilon}(\nabla Y(t))|Y(t_0)^D \det(L_t)| 1\left[ Y(t_0) > u \right]  \right]\\
		&\hspace{1cm}\rightarrow \mathbb{E}\left[|Y(t_0)^D \det(L_t)| 1\left[ Y(t_0) > u \right]  \middle| \nabla Y(t) = 0 \right]p_{\nabla Y(t)}(0).
	\end{align*}
	 As such by the Dominated Convergence Theorem (using the upper bound given in Lemma \ref{lem:adlerconv}), the leading term converges to 
	\begin{equation*}
		\int_{B_r(t_0)} \mathbb{P}\left(W(t) > c/3\right)\mathbb{E}\left[|Y(t_0)^D \det(L_t)| 1\left[ Y(t_0) > u \right]  \middle| \nabla Y(t) = 0 \right] p_{\nabla Y(t)}(0) \,dt
	\end{equation*}
	as $ \epsilon $ tends to 0. We can bound the lower order terms as 
	\begin{align*}
		\int_{B_r(t_0)} &\mathbb{E}\left[ \delta_{\epsilon}(\nabla Y(t))\left|p_t(Y(t_0)) \right|1\left[ W(t) > c/3, Y(t_0) > u \right]  \right] \,dt\\
		&\hspace{1.5cm}\leq\int_{B_r(t_0)} \mathbb{E}\left[ \delta_{\epsilon}(\nabla Y(t))\left|p_t(Y(t_0)) \right|1\left[ Y(t_0) > u \right]  \right] \,dt\\
		&\hspace{3cm}\underset{\epsilon \rightarrow 0}{\longrightarrow}
		\int_{B_r(t_0)} \mathbb{E}\left[ \left|p_t(Y(t_0)) \right|1\left[ Y(t_0) > u \right] | \nabla Y(t) = 0 \right] p_{\nabla Y(t)}(0)\,dt
	\end{align*}
	where for each $ t, $ $ p_t $ is a polynomial of degree $ D-1, $ whose coefficients are continuous functions, in $ t $, of the elements of $ L_t $ and $ V(t). $ The final convergence step follows by Lemma \ref{lem:adlerconv} and the Dominated Convergence Theorem.
\end{proof}

\begin{lemma}\label{lem:lowerorder}
	(Order of the lower order terms)
	Suppose that $Y$ is a mean-zero unit-variance Gaussian random field which is almost surely twice differentiable and let $V(t_0) = \nabla^2 Y(t_0) + Y(t_0)\Lambda(t_0)$. Let $p(y) = \sum_{j = 0}^k c_j y^j$ be a polynomial of degree $k$ whose coefficients $c_j$ are either constants or polynomials in the elements of $V(t_0)$. Then, as $u \rightarrow \infty$, 
	\begin{equation*}
		\mathbb{E}\left[ \left|p(Y(t_0)) \right|1\left[ Y(t_0) > u \right] | \nabla Y(t_0) = 0 \right] = O(u^{k-1}e^{-u^2/2}).
	\end{equation*}
\end{lemma}
\begin{proof}
	The random variables $Y(t_0)$, $\nabla Y(t_0)$ and $V(t_0)$ are jointly Gaussian. Since $Y$ has unit variance, $Y(t_0)$ is uncorrelated with $\nabla Y(t_0)$ and $\mathbb{E}\left( Y(t_0) \nabla^2 Y(t_0) \right) = -\Lambda(t_0)$, so that $Y(t_0)$ is also uncorrelated with $V(t_0)$. As such $Y(t_0)$ is independent of $(V(t_0), \nabla Y(t_0))$. It follows that, for $u > 0$,
	\begin{equation*}
		\mathbb{E}\left[ \left|p(Y(t_0)) \right|1\left[ Y(t_0) > u \right] | \nabla Y(t_0) = 0 \right] \leq \sum_{j = 0}^k \mathbb{E}\left[ |c_j| \, \middle| \, \nabla Y(t_0) = 0 \right] \int_u^{\infty} y^j \phi(y) \,dy,
	\end{equation*}
	where $\phi$ is the density of the standard normal distribution. Each of the conditional expectations is finite because Gaussian random variables have finite moments. Moreover, integrating by parts, $\int_u^{\infty} y^j \phi(y) \,dy = O(u^{j-1}e^{-u^2/2})$ as $u \rightarrow \infty$ for each $j \geq 0$, from which the result follows.
\end{proof}

\begin{lemma}\label{lem:denom}
(Order of the denominator) We can write  
\begin{equation*}
	\mathbb{E}\left[ \left| \det \nabla^2 Y(t_0)\right| 1[Y(t_0) > u, \nabla^2 Y(t_0) \prec 0] \middle| \nabla Y(t_0) = 0 \right]
\end{equation*}
as 
\begin{equation}\label{eq:denomexp}
	a_u u^{D-1}e^{-u^2/2} + O\left( u^{-1} \right) u^{D-1}e^{-u^2/2}
\end{equation}
where $ a_u $ is a real-valued sequence such that
\begin{equation*}
	(2\pi)^{-1/2}\det(\Lambda(t_0))\left( 1 - O(u^{-1}) \right) \leq a_u \leq (2\pi)^{-1/2}\det(\Lambda(t_0))\left( 1 + O(u^{-1}) \right).
\end{equation*}
\end{lemma}
\begin{proof}
	The result follows by arguing as in the proof of \cite{Adler1981}'s Theorem 6.3.1. See also the proof of Proposition \ref{prop:Chenggen} in Section \ref{proof:Chenggen}, which gives this expansion with $a_u = (2\pi)^{-1/2}\det(\Lambda(t_0))(1 + O(u^{-2}))$. 
\end{proof}
\subsubsection{Further helpful lemmas}
\begin{lemma}\label{lem:bound}
	Let $ Y $  be a Gaussian random field on a compact subset $  S'  $ of $ \mathbb{R}^D $ with continuous mean and variance. Then $ \sup_{t \in S'}\mathbb{E}\left[ \left| Y(t) \right|^D\right] < \infty$.
\end{lemma}
\begin{proof}
	Because of Gaussianity, $ \mathbb{E}\left[ \left| Y(t) \right|^D\right] $ is a continuous function of $ \mathbb{E}\left[ Y(t) \right] $ and $ \var(Y(t)) $ and so is a continuous function of $ t $ on $ S' $ and is therefore bounded as $ S' $ is compact.
\end{proof}
\noindent Note that the conditions of Lemma \ref {lem:bound} hold for mean-zero unit-variance fields. 

\begin{lemma}\label{epvol}
	Given an elliptic paraboloid of the form $ b - \frac{1}{2}t^T\Lambda t $, some positive definite matrix $\Lambda \in \mathbb{R}^{D\times D}$, the volume above the level 0 is $ \frac{2^{(D+2)/2}}{D+2}b^{\frac{D+2}{2}}\omega_D\det(\Lambda)^{-1/2} $ where $ \omega_D $ is the volume of the unit ball in $ \mathbb{R}^D. $ 
\end{lemma}
\begin{proof}
	The area of the cross-section of such a paraboloid at height $b - x$, for $0 \leq x \leq b$, is $(2x)^{D/2}\omega_D\det(\Lambda)^{-1/2}$. As such the volume is 
	\begin{equation*}
		\int_0^{b} (2x)^{D/2}\omega_D\det(\Lambda)^{-1/2} \,dx = \frac{2^{(D+2)/2}}{D+2}b^{\frac{D+2}{2}}\omega_D\det(\Lambda)^{-1/2}.
	\end{equation*}
\end{proof}

\begin{lemma}\label{lem:grf}
	Let $Y$ be an a.s. twice differentiable mean-zero variance one Gaussian random field on $S$, then for each $t \in S$ and each $y \in \mathbb{R}$ we have
	\begin{align*}
		&\mathbf{vech}(\nabla^2 Y(t)) \, | \, Y(t) = y, \nabla Y(t) = 0 \\
		&\hspace{1cm} \sim N\left( -y\mathbf{vech}(\Lambda(t)), \Omega(t) -	\mathbf{vech}(\Lambda(t))	\mathbf{vech}(\Lambda(t))^T - \Delta(t)\Lambda(t)^{-1}\Delta(t)^T\right).
	\end{align*}
\end{lemma}
\begin{proof}
	This follows uing the formula for the conditional normal since
	\begin{equation*}
		(-\mathbf{vech}(\Lambda(t)),\Delta(t))\pmatrix{1. 0;0.\Lambda(t)^{-1} }\pmatrix{y;0_{D}}  = -y\mathbf{vech}(\Lambda(t))
	\end{equation*}
	and for the variance,
	\begin{align*}
		\Omega(t) &- (-\mathbf{vech}(\Lambda(t)),\Delta(t))\pmatrix{1. 0;0.\Lambda(t)^{-1} }\pmatrix{-\mathbf{vech}(\Lambda(t))^T;\Delta(t)}\\
		&\hspace{3cm}= \Omega(t) - \mathbf{vech}(\Lambda(t))\mathbf{vech}(\Lambda(t))^T - \Delta(t)\Lambda(t)^{-1}\Delta(t)^T.
	\end{align*}
\end{proof}

\subsection{Proofs for Section \ref{S:deriv2}}

\subsubsection{Proof of Lemma \ref{lem:compchar}}
\begin{proof}
	\begin{align*}
		\mathbb{P}\left( A \, || \, \mathcal{M}_u(t_0) \right)  &= \limsup_{r\rightarrow 0}  \frac{\mathbb{P}\left( A \cap \mathcal{M}(B_r(t_0)), Y(t_0) > u \right)}{\mathbb{P}\left(\mathcal{M}(B_r(t_0)), Y(t_0) > u\right)}\\
		&=\limsup_{r\rightarrow 0}  \frac{\mathbb{P}(\mathcal{M}(B_r(t_0)), Y(t_0) > u) - \mathbb{P}\left( A^C \cap \mathcal{M}(B_r(t_0)), Y(t_0) > u \right)}{\mathbb{P}\left(\mathcal{M}(B_r(t_0)), Y(t_0) > u\right)}\\
		&= 1 - \liminf_{r\rightarrow 0}  \frac{\mathbb{P}\left( A^C \cap \mathcal{M}(B_r(t_0)), Y(t_0) > u \right)}{\mathbb{P}\left(\mathcal{M}(B_r(t_0)), Y(t_0) > u\right)} = 1 - 	\mathbb{P}_{\inf}\left( A^C \, || \, \mathcal{M}_u(t_0) \right).
	\end{align*}
	Arguing similarly we can see that $\mathbb{P}_{\inf}\left( A \, || \, \mathcal{M}_u(t_0) \right)  = 1 - \mathbb{P}\left( A^C \, || \, \mathcal{M}_u(t_0) \right) $.\\
	For the second result we have 
	$$		\mathbb{P}\left( A \cap B\, || \, \mathcal{M}_u(t_0) \right) + \mathbb{P}\left( A \cap B^C\, || \, \mathcal{M}_u(t_0) \right) \geq 
	\mathbb{P}\left( A\, || \, \mathcal{M}_u(t_0) \right).$$ Moreover $\mathbb{P}\left( A \cap B^C\, || \, \mathcal{M}_u(t_0) \right) \leq \mathbb{P}\left( B^C\, || \, \mathcal{M}_u(t_0) \right)$. As such 
	\begin{align*}
		\mathbb{P}\left( A \cap B\, || \, \mathcal{M}_u(t_0) \right)  &\geq \mathbb{P}\left( A \, || \, \mathcal{M}_u(t_0) \right) - \mathbb{P}\left( A \cap B^C\, || \, \mathcal{M}_u(t_0) \right)\\
		&\geq \mathbb{P}\left( A \, || \, \mathcal{M}_u(t_0) \right) - \mathbb{P}\left( B^C\, || \, \mathcal{M}_u(t_0) \right).
	\end{align*}
	Similarly, since the $\liminf$ of a difference is at least the $\liminf$ of the first term minus the $\limsup$ of the second, $\mathbb{P}_{\inf}\left( A \cap B\, || \, \mathcal{M}_u(t_0) \right) \geq \mathbb{P}_{\inf}\left( A \, || \, \mathcal{M}_u(t_0) \right) - \mathbb{P}\left( B^C\, || \, \mathcal{M}_u(t_0) \right)$. The monotonicity of $\mathbb{P}_{\inf}$ is immediate from the definition. 
\end{proof}

\subsubsection{Proof of Lemma \ref{lem:order}}
\begin{proof}
	Using the fact that $ 1 = \sum_{i = 0}^{\infty} 1[  \mu(B_r(t_0)) = i] $ and, for $ j \in \mathbb{N} \cup \left\lbrace 0 \right\rbrace $, letting $ p_j = \mathbb{P}(A, \mu(B_r(t_0)) = j)  $,
	we have:
	\begin{align*}
		\mathbb{E}\left[  \mu(B_r(t_0))\right. &\left.1[A] \right] - \mathbb{P}\left( \mu(B_r(t_0)) \geq 1, A \right) = \\
		&=\mathbb{E}\left[ \sum_{j = 1}^{\infty}j 1[A, \mu(B_r(t_0))  = j)] - \sum_{j = 1}^{\infty} 1[A, \mu(B_r(t_0))  = j )]\right]\\
		&= \sum_{j = 2}^{\infty} (j-1) p_j  \leq \sum_{j = 2}^{\infty} \frac{j(j-1)}{2}p_j = \frac{1}{2}\mathbb{E}\left[ \mu(B_r(t_0)) (\mu(B_r(t_0))  - 1)1[A] \right]\\
		&\leq \frac{1}{2}\mathbb{E}\left[ \mu(B_r(t_0)) (\mu(B_r(t_0))  - 1)\right] = o(r^{D})
	\end{align*} 
	where the last inequality holds as $ \mu(B_r(t_0)) \in \mathbb{N}_0$ so $ \mu(B_r(t_0))(\mu(B_r(t_0))-1) \geq 0 $ and
	\begin{equation*}
		\sum_{j = 2}^{\infty} \frac{j(j-1)}{2}p_j \leq \sum_{i = 2}^{\infty} \frac{j(j-1)}{2}\mathbb{P}\left( \mu(B_r(t_0)) = j \right) = \frac{1}{2}\mathbb{E}\left[ \mu(B_r(t_0)) (\mu(B_r(t_0))  - 1)\right] = o(r^D).
	\end{equation*}
	The final equality (establishing the $o(r^D)$ term) follows from Lemma 4.1 of \cite{Cheng2015}, which is stated for the number of critical points in a cube. To apply it, choose $\rho > 0$ such that the closed cube $Q = t_0 + [-\rho, \rho]^D$ lies in $B_\gamma(t_0) \cap B_\delta(t_0) \cap \text{int}(S)$, where $\gamma$ is as in Definition \ref{ass:tame} and $\delta$ is as in Definition \ref{def:c2plus}. On $Q$ the field $Y$ satisfies the conditions (C1) and (C2) of \cite{Cheng2015}, so Lemma 4.1 of \cite{Cheng2015}, applied to the restriction of $Y$ to $Q$, shows that $\mathbb{E}\left[ N_c(U_\epsilon)(N_c(U_\epsilon) - 1) \right] = o(\epsilon^D)$ as $\epsilon \rightarrow 0$, where $U_\epsilon$ is the open cube of side length $\epsilon$ centred at $t_0$ and $N_c(U_\epsilon)$ is the number of critical points of $Y$ in $U_\epsilon$. For $2r < \rho$ we have $B_r(t_0) \subset U_{2r}$ and $\mu(B_r(t_0)) \leq N_c(U_{2r})$. Since $x \mapsto x(x-1)$ is non-decreasing on $\mathbb{N}_0$, it follows that $\mathbb{E}\left[ \mu(B_r(t_0)) (\mu(B_r(t_0)) - 1) \right] \leq \mathbb{E}\left[ N_c(U_{2r})(N_c(U_{2r}) - 1) \right] = o((2r)^D) = o(r^D)$.
\end{proof}

\subsubsection{Proof of Proposition \ref{prop:Chenggen}}\label{proof:Chenggen}
\begin{proof}
	For $v \in \mathbb{R}$ let 
	\begin{equation*}
		N(v) := \mathbb{E}\left[ \left| \det \nabla^2 Y(t_0)\right| 1[Y(t_0) > v, \nabla^2 Y(t_0) \prec 0] \middle| \nabla Y(t_0) = 0 \right].
	\end{equation*}
	Applying Lemma \ref{lem:order} to the numerator and the denominator of the ratio in Definition \ref{def:HW}, and then Lemma \ref{lem:KR} (as in the proof of Theorem \ref{manpeakheight3}, taking $V_r = B_r(t_0)$), it follows that for each $u \in \mathbb{R}$ and each $w \geq 0$ the $\limsup$ in Definition \ref{def:HW} is a limit and that
	\begin{equation*}
		\mathbb{P}\left( Y(t_0) > u + w \, || \, \mathcal{M}_u(t_0)\right) = \frac{N(u+w)}{N(u)}.
	\end{equation*}
	This identity is exact for each pair $(u,w)$. As such, since $u + w \geq u$, it is sufficient to show that, as $v \rightarrow \infty$,
	\begin{equation}\label{eq:Nexp}
		N(v) = (2\pi)^{-1/2}\det(\Lambda(t_0)) v^{D-1}e^{-v^2/2}\left(1 + O(v^{-2})\right).
	\end{equation}
	To do so let $V = \nabla^2 Y(t_0) + Y(t_0)\Lambda(t_0)$. As in the proof of Lemma \ref{lem:lowerorder}, $Y(t_0)$ is independent of $(V, \nabla Y(t_0))$. Moreover, conditional on $\nabla Y(t_0) = 0$, $V$ is a mean-zero Gaussian random matrix; let $\mathbb{E}'$ denote expectation with respect to this conditional distribution. Then, writing $\Lambda = \Lambda(t_0)$ and letting $\phi$ be the density of the standard normal distribution,
	\begin{equation*}
		N(v) = \int_v^{\infty} \phi(y)\, \mathbb{E}'\left[ \left| \det(V - y\Lambda) \right| 1[V - y\Lambda \prec 0] \right] \,dy.
	\end{equation*}
	On the event $\lbrace V - y\Lambda \prec 0 \rbrace$ we have $\left| \det(V - y\Lambda) \right| = \det(y\Lambda - V)$, and we can expand
	\begin{equation*}
		\det(y\Lambda - V) = \det(\Lambda)y^D + \sum_{k = 0}^{D-1} b_k(V) y^k,
	\end{equation*}
	where each $b_k$ is a homogeneous polynomial of degree $D - k$ in the elements of $V$. In particular $b_{D-1}$ is linear and so $\mathbb{E}'\left[ b_{D-1}(V) \right] = 0$, which implies that $\mathbb{E}'\left[ \det(y\Lambda - V) \right] = \det(\Lambda)y^D(1 + O(y^{-2}))$ as $y \rightarrow \infty$ (see also Lemma 4.2 of \cite{Cheng2015}). Now let $\lambda_{\min} > 0$ be the smallest eigenvalue of $\Lambda$. The matrix $y\Lambda - V$ is positive definite whenever $\left\lVert V \right\rVert < \lambda_{\min}y$ and so, by the Cauchy-Schwarz inequality,
	\begin{equation*}
		\mathbb{E}'\left[ \left| \det(y\Lambda - V) \right| 1[V - y\Lambda \not\prec 0] \right] \leq \mathbb{E}'\left[ \det(y\Lambda - V)^2 \right]^{1/2}\mathbb{P}'\left( \left\lVert V \right\rVert \geq \lambda_{\min}y \right)^{1/2} = O(y^D e^{-cy^2})
	\end{equation*}
	for some $c > 0$, since $\left\lVert V \right\rVert$ has a Gaussian tail. Combining these results, 
	\begin{equation*}
		\mathbb{E}'\left[ \left| \det(V - y\Lambda) \right| 1[V - y\Lambda \prec 0] \right] = \det(\Lambda)y^D(1 + O(y^{-2})).
	\end{equation*}
	Finally, integrating by parts, $\int_v^{\infty} y^D \phi(y) \,dy = v^{D-1}\phi(v) + (D-1)\int_v^{\infty} y^{D-2} \phi(y) \,dy = v^{D-1}\phi(v)(1 + O(v^{-2}))$ and $\int_v^{\infty} y^{D-2} \phi(y) \,dy = O(v^{D-3}\phi(v))$, which establishes \eqref{eq:Nexp}.
\end{proof}

\subsubsection{Proof of Proposition \ref{prop:deriv2} }\label{AA:lemderiv2proof}
We first note that the second result follows immediately from the first result by applying Proposition \ref{lem:expdist}. Now in order to establish the first result, for any $ \eta > 0 $ and $ u \in \mathbb{R} $, define the event 
\begin{equation*}
	A_u(t_0) = \left\lbrace  \left\lVert \frac{\nabla^2 Y(t_0)}{Y(t_0)} + \Lambda(t_0) \right\rVert > \eta, Y(t_0) > u \right\rbrace.
\end{equation*}
Then, invoking HW conditioning,
\begin{align}
	\mathbb{P}&\left(  \left\lVert \frac{\nabla^2 Y(t_0)}{Y(t_0)} + \Lambda(t_0)  \right\rVert > \eta \, \Big|\Big| \mathcal{M}_u(t_0)\right)\\
	&\hspace{4cm}= \limsup_{r \rightarrow 0}\frac{\mathbb{P}\left( \left\lVert \frac{\nabla^2 Y(t_0)}{Y(t_0)} + \Lambda(t_0) \right\rVert > \eta, \mathcal{M}(B_r(t_0)), Y(t_0) > u \right)}{\mathbb{P}\left( \mathcal{M}(B_r(t_0)), Y(t_0) > u \right)}\\
	&\hspace{4cm}= \limsup_{r \rightarrow 0} \frac{\mathbb{E}\left[ \mu(B_r(t_0))1\left[A_u(t_0)\right]\right]+ o(r^D)}{\mathbb{E}\left[  \mu(B_r(t_0))1[Y(t_0) > u]\right] + o(r^D)}\\
	&\hspace{4cm}= \limsup_{r \rightarrow 0} \frac{r^{-D}\mathbb{E}\left[ \mu(B_r(t_0))1\left[A_u(t_0)\right]\right]}{r^{-D}\mathbb{E}\left[  \mu(B_r(t_0))1[Y(t_0) > u]\right]},\label{sdf}
\end{align}
where we have applied Lemma \ref{lem:order} twice. \\

Applying Lemma \ref{lem:upperbound}, taking $ A = A_u(t_0)$, we have 
\begin{equation*}
	\mathbb{E}\left[ \mu(B_r(t_0))1\left[A_u(t_0)\right]\right] \leq \liminf_{\epsilon \rightarrow 0}\int_{B_r(t_0)} \mathbb{E}\left[ \delta_{\epsilon}(\nabla Y(t))\left| \det(\nabla^2 Y(t)) \right| 1[A_u(t_0)]\right] \,dt.
\end{equation*}
 Now we have
	\begin{align*}
	A_u(t_0) &= \left\lbrace  \left\lVert \frac{\nabla^2 Y(t_0)}{Y(t_0)} + \Lambda(t_0) \right\rVert > \eta, Y(t_0) > u \right\rbrace \\
	&= \left\lbrace  \left\lVert \frac{\nabla^2 Y(t_0)}{Y(t_0)} - \frac{\nabla^2 Y(t)}{Y(t_0)} + \frac{\nabla^2 Y(t)}{Y(t_0)} + \Lambda(t_0) \right\rVert > \eta, Y(t_0) > u \right\rbrace \\
	&\subseteq \left\lbrace  \left\lVert \frac{\nabla^2 Y(t_0)}{Y(t_0)} - \frac{\nabla^2 Y(t)}{Y(t_0)}   \right\rVert + \left\lVert \frac{\nabla^2 Y(t)}{Y(t_0)} + \Lambda(t_0) \right\rVert > \eta, Y(t_0) > u \right\rbrace \\
	&\subseteq  \left\lbrace  \left\lVert \frac{\nabla^2 Y(t_0)}{Y(t_0)} - \frac{\nabla^2 Y(t)}{Y(t_0)}   \right\rVert  > \frac{\eta}{2}, Y(t_0) > u \right\rbrace\\
	&\hspace{1cm}\cup  \left\lbrace   \left\lVert \frac{\nabla^2 Y(t)}{Y(t_0)} + \Lambda(t_0) \right\rVert > \frac{\eta}{2}, Y(t_0) > u \right\rbrace\\
	&\subseteq  \left\lbrace  \left\lVert \nabla^2 Y(t_0) - \nabla^2 Y(t)  \right\rVert  > \frac{u\eta}{2}, Y(t_0) > u \right\rbrace\\
	&\hspace{1cm}\cup  \left\lbrace   \left\lVert \frac{\nabla^2 Y(t)}{Y(t_0)} + \Lambda(t_0) \right\rVert > \frac{\eta}{2}, Y(t_0) > u \right\rbrace\\
	&\subseteq  \left\lbrace \sum_{i,j ,k= 1}^D \sup_{s \in S'} |\nabla^3_{ijk}Y(s)|  > \frac{u\eta}{2r}, Y(t_0) > u \right\rbrace\\
	&\hspace{1cm}\cup  \left\lbrace   \left\lVert \frac{\nabla^2 Y(t)}{Y(t_0)} + \Lambda(t_0) \right\rVert > \frac{\eta}{2}, Y(t_0) > u \right\rbrace\\
	&\subseteq \bigcup_{i,j,k = 1}^D  \left\lbrace \sup_{s \in S'}|\nabla^3_{ijk}Y(s)|  > \frac{u\eta}{2rD^3}, Y(t_0) > u \right\rbrace\\
	&\hspace{1cm}\cup  \left\lbrace   \left\lVert \frac{\nabla^2 Y(t)}{Y(t_0)} + \Lambda(t_0) \right\rVert > \frac{\eta}{2}, Y(t_0) > u \right\rbrace.
\end{align*}
This follows since for $t \in B_r(t_0)$, where $S' := \mybar{B}_{\gamma/2}(t_0)$ is a fixed compact set and $r < \gamma/2$,
\begin{align*}
	 \left\lVert \nabla^2 Y(t_0) - \nabla^2 Y(t)  \right\rVert &= \left(\sum_{i,j = 1}^D \left( \frac{\partial^2Y(t_0)}{\partial x_i x_j} - \frac{\partial^2Y(t)}{\partial x_i x_j}  \right)^2\right)^{1/2}\\
	 &\leq \left( \sum_{i,j = 1}^D \sup_{s \in S'} \left\lVert \nabla|_{s} \frac{\partial^2Y}{\partial x_i x_j}  \right\rVert ^2  \lVert t - t_0 \rVert^2 \right)^{1/2} \\
	 &\leq \left( \sum_{i,j = 1}^D \sum_{k = 1}^D \sup_{s \in S'} (\nabla^3_{ijk} Y(s))^2 \right)^{1/2}\lVert t - t_0 \rVert \\
	 &\leq  r\sum_{i,j ,k= 1}^D \sup_{s \in S'} |\nabla^3_{ijk}Y(s)|.
\end{align*}
It follows that we can bound $\int_{B_r(t_0)} \mathbb{E}\left[ \delta_{\epsilon}(\nabla Y(t))\left| \det(\nabla^2 Y(t)) \right| 1[A_u(t_0)]\right] \,dt$ above by 
\begin{align*}
	&\sum_{i,j,k = 1}^D \int_{B_r(t_0)} \mathbb{E}\left[ \delta_{\epsilon}(\nabla Y(t))\left| \det(\nabla^2 Y(t)) \right| 1\left[ \sup_{s \in S'} |\nabla^3_{ijk}Y(s)|  > \frac{u\eta}{2rD^3}, Y(t_0) > u\right]\right] \,dt \\
	&\quad\quad+ \int_{B_r(t_0)} \mathbb{E}\left[ \delta_{\epsilon}(\nabla Y(t))\left| \det(\nabla^2 Y(t)) \right| 1\left[\left\lVert \frac{\nabla^2 Y(t)}{Y(t_0)} + \Lambda(t_0) \right\rVert > \frac{\eta}{2}, Y(t_0) > u\right]\right] \,dt. 
\end{align*}
Now for each $1\leq i,j,k \leq D$, applying Lemma \ref{Wlem} (defining $W(t) = W_{ijk}(t)$ and $L_t$ as in the lemma), we can bound 
\begin{equation*}
	r^{-D} \limsup_{\epsilon \rightarrow 0} \int_{B_r(t_0)} \mathbb{E}\left[ \delta_{\epsilon}(\nabla Y(t))\left| \det(\nabla^2 Y(t)) \right| 1\left[ \sup_{s \in S'} |\nabla^3_{ijk}Y(s)|  > \frac{u\eta}{2rD^3}, Y(t_0) > u\right]\right] \,dt 
\end{equation*}
above by 
\begin{align*}
	r^{-D}&\int_{B_r(t_0)}\mathbb{P}\left(3W(t) > \frac{u\eta}{2rD^3} \right) \mathbb{E}\left[|Y(t_0)^D \det(L_t)| 1\left[ Y(t_0) > u \right]  \middle|\nabla Y(t) = 0 \right]  \,dt\\
	&\hspace{1cm}+	r^{-D}\int_{B_r(t_0)} \mathbb{E}\left[ \left| \det(\nabla^2 Y(t)) \right|1\left[ |Y(t_0)| > \max\left(\frac{u\eta }{6r B D^3}, u\right)\right]  \middle| \nabla Y(t) = 0 \right] \,dt\\
	&\hspace{1cm}+	r^{-D}\int_{B_r(t_0)} \mathbb{E}\left[ \left|p_t(Y(t_0)) \right|1\left[ Y(t_0) > u \right] | \nabla Y(t) = 0 \right] \,dt,
\end{align*}
We can bound the first term of this above by 
\begin{equation*}
	\mathbb{P}\left(3 \sup_{t\in \mybar{B}_r(t_0)} W(t) > \frac{u\eta}{2rD^3} \right)r^{-D}\int_{B_r(t_0)}  \mathbb{E}\left[|Y(t_0)^D \det(L_t)| 1\left[ Y(t_0) > u \right]  \middle|\nabla Y(t) = 0 \right]  \,dt.
\end{equation*}
 Here, to reduce notation, we omit the factor $p_{\nabla Y(t)}(0)$ which each integrand in Lemma \ref{Wlem} carries. This factor is continuous in $t$ and so, after the limit as $r \rightarrow 0$, it is equal to $p_{\nabla Y(t_0)}(0)$. The same factor appears in the limit of the denominator (by the Kac-Rice formula) and so it cancels in the ratio. Without loss of generality we can assume that $u > 0$. As such taking limits as $r \rightarrow 0$, this term converges to zero as $r \rightarrow 0$ since the integral converges by Lesbesgue's Continuity Theorem and we have $	\mathbb{P}\left(3 \sup_{t\in \mybar{B}_r(t_0)} W(t) >  \frac{u\eta}{2rD^3}\right) \rightarrow 0$. For the second term, for any $ r > 0$ and $K > 0 $ for $ r < 1/K$ we can bound it above by 
\begin{equation*}
	r^{-D}\int_{B_r(t_0)} \mathbb{E}\left[ \left| \det(\nabla^2 Y(t)) \right|1\left[ |Y(t_0)| > \max\left(\frac{u\eta K}{6B D^3}, u\right)\right]  \middle| \nabla Y(t) = 0 \right] \,dt
\end{equation*}
taking limits, applying  Lebesgue's Continuity Theorem,  this converges to 
\begin{equation*}
	\mathbb{E}\left[ \left| \det(\nabla^2 Y(t_0)) \right|1\left[ |Y(t_0)| > \max\left(\frac{u\eta K}{6B D^3}, u\right)\right]  \middle| \nabla Y(t_0) = 0 \right]
\end{equation*}
This holds for all $K > 0$ so taking the limit as $K \rightarrow \infty$ it follows that the limit of the middle term is 0 as $r \rightarrow 0$. Finally the third term converges to $$\mathbb{E}\left[ \left|p_{t_0}(Y(t_0)) \right|1\left[ Y(t_0) > u \right] | \nabla Y(t_0) = 0 \right]$$ by Lebesgue's Continuity Theorem and is thus $O(u^{D-2}e^{-u^2/2})$ by Lemma \ref{lem:lowerorder}.

We now justify the applications of Lebesgue's Continuity Theorem above, and treat the limit of the second term in the bound for $\int_{B_r(t_0)} \mathbb{E}\left[ \delta_{\epsilon}(\nabla Y(t))\left| \det(\nabla^2 Y(t)) \right| 1[A_u(t_0)]\right] \,dt$, which was not considered above. Fix $0 < r_0 < \min(\gamma/2, \gamma')$, where $\gamma'$ is as in Lemma \ref{lem:KR}, such that Lemma \ref{Wlem} applies with $r = r_0$, and take $r \leq r_0$. For such $r$ the constants $A$ and $B$ of Lemma \ref{Wlem} are at most their values for $r_0$, since the suprema which define them are taken over smaller sets, and so the bounds above also hold with the values of $A$ and $B$ for $r_0$. After the limit as $\epsilon \rightarrow 0$ (taken using Lemma \ref{lem:adlerconv} and the Dominated Convergence Theorem as in the proof of Lemma \ref{Wlem}), each integrand above has the form $G(t) = \mathbb{E}\left[ h_t(\nabla^2 Y(t), Y(t_0)) \middle| \nabla Y(t) = 0 \right] p_{\nabla Y(t)}(0)$ for $t \in B_{r_0}(t_0)$, where $h_t(x, y)$ is measurable, continuous in $t$ for each $(x, y)$ and bounded by a polynomial in $(x, y)$ uniformly in $t \in B_{r_0}(t_0)$. For example, for the second term $h_t(x, y) = |\det x| 1\left[ \left\lVert x/y + \Lambda(t_0) \right\rVert > \eta/2, y > u \right]$. As in the proof of Lemma \ref{lem:KR}, the conditional density of $(\nabla^2 Y(t), Y(t_0))$ given $\nabla Y(t) = 0$ converges pointwise to the conditional density at $t_0$ as $t \rightarrow t_0$, and is bounded above by a constant multiple of a fixed Gaussian density for $t$ close to $t_0$. As such the Dominated Convergence Theorem implies that $G(t) \rightarrow G(t_0)$ as $t \rightarrow t_0$, and so $r^{-D}\int_{B_r(t_0)} G(t) \,dt \rightarrow \text{vol}(B_1(0)) G(t_0)$ as $r \rightarrow 0$. The constant $\text{vol}(B_1(0))$ also appears in the limit of the denominator (by Lemma \ref{lem:KR}) and so cancels in the ratio; to reduce notation we omit it. In particular, $r^{-D}$ times the second term converges to the numerator of the second term in the bound below. Finally, in the first term, $W(t)$ does not depend on $r$ (see its definition in Lemma \ref{Wlem}), so for $r \leq r_0$, $\sup_{t \in \mybar{B}_r(t_0)} W(t) \leq \sup_{s \in S'} |\nabla^3_{ijk}Y(s)| + A\sup_{t \in \mybar{B}_{r_0}(t_0)}\left\lVert \nabla Y(t)\right\rVert + B|Y(t_0)|$, where $A$ and $B$ are as in Lemma \ref{Wlem} with $r_0$ in place of $r$. This bound is almost surely finite and does not depend on $r$, and so the probability in the first term converges to zero as $r \rightarrow 0$.

As such, dividing by $\mathbb{P}\left( \mathcal{M}(B_r(t_0)), Y(t_0) > u \right)$ and taking the limit as $r \rightarrow 0$, we have
\begin{align*}
	\mathbb{P}&\left(  \left\lVert \frac{\nabla^2 Y(t_0)}{Y(t_0)} + \Lambda(t_0) \right\rVert> \eta|| \mathcal{M}_u(t_0)\right) \\
	&\quad\quad\leq \frac{D^3\mathbb{E}\left[ \left|p_{t_0}(Y(t_0)) \right|1\left[ Y(t_0) > u \right] | \nabla Y(t_0) = 0 \right]}{\mathbb{E}\left[ \left| \det( \nabla^2 Y(t_0))\right| 1[Y(t_0) > u, \nabla^2 Y(t_0) \prec 0] \middle| \nabla Y(t_0) = 0 \right]}
	\\&\quad\quad\quad\quad+\frac{\mathbb{E}\left[\left| \det(\nabla^2 Y(t_0)) \right| 1\left[  \left\lVert \frac{\nabla^2 Y(t_0)}{Y(t_0)} + \Lambda(t_0) \right\rVert > \frac{\eta}{2}, Y(t_0) > u \right] \middle| \nabla Y(t_0) = 0 \right]}{\mathbb{E}\left[ \left| \det( \nabla^2 Y(t_0))\right| 1[Y(t_0) > u, \nabla^2 Y(t_0) \prec 0] \middle| \nabla Y(t_0) = 0 \right]}.
\end{align*}
Applying Lemma \ref{lem:denom}, $\mathbb{E}\left[ \left| \det( \nabla^2 Y(t_0))\right| 1[Y(t_0) > u, \nabla^2 Y(t_0) \prec 0] \middle| \nabla Y(t_0) = 0 \right]$ is of order $u^{D-1}e^{-u^2/2}$.  Taking the limit as $u \rightarrow \infty$ it follows that the first term converges to zero.

Instead for the second term, let us consider the numerator since the order of the denominator is known. To reduce notation we write $\eta$ in place of $\eta/2$ in what follows. To do so let $ V = \nabla^2 Y(t_0) + \Lambda(t_0)Y(t_0) $, then the distribution of $ V $ conditional on $ \nabla Y(t_0) = 0 $ is Gaussian and is independent of $ Y(t_0) $ (with pdf $p'_{V} := p_{V|\nabla Y(t_0) = 0} $). We can thus write (and expand as in \cite{Adler1981} Theorem 6.3.1) the numerator of the second term as
\begin{align*}
	&\int_{u}^{\infty} \phi(y) \int_{\mathbb{R}^{D(D+1)/2}} \left|\det\left( v - y\Lambda(t_0)\right)\right| 1\left[ \left\lVert v\right\rVert > y\eta\right] p'_V(v) \,dv \,dy\\
	\\
	& \leq \int_{u}^{\infty} \phi(y) \int_{\mathbb{R}^{D(D+1)/2}} 1\left[ \left\lVert v \right\rVert > y \eta \right] \sum_{k = 0}^D \left| b_k(v) \right| y^k p'_V(v) \, dv\,dy\\
	&\leq \mathbb{P}\left( \left\lVert V \right\rVert > u\eta \middle| \nabla Y(t_0) = 0  \right)\left| b_D \right|\int_u^{\infty} y^D\phi(y)  \,dy \\
	&\hspace{3cm} + \sum_{k = 0}^{D-1} \int_{\mathbb{R}^{D(D+1)/2}} \left| b_k(v) \right|p'_V(v) \,dv \int_u^{\infty} y^k \phi(y)  \,dy
\end{align*}
since $ Y(t_0) $ is independent of $ \nabla Y(t_0) $. Here we have expanded the determinant in terms of some polynomials $ b_k, k = 0, 1\dots, D $. The last inequality holds because $ y \geq u $ implies that $ 1\left[ \left\lVert v \right\rVert > y \eta \right] \leq 1\left[ \left\lVert v \right\rVert > u \eta \right]$ and uses the fact that $ b_D = (-1)^D\det(\Lambda(t_0))$ is a constant and doesn't depend on $ v$ as
\begin{equation*}
	\det\left( v - y \Lambda(t_0)\right) = (-1)^D\det(\Lambda(t_0))\det\left( y - \Lambda(t_0)^{-1}v\right).
\end{equation*}
Arguing as in the proof of \cite{Adler1981} Theorem 6.3.1, we can expand the bound as
\begin{equation}\label{eq:numexp}
	\det(\Lambda(t_0))\mathbb{P}\left( \left\lVert V \right\rVert > u\eta \middle| \nabla Y(t_0) = 0 \right)\left( \frac{1}{2\pi} \right)^{1/2}u^{D-1}e^{-u^2/2} + O\left( u^{-1} \right) u^{D-1}e^{-u^2/2}.
\end{equation}

Instead the denominator of the second term has the form specified by Lemma \ref{lem:denom}. Taking ratios, the numerator and the denominator are dominated by their leading terms as $ u \rightarrow \infty$. In particular, $ \mathbb{P}\left( \left\lVert V \right\rVert > u\eta \middle| \nabla Y(t_0) = 0  \right) \conv 0 $ and the sequence $a_u$ (from Lemma \ref{lem:denom}) converges to $ (2\pi)^{-1/2}\det(\Lambda(t_0)) $ as $ u \rightarrow \infty$ so the ratio converges to 0 as $ u \rightarrow \infty $, as required.

\subsubsection{Proof of Proposition \ref{prop:deriv1}}\label{AA:deriv1proof}
The proof proceeds in a similar fashion to that of Proposition \ref{prop:deriv2}. For, $ u > 0 $ let \\$ A_u'(t_0) = \left\lbrace  \left\lVert  \nabla Y(t_0) \right\rVert > \eta, Y(t_0) > u \right\rbrace $, then
\begin{equation}\label{eqdiv}
\mathbb{P}\left( \left\lVert  \nabla Y(t_0) \right\rVert > \eta \, || \, \mathcal{M}_u(t_0)\right) 
= \lim_{r \rightarrow 0} 
\frac{r^{-D}\mathbb{E}\left[ \mu(B_r(t_0))1\left[A_u'(t_0)\right]\right]}
{r^{-D}\mathbb{E}\left[  \mu(B_r(t_0))1[Y(t_0) > u]\right]}
\end{equation}
Arguing as before, we can write the numerator as 
\begin{equation}\label{eq:deriv1lim}
r^{-D}\liminf_{\epsilon \rightarrow 0}\int_{B_r(t_0)}\mathbb{E}\left[ \delta_{\epsilon}(\nabla Y(t))\left| \det(\nabla^2 Y(t)) \right| 1[A_u'(t_0)] \right]\,dt.
\end{equation}
in order to obtain an upper bound. Now for each $t \in B_r(t_0)$,
\begin{align*}
1&\left[ A_u'(t_0)\right] = 1\left[ \left\lVert \nabla Y(t_0) \right\rVert  > \eta, \left\lVert \nabla Y(t_0) - \nabla Y(t) \right\rVert > \frac{\eta}{2},  Y(t_0) > u\right] \\
&\hspace{1cm} + 1\left[ \left\lVert \nabla Y(t_0) \right\rVert  > \eta, \left\lVert \nabla Y(t_0) - \nabla Y(t) \right\rVert \leq \frac{\eta}{2}, Y(t_0) > u \right]\\
&\leq 1\left[ D r\sup_{ij, s \in S'} |\nabla^2_{ij} Y(s)| > \frac{\eta}{2}, Y(t_0) > u \right]\\
&\hspace{1cm} + 1\left[ \left\lVert \nabla Y(t) \right\rVert > \frac{\eta}{2}, Y(t_0) > u \right],
\end{align*}
since $||t - t_0|| \leq r$ on $B_r(t_0)$. Here $S' := \mybar{B}_{\gamma/2}(t_0)$ and we take $r < \gamma/2$. As such we can bound the integral in \eqref{eq:deriv1lim} by
\begin{align*}
&r^{-D}\int_{B_r(t_0)}\mathbb{E}\left[ \delta_{\epsilon}(\nabla Y(t))\left| \det(\nabla^2 Y(t)) \right| 1\left[  \sup_{ij, s \in S'} |\nabla^2_{ij} Y(s)| > \frac{\eta}{2Dr}, Y(t_0) > u  \right] \right]\,dt \\
&\hspace{0.5cm} +r^{-D}\int_{B_r(t_0)}\mathbb{E}\left[ \delta_{\epsilon}(\nabla Y(t))\left| \det(\nabla^2 Y(t)) \right|  1\left[ \left\lVert \nabla Y(t) \right\rVert  > \frac{\eta}{2}, Y(t_0) > u \right]\right]\,dt.
\end{align*}
For $ \epsilon < \frac{\eta}{2}$ the second term is 0. Moreover, arguing as in the proof of Lemma \ref{nabla3}, the first term can be bounded above by 
	\begin{align*}
	&r^{-D}\int_{B_r(t_0)} \mathbb{E}\left[ \delta_{\epsilon}(\nabla Y(t))\left| \det(\nabla^2 Y(t)) \right|1\left[ 3 W'(t) > \frac{\eta}{2Dr}, Y(t_0) > u \right]  \right] \,dt\\
	&\hspace{0.5cm}+ r^{-D}\int_{B_r(t_0)} \mathbb{E}\left[ \delta_{\epsilon}(\nabla Y(t))\left| \det(\nabla^2 Y(t)) \right|1\left[ 3A'\left\lVert \nabla Y(t)\right\rVert > \frac{\eta}{2Dr}, Y(t_0) > u \right]  \right] \,dt\\
	&\hspace{0.5cm}+ r^{-D}\int_{B_r(t_0)} \mathbb{E}\left[ \delta_{\epsilon}(\nabla Y(t))\left| \det(\nabla^2 Y(t)) \right|1\left[ 3B'|Y(t_0)| > \frac{\eta}{2Dr}, Y(t_0) > u \right]  \right] \,dt
\end{align*}
where $W'(t) = \sup_{s \in S'} \left| \nabla^{2}_{ij}Y(s) - a_{t,s}\nabla Y(t)  -b_s Y(t_0) \right|$ for each $1 \leq i,j \leq D$ (the bound is then summed over $i,j$), and where $a_{t,s}$, $b_s$, $A'$ and $B'$ are defined as in Lemma \ref{Wlem} and its proof with $\nabla^2_{ij}Y(s)$ in place of $\nabla^3_{ijk}Y(s)$. Taking the limit as $\epsilon \rightarrow 0$ we obtain the following upper bound on \eqref{eq:deriv1lim}:
\begin{align*}
	&r^{-D}\int_{B_r(t_0)}\mathbb{P}\left(3 W'(t) > \frac{\eta}{2Dr}\right) \mathbb{E}\left[|Y(t_0)^D \det(L_t)| 1\left[ Y(t_0) > u \right]  \middle|\nabla Y(t) = 0 \right]  \,dt\\ &
\hspace{1cm}+r^{-D}\int_{B_r(t_0)} \mathbb{E}\left[\left| \det(\nabla^2 Y(t)) \right| 1\left[ 3 B'|Y(t_0)| > \frac{\eta}{2Dr} ,     Y(t_0) > u \right]  \middle|\nabla Y(t) = 0 \right]  \,dt\\ &\hspace{4cm}+ 
	r^{-D}\int_{B_r(t_0)} \mathbb{E}\left[ \left|p_t(Y(t_0)) \right|1\left[ Y(t_0) > u \right] | \nabla Y(t) = 0 \right] \,dt 
\end{align*}
As in the proof of Proposition \ref{prop:deriv2}, we omit the factor $p_{\nabla Y(t)}(0)$ in each integrand, which cancels in the ratio after the limit as $r \rightarrow 0$. We take the limit as $r \rightarrow 0$ using the continuity argument given in the proof of Proposition \ref{prop:deriv2}. For the first term, fix $r_0$ as in the proof of Proposition \ref{prop:deriv2} (so that Lemma \ref{Wlem} applies with $r = r_0$ and $r_0 < \gamma'$); as there, the constants $A'$ and $B'$ may be taken to be their values for $r_0$. As there, $W'(t)$ does not depend on $r$, and for $r \leq r_0$ the first term is bounded above by $\mathbb{P}\left( 3\sup_{t \in \mybar{B}_{r_0}(t_0)} W'(t) > \frac{\eta}{2Dr} \right) r^{-D}\int_{B_r(t_0)} \mathbb{E}\left[|Y(t_0)^D \det(L_t)| 1\left[ Y(t_0) > u \right]  \middle|\nabla Y(t) = 0 \right] \,dt$. Here the supremum is almost surely finite, so the probability converges to zero, while the integral term converges. For the second term, given $K > 0$, for $r < 1/K$ the indicator is bounded above by $1\left[ 3B'|Y(t_0)| > \frac{\eta K}{2D}, Y(t_0) > u \right]$, and so as $r \rightarrow 0$ the second term is bounded above by a limit which is equal to $\mathbb{E}\left[\left| \det(\nabla^2 Y(t_0)) \right| 1\left[ 3B'|Y(t_0)| > \frac{\eta K}{2D}, Y(t_0) > u \right] \middle|\nabla Y(t_0) = 0 \right]$ (this is zero if $B' = 0$). This holds for all $K > 0$, and the right hand side converges to zero as $K \rightarrow \infty$ by the Dominated Convergence Theorem. As such the first two terms converge to zero as $r \rightarrow 0$. The third term is $O(u^{D-2}e^{-u^2/2})$ and so is negligible with respect to the denominator in the limit which converges and has a highest order term of the form $u^{D-1}e^{-u^2/2}$. As such it follows that $\mathbb{P}\left( \left\lVert  \nabla Y(t_0) \right\rVert > \eta || \mathcal{M}_u(t_0)\right) \rightarrow 0$ as $ u \rightarrow \infty$ as required.

\subsubsection{Proof of Lemma \ref{nabla3}}
\begin{proof}
	For each $u \in\mathbb{R}$, let $$ A_u' = \left\lbrace \sup_{s \in S'} \left| \nabla^3_{ijk}Y(s) \right| > f(u), Y(t_0) > u \right\rbrace. $$ Then, applying Lemma \ref{lem:order}, we have
	\begin{align}
		&\mathbb{P}\left( \sup_{s \in S'} \left| \nabla^3_{ijk}Y(s) \right| > f(u) \, \Big|\Big| \, \mathcal{M}_u(t_0) \right) \nonumber \\
		&\hspace{3cm}=\limsup_{r \rightarrow 0} \frac{\mathbb{P}\left(  \sup_{s \in S'} \left| \nabla^3_{ijk}Y(s) \right| > f(u), \mathcal{M}_u(B_r(t_0)) \right)}{\mathbb{P}\left( \mathcal{M}_u(B_r(t_0)) \right)} \nonumber \\
		&\hspace{3cm}= \limsup_{r \rightarrow 0} \frac{\mathbb{E}\left[ \mu(B_r(t_0))1[A_u'] \right] + o(r^D)}{\mathbb{E}\left[ \mu(B_r(t_0))1[ Y(t_0) > u ]\right] + o(r^D)} \label{eq:rat2}
	\end{align}
	where in particular, by Lemma \ref{lem:upperbound},
	\begin{equation*}
		\mathbb{E}\left[\mu(B_r(t_0))1[A_u'] \right] \leq \liminf_{\epsilon \rightarrow 0}\mathbb{E}\left[ N_{\epsilon} 1[A_u'] \right].
	\end{equation*}
	where $ N_{\epsilon} $ is defined as in the proof of Lemma \ref{lem:upperbound}. For $ \epsilon > 0 $,
	\begin{align*}
		\mathbb{E}\left[ N_{\epsilon} 1[A_u'] \right] &\leq \int_{B_r(t_0)} \mathbb{E}\left[ \delta_{\epsilon}(\nabla Y(t))\left| \det(\nabla^2 Y(t)) \right|1[A_u'] \right] \,dt\\
		&\leq \int_{B_r(t_0)} \mathbb{E}\left[ \delta_{\epsilon}(\nabla Y(t))\left| \det(\nabla^2 Y(t)) \right|1\left[ \sup_{s \in S'} \left| \nabla^3_{ijk}Y(s) \right| > f(u), Y(t_0) > u \right]  \right] \,dt.
	\end{align*}
	Applying Lemma \ref{Wlem}, defining $W(t) = W_{ijk}(t)$ as in the statement of the lemma (and, as in the proof of Proposition \ref{prop:deriv2}, omitting the factor $p_{\nabla Y(t)}(0)$ in each integrand, which cancels in the ratio after the limit as $r \rightarrow 0$), we have
	\begin{align*}
		&\limsup_{\epsilon \rightarrow 0} \int_{B_r(t_0)} \mathbb{E}\left[ \delta_{\epsilon}(\nabla Y(t))\left| \det(\nabla^2 Y(t)) \right|1\left[ \sup_{s \in S'} \left| \nabla^3_{ijk}Y(s) \right| > f(u), Y(t_0) > u \right]  \right] \,dt \\
		&\hspace{1cm}\leq \int_{B_r(t_0)}\mathbb{P}\left(3 W(t) > f(u) \right) \mathbb{E}\left[|Y(t_0)^D \det(L_t)| 1\left[ Y(t_0) > u \right]  \middle|\nabla Y(t) = 0 \right]  \,dt\\
		&\hspace{2cm}+\int_{B_r(t_0)} \mathbb{E}\left[ \left| \det(\nabla^2 Y(t)) \right|1\left[ |Y(t_0)| > \max( f(u) B^{-1}/3, u)\right]  \middle| \nabla Y(t) = 0 \right] \,dt\\
		&\hspace{4cm}+\int_{B_r(t_0)} \mathbb{E}\left[ \left|p_t(Y(t_0)) \right|1\left[ Y(t_0) > u \right] | \nabla Y(t) = 0 \right] \,dt.
	\end{align*}
	The middle term can be seen to be $ O(f(u)^{D-1}e^{-f(u)^2/18B^2}) $ by arguing as in the proof of Lemma \ref{lem:denom}. As such, combining these bounds over all $i,j,k$, it follows that $ \mathbb{E}\left[ \mu(B_r(t_0))1[A_u'] \right] $ is bounded above by
	\begin{align*}
		\int_{B_r(t_0)}\mathbb{P}\left(3 W(t) > f(u)\right)& \mathbb{E}\left[|Y(t_0)^D \det(L_t)| 1\left[ Y(t_0) > u \right]  \middle|\nabla Y(t) = 0 \right]  \,dt\\ &+ 
		\int_{B_r(t_0)} \mathbb{E}\left[ \left|p_t(Y(t_0)) \right|1\left[ Y(t_0) > u \right] | \nabla Y(t) = 0 \right] \,dt 
	\end{align*}
	plus lower order terms.	Fix $r_0 > 0$ such that Lemma \ref{Wlem} applies with $r = r_0$. For $r < r_0$ and $t \in B_r(t_0)$ we have $\mathbb{P}\left(3 W(t) > f(u)\right) \leq \mathbb{P}\left( 3\sup_{t' \in \mybar{B}_{r_0}(t_0)} W(t') > f(u) \right)$. It follows, applying Lebesgue's Continuity Theorem, that we can bound $ \lim_{r \rightarrow 0} r^{-D}\mathbb{E}\left[ \mu(B_r(t_0))1[A_u'] \right]  $ by
	\begin{align*}
		\mathbb{P}\left( \sup_{t \in \mybar{B}_{r_0}(t_0)} W(t) > \frac{f(u)}{3} \right) &\mathbb{E}\left[|Y(t_0)^D \det(\Lambda(t_0))| 1\left[ Y(t_0) > u \right]  \middle| \nabla Y(t_0) = 0 \right]\\
		&+ \mathbb{E}\left[ \left|p_0(Y(t_0)) \right|1\left[ Y(t_0) > u \right] | \nabla Y(t_0) = 0 \right]
	\end{align*}
	since $ L_{t_0} = \mathbb{E}\left(Y(t_0)\nabla^2 Y(t_0)\right) = -\Lambda(t_0) $. By Lemma \ref{lem:lowerorder}, $$\mathbb{E}\left[ \left|p_0(Y(t_0)) \right|1\left[ Y(t_0) > u \right] | \nabla Y(t_0) = 0 \right]$$ is $O(u^{D-2}e^{-u^2/2})$. Now, since $ Y(t_0) $ is independent of $ \nabla Y(t_0), $ it follows that
	\begin{equation*}
		\mathbb{E}\left[|Y(t_0)^D | 1\left[ Y(t_0) > u \right]  \middle| \nabla Y(t_0) = 0 \right] = 	\mathbb{E}\left[|Y(t_0)^D | 1\left[ Y(t_0) > u \right] \right] = \int_{u}^{\infty} y^D \phi(y) \,dy.
	\end{equation*}
	and so the highest order term in the numerator is
	\begin{equation*}
		\det(\Lambda(t_0))\mathbb{P}\left( \sup_{t \in \mybar{B}_{r_0}(t_0)} W(t) > \frac{f(u)}{3} \right)\left( \frac{1}{2\pi} \right)^{1/2}u^{D-1}e^{-u^2/2}.
	\end{equation*}
	The highest order term in the denominator of  \eqref{eq:rat2} is of order $ u^{D-1}e^{-u^2/2} $, see Lemma \ref{lem:denom}. As such it follows that the lower order terms in the numerator are negligible in the limit as $ u \rightarrow \infty$ including the $O(f(u)^{D-1}e^{-f(u)^2/18B^2}) $ term discussed previously as $f(u) = \omega(u)$. Considering on the highest order term of the numerator then, it follows that \eqref{eq:rat2} goes to zero as $ u \rightarrow \infty $ because $ \mathbb{P}\left( \sup_{t \in \mybar{B}_{r_0}(t_0)} W(t) > \frac{f(u)}{3} \right)$ converges to 0 as $u \rightarrow \infty$, since $\sup_{t \in \mybar{B}_{r_0}(t_0)} W(t)$ is almost surely finite. This establishes the result.
\end{proof}

\subsection{Proofs for Section \ref{S:Gform}}
\subsubsection{Proof of Theorem \ref{thm:flim}}\label{proof:flim}
Here we continue the proof of Theorem \ref{thm:flim}. See the main text for the first part of the proof. 
\begin{proof}
	$ Y $ is $C^3$ and so Taylor expanding about $ s_0 \in S$, for each $ s \in \mybar{B}_{\gamma/2}(0), $
	\begin{align*}
	Y(s)& = Y(s_0) + (s-s_0)^T \nabla Y(s_0) + \frac{1}{2} (s-s_0)^T \nabla^2 Y(s_0) (s-s_0) \\
	& \hspace{2cm} + \frac{1}{6}\sum_{i,j,k = 1}^D (s - s_0)_i(s - s_0)_j(s - s_0)_k \nabla_{ijk}^3 Y(s^*)
	\end{align*}
	for some $ s^* \in B_{\left\lVert s - s_0 \right\rVert}(s_0) $. Taking $ s = tu^{-1} $ and expanding about $ s_0 = 0 $, we see that 
	\begin{align}
	\sup_{t \in E} &\left| u(Y(t/u) - Y(0)) - t^T\nabla Y(0) -  \frac{t^T\nabla^2Y(0)t}{2u} \right|\\
	&\hspace{3.5cm}= \frac{1}{6u^2}\sup_{t \in E} \left|\sum_{i,j,k = 1}^D t_it_jt_k \nabla_{ijk}^3 Y(s^*(t)) \right|\label{eq:do}\\
	&\hspace{3.5cm}\leq \frac{h^3}{6u^2} \sum_{i,j,k = 1}^D\sup_{s \in \bar{B}_{\gamma/2}(0)} \left| \nabla^3_{ijk}Y(s) \right|,
	\end{align}
	where for each $ t \in E, $ $ s^*(t) \in B_{\left\lVert tu^{-1} \right\rVert}(0) \subseteq \mybar{B}_{\gamma/2}(0)$, recalling that $ h = \text{diam}(E)$. As such
	\begin{align*}
		&\mathbb{P}\left( \sup_{t \in E} \left|  u(Y(t/u) - Y(0)) -t^T\nabla Y(0) -  \frac{t^T\nabla^2Y(0)t}{2u}   \right| > \frac{\eta}{3} \, \Big|\Big| \, \mathcal{M}_{u}(0) \right)\\
		&\hspace{3cm}\leq 
		\mathbb{P}\left( \frac{h^3}{6u^2} \sum_{i,j,k = 1}^D\sup_{s \in \bar{B}_{\gamma/2}(0)} \left| \nabla^3_{ijk} Y(s) \right| > \frac{\eta}{3}  \, \Big|\Big| \, \mathcal{M}_{u}(0) \right)\\
		&\hspace{3cm}\leq 
		\sum_{i,j,k = 1}^D \mathbb{P}\left( \sup_{s \in \bar{B}_{\gamma/2}(0)} \left| \nabla^3_{ijk}Y(s) \right| > \frac{6u^2\eta}{3h^3D^3}  \, \Big|\Big| \, \mathcal{M}_{u}(0) \right).
	\end{align*}
	This converges to zero as $u \rightarrow \infty$ by muliple applications of Lemma \ref{nabla3}.
	\end{proof}

\subsection{Proofs for Section \ref{SS:manifold}}

\subsubsection{Supporting Lemmas}
\begin{lemma}\label{lem:lem2}
	(The volume of balls of the Riemannian metric) For each $t \in \mathcal{S} $, let $(\mathcal{V}, \varphi)$ be a $C^3$ chart containing $t$. Then $Vol(\varphi(U_r(t))) \asymp r^D$ as $r \rightarrow 0$, i.e. there exist constants $0 < C_1 \leq C_2$ such that $C_1 r^D \leq Vol(\varphi(U_r(t))) \leq C_2 r^D$ for all sufficiently small $r$. Moreover $\text{diam}(\varphi(U_r(t))) \asymp r$ as $r \rightarrow 0$.
\end{lemma}
\begin{proof}
	Let $x_0 = \varphi(t)$ and let $G^\varphi$ denote the metric matrix in the chart. Since $G^\varphi$ is continuous and positive definite we can choose $\rho > 0$ and constants $0 < c_1 \leq c_2$ such that $\mybar{B}_\rho(x_0) \subset \varphi(\mathcal{V})$ and $c_1 \lVert v \rVert^2 \leq v^T G^\varphi(\varphi^{-1}(x)) v \leq c_2 \lVert v \rVert^2$ for all $x \in \mybar{B}_\rho(x_0)$ and all $v \in \mathbb{R}^D$. Given $x \in B_\rho(x_0)$, the pre-image under $\varphi$ of the straight line from $x_0$ to $x$ is a path from $t$ to $\varphi^{-1}(x)$ whose length with respect to $g$ is at most $\sqrt{c_2}\lVert x - x_0 \rVert$, and so $d_g(t, \varphi^{-1}(x)) \leq \sqrt{c_2}\lVert x - x_0 \rVert$. Conversely consider a path in $\mathcal{S}$ which starts at $t$ and ends at a point $s$. If the path stays within $\varphi^{-1}(B_\rho(x_0))$ then its length with respect to $g$ is at least $\sqrt{c_1}$ times the Euclidean length of its image under $\varphi$, and so is at least $\sqrt{c_1}\lVert \varphi(s) - x_0 \rVert$. Otherwise the part of the path before it first leaves $\varphi^{-1}(B_\rho(x_0))$ has length at least $\sqrt{c_1}\rho$. It follows that $d_g(t, s) \geq \sqrt{c_1}\min(\lVert \varphi(s) - x_0 \rVert, \rho)$ for $s \in \varphi^{-1}(B_\rho(x_0))$ and that $d_g(t,s) \geq \sqrt{c_1}\rho$ for all other $s$. As such, for all $r < \sqrt{c_1}\rho$,
	\begin{equation*}
		B_{r/\sqrt{c_2}}(x_0) \subseteq  \varphi(U_r(t)) \subseteq B_{r/\sqrt{c_1}}(x_0)
	\end{equation*}
	and the result follows.
\end{proof}

\begin{lemma}\label{lem:match}
Given a point $t_0 \in \mathcal{S}$ let $(\mathcal{U}, \varphi)$ be a chart such that $t_0 \in \mathcal{U}$. Then for each $r > 0 $ such that $c_u(\varphi(t_0), Y^\varphi) \subset B_r(\varphi(t_0)) \text{ and } \mybar{B}_r(\varphi(t_0)) \subset \varphi(\mathcal{U})$, 
we have
\[
c_u(t_0) \subset \varphi^{-1}(B_r(\varphi(t_0))) \subset \mathcal{U} \text{ and } c_u(t_0) = \varphi^{-1}(c_u(\varphi(t_0), Y^\varphi)).
\]
\end{lemma}
\begin{proof}
Given $y \in c_u(\varphi(t_0), Y^\varphi)$, let $P$ be a path from $y$ to $\varphi(t_0)$ within $c_u(\varphi(t_0), Y^\varphi)$. Then since $P \subseteq \varphi(\mathcal{U})$ and $\varphi$ is a homeomorphism, $\varphi^{-1}(P)$ is a path from $\varphi^{-1}(y)$ to $t_0$ within $\varphi^{-1}(c_u(\varphi(t_0), Y^\varphi))$ along which $Y > u$. As such
\[
\varphi^{-1}(c_u(\varphi(t_0), Y^\varphi)) \subseteq c_u(t_0).
\]

Moreover, given $s \in c_u(t_0)$ and suppose for contradiction that $s \not\in \varphi^{-1}(c_u(\varphi(t_0), Y^\varphi)) $. Then consider a path $P$ from $s$ to $t_0$ on which $Y>u$. If $P$ lies within $\varphi^{-1}(B_r(\varphi(t_0)))$, then $\varphi(P)$ is a path from $\varphi(s)$ to $\varphi(t_0)$ within $B_r(\varphi(t_0))$ on which $Y^\varphi > u$, so that $\varphi(s) \in c_u(\varphi(t_0), Y^\varphi)$, which is a contradiction. Otherwise, let $s'$ be the last point on the path $P$ which lies within $\varphi^{-1}(B_r(\varphi(t_0)))^C$ which exists because $\varphi^{-1}(B_r(\varphi(t_0)))^C$ is closed. Now $s' \in \varphi^{-1}(\mybar{B}_r(\varphi(t_0)))$ since if not there would be an open ball around $s'$ which did not intersect $\varphi^{-1}(B_r(\varphi(t_0)))$. Moreover, $\mybar{B}_r(\varphi(t_0)) \subset \varphi(\mathcal{U})$ and so it follows that $\varphi^{-1}(\mybar{B}_r(\varphi(t_0))) \subseteq \mathcal{U}$ and in particular that $s' \in \mathcal{U}$. But then it follows that exists a path within $\mybar{B}_r(\varphi(t_0))$, from $\varphi(s')$ to $\varphi(t_0)$ on which $Y^\varphi > u$.  As such,
\[
\varphi(s') \in c_u(\varphi(t_0), Y^\varphi) \subset B_r,
\]
which leads to a contradiction. It follows that $ c_u(t_0) = \varphi^{-1}(c_u(\varphi(t_0), Y^\varphi))$ and so $c_u(t_0) \subset  \varphi^{-1}(B_r(\varphi(t_0))) \subset \mathcal{U}$ as required.

\end{proof}

\subsubsection{Proofs of Lemmas \ref{lem:chartindep} and \ref{lem:equiv}}\label{proof:chart}
\begin{proof}
	(Proof of Lemma \ref{lem:chartindep}) The proof follows that of Lemma 1 of \cite{Davenport2022moments}, which establishes the corresponding result for the vector which does not include the components $Y^{\varphi}(x)$ and $Y^{\varphi}(y)$. Let $\psi = \varphi \circ \phi^{-1}: \phi(\mathcal{U} \cap \mathcal{V}) \rightarrow \varphi(\mathcal{U} \cap \mathcal{V})$, which is a $C^3$ diffeomorphism, and for $x \in \phi(\mathcal{U} \cap \mathcal{V})$ let $J(x)$ be the Jacobian matrix of $\psi$ at $x$, which is invertible. On $\phi(\mathcal{U} \cap \mathcal{V})$ we have $Y^{\phi} = Y^{\varphi} \circ \psi$ and so, by the chain rule (see equations (4) and (5) of \cite{Davenport2022moments}),
	\begin{align*}
		&\Big(Y^{\phi}(x), \nabla Y^{\phi}(x)^T, \mathbf{vech}\big( \nabla^2{Y^{\phi}}(x) \big)^T \Big)^T\\
		&\hspace{1cm}= M(x)\Big(Y^{\varphi}(\psi(x)), \nabla Y^{\varphi}(\psi(x))^T, \mathbf{vech}\big( \nabla^2{Y^{\varphi}}(\psi(x)) \big)^T \Big)^T
	\end{align*}
	for a deterministic matrix $M(x)$ which is block lower triangular. Its diagonal blocks are $1$, $J(x)^T$ and the matrix of the linear map $H \mapsto J(x)^T H J(x)$ on symmetric matrices, each of which is invertible because $J(x)$ is invertible. As such $M(x)$ is invertible. Now let $W \subseteq \varphi(\mathcal{U})$ be the open set from Definition \ref{assumption:2} and let $W' = \psi^{-1}\left(W \cap \varphi(\mathcal{U} \cap \mathcal{V})\right)$, which is an open subset of $\phi(\mathcal{V})$ that contains $\phi(s)$. Given $x, y \in W'$ with $x \neq y$ we have $\psi(x), \psi(y) \in W$ and $\psi(x) \neq \psi(y)$. The vector from Definition \ref{assumption:2} for the chart $(\mathcal{V}, \phi)$ at the points $x, y$ is the image of the corresponding vector for the chart $(\mathcal{U}, \varphi)$ at the points $\psi(x), \psi(y)$ under the invertible block diagonal matrix with blocks $M(x)$ and $M(y)$. The latter vector is non-degenerate and so the former is also non-degenerate.
\end{proof}
\begin{proof}
	(Proof of Lemma \ref{lem:equiv}) The equivalence of the critical point conditions is also shown in Remark 1 of \cite{Davenport2022moments}; we include the argument for completeness. Let $x_1, \dots, x_D$ be the coordinates of the chart $(\mathcal{U}, \varphi)$ and let $\frac{\partial}{\partial x_1}, \dots, \frac{\partial}{\partial x_D}$ be the corresponding coordinate vector fields on $\mathcal{U}$. Since $g$ is non-degenerate, $\nabla Y(t_0) = 0$ if and only if $FY(t_0) = 0$ for every vector field $F$, which holds if and only if $\frac{\partial}{\partial x_i} Y(t_0) = \nabla_i Y^{\varphi}(\varphi(t_0)) = 0$ for all $1 \leq i \leq D$. Moreover, letting $\Gamma_{ij}^k$ denote the Christoffel symbols of the Levi-Civita connection in this chart,
	\begin{equation*}
		\nabla^2 Y\left( \frac{\partial}{\partial x_i}, \frac{\partial}{\partial x_j} \right)(t_0) = \nabla^2_{ij} Y^{\varphi}(\varphi(t_0)) - \sum_{k = 1}^D \Gamma_{ij}^k(t_0) \nabla_k Y^{\varphi}(\varphi(t_0)).
	\end{equation*}
	As such, when $\nabla Y(t_0) = 0$, the matrix of the bilinear form $\nabla^2 Y(t_0)$ with respect to the coordinate basis is $\nabla^2 Y^{\varphi}(\varphi(t_0))$. By Sylvester's law of inertia the number of negative eigenvalues of the matrix of a symmetric bilinear form does not depend on the choice of basis, and so $\text{index}(\nabla^2 Y(t_0)) = D$ if and only if $\nabla^2 Y^{\varphi}(\varphi(t_0)) \prec 0$. This shows that $\mathcal{M}^*(t_0, Y) = \mathcal{M}(\varphi(t_0), Y^\varphi)$. The second claim follows because $Y(t_0) = Y^{\varphi}(\varphi(t_0))$ and the third claim follows by taking the union over $t \in \mathcal{T}$.
\end{proof}

\subsubsection{Proof of Lemma \ref{lem:equi}}
\begin{proof}
	Choose $r_1 > 0$ such that $U_{r}(t_0) \subseteq \mathcal{V}$ for all $r < r_1$. For each such $r$, Lemma \ref{lem:equiv} implies that $\mathcal{M}^*(U_r(t_0)) = \mathcal{M}(\varphi(U_r(t_0)), Y^\varphi)$, and we have $\lbrace Y(t_0) > u \rbrace = \lbrace Y^\varphi(\varphi(t_0)) > u \rbrace$. As such, for each $r < r_1$, the conditional probabilities $\mathbb{P}\left( A \, | \, \mathcal{M}^*(U_{r}(t_0)), Y(t_0) > u  \right)$ and $\mathbb{P}\left( A \, | \, \mathcal{M}(\varphi(U_{r}(t_0)), Y^\varphi), Y^\varphi(\varphi(t_0)) > u  \right)$ are equal, and so their limits superior as $r \rightarrow 0$ are equal. This establishes the second result and the first follows in the same way.
\end{proof}

\subsubsection{Generalizing Lemma \ref{lem:equi} to $	\mathbb{P}_{g, \inf}$}
An analogous result to Lemma  \ref{lem:equi} holds with respect to the infimum HW probability via the same proof. We state this result formally here.
\begin{lemma}\label{lem:equi2}
	(The relationship between HW probabilities on the manifold and within the respective chart.) Given $t_0 \in \text{int}(\mathcal{S})$ suppose that $(\mathcal{V}, \varphi)$ is a $C^3$ chart containing $t_0$. Then for each $A \in \mathcal{F}$,
	\begin{align*}
		\mathbb{P}_{g, \inf}\left( A \, || \, \mathcal{M}^*(t_0) \right) &= \liminf_{r\rightarrow 0} \mathbb{P}\left( A \, | \, \mathcal{M}(\varphi(U_{r}(t_0)), Y^\varphi) \right) \text{ and }\\
		\mathbb{P}_{g, \inf}\left( A \, || \, \mathcal{M}^*_u(t_0) \right) &= \liminf_{r\rightarrow 0} \mathbb{P}\left( A \, | \, \mathcal{M}(\varphi(U_{r}(t_0)), Y^\varphi), Y^\varphi(\varphi(t_0)) > u  \right).
	\end{align*}
\end{lemma}
\begin{proof}
	Choose $r_1 > 0$ such that $U_{r}(t_0) \subseteq \mathcal{V}$ for all $r < r_1$. For each such $r$, Lemma \ref{lem:equiv} implies that $\mathcal{M}^*(U_r(t_0)) = \mathcal{M}(\varphi(U_r(t_0)), Y^\varphi)$, and we have $\lbrace Y(t_0) > u \rbrace = \lbrace Y^\varphi(\varphi(t_0)) > u \rbrace$. As such, for each $r < r_1$, the conditional probabilities $\mathbb{P}\left( A \, | \, \mathcal{M}^*(U_{r}(t_0)), Y(t_0) > u  \right)$ and $\mathbb{P}\left( A \, | \, \mathcal{M}(\varphi(U_{r}(t_0)), Y^\varphi), Y^\varphi(\varphi(t_0)) > u  \right)$ are equal, and so their limits inferior as $r \rightarrow 0$ are equal. This establishes the second result and the first follows in the same way.
\end{proof}

\subsubsection{Proof of Corollary \ref{manpeakheight2}}
\begin{proof}
As in the proof of Theorem \ref{manpeakheight} (which applies Lemma \ref{lem:equi} and then Theorem \ref{manpeakheight3} to $Y^\varphi$ with $V_r = \varphi(U_r(t_0))$, using Lemma \ref{lem:lem2}), for any $C^3$ chart $(\mathcal{U}, \varphi)$ containing $t_0$ and letting $s_0 = \varphi(t_0)$ we have 
	\begin{align*}
	&\mathbb{P}_g\left( Y(t_0) > u + w \, || \, \mathcal{M}^*_u(t_0) \right)\\
	&\hspace{1cm}=\frac{\mathbb{E} \{ |\det \nabla^2 Y^\varphi(s_0)| \mathbf{1}_{\{ Y^\varphi(s_0) > w+u \}} \mathbf{1}_{\{\nabla^2 Y^\varphi(s_0)) \prec 0 \}} \, | \, \nabla Y^\varphi(s_0) = 0 \} }
	{\mathbb{E} \{ |\det \nabla^2 Y^\varphi(s_0)| \mathbf{1}_{\{ Y^\varphi(s_0) > u \}} \mathbf{1}_{\ \nabla^2 Y^\varphi(s_0)) \prec 0\}}  \, | \, \nabla Y^\varphi(s_0) = 0 \}}.
\end{align*}
for each $w > 0$, and this identity holds trivially for $w = 0$ since then both sides are equal to 1. The right hand side is $N^\varphi(u+w)/N^\varphi(u)$, where $N^\varphi$ is defined as $N$ in the proof of Proposition \ref{prop:Chenggen} with $Y^\varphi$ and $s_0$ in place of $Y$ and $t_0$. As $Y^\varphi$ is a mean-zero unit-variance $C^{2+}$ Gaussian random field which is locally non-degenerate at $s_0$, \eqref{eq:Nexp} applies to $N^\varphi$, and the constant $(2\pi)^{-1/2}\det(\Lambda^\varphi(s_0))$ cancels in the ratio. This gives the result, since $w = w(u)$ is allowed to depend on $u$ as the $O(v^{-2})$ term in \eqref{eq:Nexp} is uniform in $v$.
\end{proof}

\subsubsection{Proof of Corollary \ref{thm:peakexpdist}}
\begin{proof}
	By Lemma \ref{lem:equi}, we have 
	\begin{align*}
		&\mathbb{P}_g\left( u(Y(t_0)-u) > x  \, || \, \mathcal{M}^*_u(t_0) \right)\\
		&\hspace{2cm} = \limsup_{r\rightarrow 0} \mathbb{P}\left( u(Y(t_0)-u) > x  \, | \, \mathcal{M}(\varphi(U_r(t_0)), Y^\varphi), Y^\varphi(\varphi(t_0)) > u  \right).
	\end{align*}
	By Theorem \ref{thm:genthm}(a) (the generalization of Proposition \ref{lem:expdist} to decreasing sets of arbitrary shape but order $r^D$ volume - which we have by Lemma \ref{lem:lem2}) it follows that this probability converges to $e^{-x}$ as $u \rightarrow \infty$. The second claim follows in the same way.
\end{proof}

\subsubsection{Proof of Lemma \ref{lem:genkappa}}
\begin{proof}
	Let $\psi = \varphi \circ \phi^{-1}: \phi(\mathcal{U} \cap \mathcal{V}) \rightarrow \varphi(\mathcal{U} \cap \mathcal{V})$. Let $J_\psi(s)$ be the Jacobian matrix of $\psi$ at $\phi(s)$. Then $\nabla^T|_{\phi(s)} Y^{\phi} = J_\psi(s)^T\nabla^T|_{\varphi(s)} Y^{\varphi}$. As such 
	\begin{equation*}
		\Lambda^{\phi}(s) = \var(\nabla^T|_{\phi(s)} Y^{\phi} ) = J_\psi(s)^T	\var(\nabla^T|_{\varphi(s)}Y^{\varphi}) J_\psi(s) = J_\psi(s)^T	\Lambda^{\varphi}(s) J_\psi(s).
	\end{equation*}
	It follows that $\det(\Lambda^{\phi}(s)) = \det(J_\psi(s))^2 \det(\Lambda^{\varphi}(s)). $ Moreover, $G^{\phi}(s) = J_\psi(s)^TG^{\varphi}(s)J_\psi(s)$ so similarly $\det(G^{\phi}(s)) = \det(J_\psi(s))^2 \det(G^{\varphi}(s))$. In particular
	\begin{align*}
		\det\left( \Lambda^\phi(s)G^\phi(s)^{-1}\right) = \frac{ \det\left( \Lambda^\phi(s)\right) }{ \det\left(G^\phi(s)\right)} &=  \frac{ \det(J_\psi(s))^2\det\left( \Lambda^\varphi(s)\right) }{ \det(J_\psi(s))^2\det\left(G^\varphi(s)\right)}\\ 
		&= \frac{\det\left( \Lambda^\varphi(s)\right) }{ \det\left(G^\varphi(s)\right)} = \det\left( \Lambda^\varphi(s)G^\varphi(s)^{-1}\right).
	\end{align*}
	It follows that $\kappa_g$ is well-defined and independent of the choice of chart.
\end{proof}

\subsubsection{Proof of Lemma \ref{lem:clusterchar}}
\begin{proof}
	Without loss of generality we can assume that $\varphi(\mathcal{U})$ is bounded, so that the results of the previous sections apply to $Y^\varphi$ on the domain $\varphi(\mathcal{U})$. Otherwise replace $\mathcal{U}$ by $\mathcal{U}' = \varphi^{-1}(B_\rho(\varphi(t_0)))$ for some $\rho > 0$ such that $B_\rho(\varphi(t_0)) \subseteq \varphi(\mathcal{U})$. The result for the chart $(\mathcal{U}', \varphi)$ implies the result for $(\mathcal{U}, \varphi)$ because, when $c_u(t_0) \subset \mathcal{U}'$, the connected components of $\left\lbrace y \in  \varphi(\mathcal{U}'): Y^{\varphi}(y) > u \right\rbrace$ and of $\left\lbrace y \in  \varphi(\mathcal{U}): Y^{\varphi}(y) > u \right\rbrace$ which contain $\varphi(t_0)$ are both equal to $\varphi(c_u(t_0))$. To establish this result we make use of the results of Section \ref{SS:CE}, via Remark \ref{rmk:indep}, to show that the cluster of $Y^{\varphi}$ within $\varphi(\mathcal{U})$ which contains $t_0$ must lie within tight ellipses with high probability. We then use this to show that its pre-image lies completely within $\mathcal{U}$ and establish the result. Formally, fix $\epsilon> 0$ suffiently small such that $\delta_{\epsilon^{-1}}(\epsilon) < \delta$ and take $h = \epsilon^{-1}$. Consider the event $$D = \left\lbrace F_{u, \epsilon}^{-}(t_0, E(h)) \subseteq c_u^*(\varphi(t_0), E(h), Y^{\varphi})  \subseteq F_{u, \epsilon}^{+}(t_0, E(h)) \subset E(h/2) \right\rbrace.$$ Then letting $V = \lbrace \varphi(U_{r}(t_0))\rbrace_{r \in \mathbb{R}^+} $ we have $\mathbb{P}_{V, \inf}(D \,||\, \mathcal{M}_u(\varphi(t_0), Y^\varphi) ) \geq 1 - \delta_h(\epsilon)$ for all sufficiently large $u$: this follows by the same logic as in Section \ref{SS:CE} (applying Theorem \ref{thm:genthm}(b)).  Then arguing as in Section \ref{SS:CE}, we have $s \in c_u(\varphi(t_0),Y^{\varphi})$ if and only if $su \in c_u^*(\varphi(t_0), E(h), Y^{\varphi}) $. This in particular implies that, on $D$, $su \in E(h/2)$, i.e $\frac{1}{2}(su)^T\Lambda^{\varphi}(0)(su) < \frac{h}{2}$ and so $s^T\Lambda^{\varphi}(t_0)s \leq hu^{-2}$. As such on $D$, $||s - t_0|| < u^{-1}(h||\Lambda^{\varphi}(t_0)^{-1}||)^{1/2}$, where $||\Lambda^{\varphi}(t_0)^{-1}||$ is the operator norm of $\Lambda^{\varphi}(t_0)^{-1}$, which is non-zero and bounded as $\Lambda^{\varphi}(0)$ is positive definite by local non-degeneracy. 
	
	Now without loss of generality we can assume that $r$ is small enough such that $\mybar{B}_r(\varphi(t_0)) \subseteq \varphi(\mathcal{U})$. Then choose $U$ at least as large as the threshold from the previous paragraph and such that $U^{-1}(h||\Lambda^{\varphi}(t_0)^{-1}||)^{1/2} < r$, then on the event $D$, for all $u \geq U$ we have $s \in c_u(\varphi(t_0),Y^{\varphi}) \implies ||s - t_0|| < u^{-1}(h||\Lambda^{\varphi}(t_0)^{-1}||)^{1/2} < r$ which implies that $s \in B_r(t_0).$ In particular $c_u(\varphi(t_0),Y^{\varphi}) \subset B_r(t_0) \subset \varphi(\mathcal{U})$. Applying Lemma \ref{lem:match} we have that on $D$, for $u \geq U$, 
	$c_u(t_0) \subset \varphi^{-1}(B_r(\varphi(t_0))) \subset \mathcal{U} \text{ and } c_u(t_0) = \varphi^{-1}(c_u(\varphi(t_0), Y^\varphi))$. The result follows since by Lemma \ref{lem:equi2}, $$\mathbb{P}_{g, \inf}(D \,||\,  \mathcal{M}^*_u(t_0)) = \mathbb{P}_{V, \inf}(D \,||\, \mathcal{M}_u(\varphi(t_0), Y^\varphi)) \geq 1 - \delta.$$ 
\end{proof}

\subsubsection{Proof of Theorem \ref{thm:334}}
\begin{proof}
	Let $(\mathcal{U}, \varphi)$ be a $C^3$ chart containing $t_0$ and let $y_1, \dots, y_n$ be a positively oriented coordinate system for this chart. Let $G^\varphi$ be the metric matrix with respect to the chart $(\mathcal{U}, \varphi)$. The submanifold $(\mathcal{U}, g)$ is an oriented Riemannian manifold without boundary. Moreover on the event $D$, by Lemma \ref{lem:clusterchar}, we have $c_u(t_0) \subset \mathcal{U}$. As such writing $y = (y_1, \dots, y_n)$, on $D$, we have
	\begin{align*}
		\lambda_g(c_u(t_0)) &= \int_{\varphi(c_u(t_0))} \det(G^\varphi (y))^{1/2} \,dy \\
		&= \int_{\varphi(c_u(t_0))} \det(G^\varphi (t_0))^{1/2} \,dy\\
		&\hspace{1cm}+  \int_{\varphi(c_u(t_0))} \det(G^\varphi (y))^{1/2}  -  \det(G^\varphi (t_0))^{1/2} \,dy\\
		&= \lambda(\varphi(c_u(t_0)))\det(G^\varphi (t_0))^{1/2}\\
		&\hspace{1cm}+ \int_{\varphi(c_u(t_0))}\det(G^\varphi (y))^{1/2}  -  \det(G^\varphi (t_0))^{1/2}\,dy.
	\end{align*}
	The metric matrix $G^{\varphi} $ is continuous since $g$ is continuous. As such given $\eta > 0$, we can choose $r$ small enough such that $\left| \sqrt{\det(G^\varphi (s))}  -  \sqrt{\det(G^\varphi(t_0))}  \right| < \eta$ for all $s \in B_r(\varphi(t_0))$.	Now Lemma \ref{lem:clusterchar} and its proof showed that there is a $U$ such that on the event $D$, we have $c_u(t_0) \subset \mathcal{U}, \varphi(c_u(t_0)) \subset B_r(\varphi(t_0)) \text{ and } \varphi(c_u(t_0)) = c_u(\varphi(t_0), Y^{\varphi})$ for all $u \geq U$. As such on $D$, for $u \geq U$, 
	\begin{align*}
		&\left| \int_{\varphi(c_u(t_0))} \det(G^\varphi (y))^{1/2}  -  \det(G^\varphi (t_0))^{1/2}\,dy \right|\\
		&\hspace{1cm}\leq \int_{\varphi(c_u(t_0))} 	\left| \det(G^\varphi (y))^{1/2}  -  \det(G^\varphi(t_0))^{1/2} \right|  \,dy \leq  \eta\lambda(\varphi(c_u(t_0))).
	\end{align*}
	It follows that 
	\begin{equation*}
		\lambda(\varphi(c_u(t_0)))\left[\det(G^\varphi (t_0))^{1/2} - \eta \right] \leq 	\lambda_g(c_u(t_0)) \leq   \lambda(\varphi(c_u(t_0)))\left[\det(G^\varphi (t_0))^{1/2} + \eta \right]
	\end{equation*}
	For each $u$, let $\alpha(u) = u^D 2^{-D/2}(\omega_D)^{-1}\kappa_g(t_0)$ and $\beta(u) = \alpha(u)\det(G^\varphi(t_0))^{1/2}$. Then for all $u \geq U$,
	\begin{equation*}
		\mathbb{P}_g\left( \alpha(u)\lambda_g(c_u) \geq x \,\Big|\Big|\, \mathcal{M}^*_u(t_0) \right) \leq \mathbb{P}_g\left( \alpha(u)\lambda_g(c_u) \geq x, D \,\Big|\Big|\, \mathcal{M}^*_u(t_0) \right) +\mathbb{P}_g\left( D^C \,\Big|\Big|\, \mathcal{M}^*_u(t_0) \right).
	\end{equation*}
	Letting $V = \lbrace \varphi(U_{r}(t_0))\rbrace_{r \in \mathbb{R}^+} $ we
	have 
	\begin{equation*}
		\mathbb{P}_g\left( D^C \,\Big|\Big|\, \mathcal{M}^*_u(t_0) \right) = 1 - \mathbb{P}_{g, \inf}\left( D \,\Big|\Big|\, \mathcal{M}^*_u(t_0) \right) = 1 - \mathbb{P}_{V, \inf}(D \,||\, \mathcal{M}_u(\varphi(t_0), Y^\varphi)) \leq \delta_h(\epsilon),
	\end{equation*}
	Moreover 
	\begin{align*}
		&\mathbb{P}_g\left( \alpha(u)\lambda_g(c_u) \geq x, D \,\Big|\Big|\, \mathcal{M}^*_u(t_0) \right)\\
		&\hspace{1.5cm}\leq \mathbb{P}_g\left( \alpha(u)\lambda(c_u(\varphi(t_0), Y^{\varphi}))\left[\det(G^\varphi (t_0))^{1/2} + \eta \right] \geq x \,\Big|\Big|\, \mathcal{M}^*_u(t_0) \right)\\
		&\hspace{1.5cm}\leq \mathbb{P}_g\left( \beta(u)\lambda(c_u(\varphi(t_0), Y^{\varphi})) \geq \frac{x\det(G^\varphi (t_0))^{1/2}}{\det(G^\varphi (t_0))^{1/2} + \eta} \,\Big|\Big|\, \mathcal{M}^*_u(t_0) \right)\\
		&\hspace{1.5cm}\leq \mathbb{P}_V\left( \beta(u)\lambda(c_u(\varphi(t_0), Y^{\varphi})) \geq \frac{x\det(G^\varphi (t_0))^{1/2}}{\det(G^\varphi (t_0))^{1/2} + \eta} \,\Big|\Big|\, \mathcal{M}_u(\varphi(t_0), Y^\varphi)) \right)
	\end{align*}
	where the final inequality follows by Lemma \ref{lem:equi}. Taking the limit as $u \rightarrow \infty$ and applying Theorem \ref{thm:33} (via Remark \ref{rmk:indep} and Theorem \ref{thm:genthm}(b)) we find that 
	\begin{align*}
		&\limsup_{ u \rightarrow \infty} \mathbb{P}_g\left( u^D 2^{-D/2}(\omega_D)^{-1}\kappa_g(t_0)\lambda_g(c_u) \geq x \,\Big|\Big|\, \mathcal{M}^*_u(t_0) \right)\\
		&\hspace{3cm}\leq \exp\left( -x^{2/D} \left(\frac{\det(G^\varphi (t_0))^{1/2}}{\det(G^\varphi (t_0))^{1/2} + \eta} \right)^{2/D} \right) + \delta_h(\epsilon).
	\end{align*}
	Arguing along similar lines we obtain
	\begin{align*}
		&\liminf_{ u \rightarrow \infty} \mathbb{P}_g\left( u^D 2^{-D/2}(\omega_D)^{-1}\kappa_g(t_0)\lambda_g(c_u) \geq x \,\Big|\Big|\, \mathcal{M}^*_u(t_0) \right)\\
		&\hspace{3cm}\geq \exp\left( -x^{2/D} \left(\frac{\det(G^\varphi (t_0))^{1/2}}{\det(G^\varphi (t_0))^{1/2} - \eta} \right)^{2/D} \right) - \delta_h(\epsilon).
	\end{align*}
	The result then follows by combining both and taking the limits as $\epsilon$ and $\eta \rightarrow 0$. 
\end{proof}

\subsubsection{Proof of Theorem \ref{thm:clustervolume2}}
\begin{proof}
	Arguing in a similar fashion to the proof of Theorem \ref{thm:334}, on $D$ there exists a $U \in \mathbb{R}$ such that for all $ u \geq U$, we have
	\begin{equation*}
		v(\varphi(c_u(t_0)))\left[\det(G^\varphi (t_0))^{1/2} - \eta \right] \leq 	v_g(c_u(t_0)) \leq   v(\varphi(c_u(t_0)))\left[\det(G^\varphi (t_0))^{1/2} + \eta \right].
	\end{equation*}
	For each $u$, let
	\begin{equation*}
		\alpha'(u) = (D+2)2^{-(D+2)/2}u^{D+1}(\omega_D)^{-1}\kappa_g(t_0) \quad \text{and} \quad \beta'(u) = \alpha'(u)\det(G^\varphi(t_0))^{1/2}.
	\end{equation*}
	Then for all $u \geq U$,
	\begin{equation*}
		\mathbb{P}_g\left( \alpha'(u)v_g(c_u) \geq x \,\Big|\Big|\, \mathcal{M}^*_u(t_0) \right) \leq \mathbb{P}_g\left( \alpha'(u)v_g(c_u) \geq x, D \,\Big|\Big|\, \mathcal{M}^*_u(t_0) \right) +\mathbb{P}_g\left( D^C \,\Big|\Big|\, \mathcal{M}^*_u(t_0) \right).
	\end{equation*}
	Arguing as in the proof of Theorem \ref{thm:334}, we find that 
	\begin{align*}
		&\mathbb{P}_g\left( \alpha'(u)v_g(c_u) \geq x \,\Big|\Big|\, \mathcal{M}^*_u(t_0) \right)\\
		&\hspace{1.5cm}\leq \mathbb{P}_V\left( \beta'(u)v(c_u(\varphi(t_0), Y^{\varphi})) \geq \frac{x\det(G^\varphi (t_0))^{1/2}}{\det(G^\varphi (t_0))^{1/2} + \eta} \,\Big|\Big|\, \mathcal{M}_u(\varphi(t_0), Y^\varphi)) \right) + \delta_h(\epsilon).
	\end{align*}
	Then, applying Theorem \ref{thm:clustervolume} (via Remark \ref{rmk:indep} and Theorem \ref{thm:genthm}(b)), it follows that 
	\begin{align*}
		&\limsup_{ u \rightarrow \infty} \mathbb{P}_g\left( (D+2)2^{-(D+2)/2}u^{D+1}(\omega_D)^{-1}\kappa_g(t_0)v_g(c_u) \geq x \,\Big|\Big|\, \mathcal{M}^*_u(t_0) \right)\\
		&\hspace{3cm}\leq \exp\left( -x^{\frac{2}{D+2}} \left(\frac{\det(G^\varphi (t_0))^{1/2}}{\det(G^\varphi (t_0))^{1/2} + \eta} \right)^{\frac{2}{D+2}} \right) + \delta_h(\epsilon).
	\end{align*}
	Arguing along similar lines we obtain
	\begin{align*}
		&\liminf_{ u \rightarrow \infty} \mathbb{P}_g\left( (D+2)2^{-(D+2)/2}u^{D+1}(\omega_D)^{-1}\kappa_g(t_0)v_g(c_u) \geq x \,\Big|\Big|\, \mathcal{M}^*_u(t_0) \right)\\
		&\hspace{3cm}\geq \exp\left( -x^{\frac{2}{D+2}} \left(\frac{\det(G^\varphi (t_0))^{1/2}}{\det(G^\varphi (t_0))^{1/2} - \eta} \right)^{\frac{2}{D+2}} \right) - \delta_h(\epsilon).
	\end{align*}
	The result then follows by combining both and taking the limits as $\epsilon$ and $\eta \rightarrow 0$. 
\end{proof}

\section*{Acknowledgments}
I am very grateful to Dan Cheng, Armin Schwartzman, Fabian Telschow, Thomas Maullin-Sapey and  Thomas E. Nichols for helpful discussions on Random Field Theory.

\bibliographystyle{plainnat}
\bibliography{RFT,MHT,Statistics,TomsPapers,fMRI,Books}

\appendix
\section{HW conditioning for arbitrary sequences of open sets}\label{SS:extraHW}
In this section we show that the results of this paper do not depend on the arbitrary choice of decreasing open sets used. For this section all definitions and notation will be the same as that used in Section \ref{S:deriv2}. Now given $t_0 \in S$, let $(V_r)_{r \in \mathbb{R}^+} \subset S$ be a collection of open sets such that diam$(V_r) \rightarrow 0$ as $r \rightarrow 0$ and $\cap_{r \in \mathbb{R}^+} V_r = \lbrace t_0 \rbrace$. Then for each $A \in \mathcal{F}$ we define the  probability of $ A $ HW-conditional on $ \mathcal{M}_u(t_0) $ with respect to $(V_r)_{r \in \mathbb{R}^+}$ to be
\begin{align}\label{statat}
	\mathbb{P}\left( A \, || \, \mathcal{M}_u(t_0)\right) :&= \limsup_{r\rightarrow 0} \mathbb{P}\left( A \, | \, \mathcal{M}(V_{r}), Y(t_0) > u  \right) \\
	&=\limsup_{r\rightarrow 0}  \frac{\mathbb{P}\left( A \cap \mathcal{M}(V_{r}), Y(t_0) > u \right)}{\mathbb{P}\left(\mathcal{M}(V_{r}), Y(t_0) > u\right)}.
\end{align}
Since, as we shall see, our results do not depend on the choice of $(V_r)_{r \in \mathbb{R}^+} \subset S$ we suppress the dependence of the HW probability on this sequence in the notation. The next result establishes that HW probability is well defined, monotone and finitely sub-additive. 
\begin{lemma}\label{lem:P}
	Suppose that $ Y $ is a $C^{2+}$ Gaussian random field on $ S $ which is locally non-degenerate at $t_0 \in \text{int}(S)$ and that vol$(V_r) \asymp (\text{diam}(V_r))^D$ as $r \rightarrow 0$. Then the functional $\mathbb{P}\left( \cdot \, || \, \mathcal{M}_u(t_0)\right)$ is well defined on $\mathcal{F}$, takes values in $[0,1]$ and satisfies $\mathbb{P}\left( \Omega \, || \, \mathcal{M}_u(t_0)\right) = 1 $. It is monotone, in the sense that $\mathbb{P}\left( A \, || \, \mathcal{M}_u(t_0)\right) \leq \mathbb{P}\left( B \, || \, \mathcal{M}_u(t_0)\right)$ for all $A, B \in \mathcal{F}$ with $A \subseteq B$, and it is finitely sub-additive: given events $A_1, \dots, A_N \in \mathcal{F}$, for some $N \in \mathbb{N}$, we have
	\begin{equation*}
		\mathbb{P}\left( \bigcup_{n = 1}^{N} A_n \, \Big|\Big| \, \mathcal{M}_u(t_0)\right) \leq \sum_{n = 1}^{N}\mathbb{P}\left( A_n \, \Big|\Big| \, \mathcal{M}_u(t_0)\right).
	\end{equation*}
\end{lemma}
\begin{proof}
	For each $A \in \mathcal{F}$ and each $r > 0$, let $a_A(r) :=  \frac{\mathbb{P}\left( A \cap \mathcal{M}(V_{r}), Y(t_0) > u \right)}{\mathbb{P}\left(\mathcal{M}(V_{r}), Y(t_0) > u\right)}$, which is well defined for all sufficiently small $r$ as the denominator is positive (by Lemmas \ref{lem:order2} and \ref{lem:KR} the denominator is equal to $\text{vol}(V_r)(F_u(t_0) + o(1))$ as $r \rightarrow 0$, where $F_u(t_0) > 0$). Then $0 \leq a_A(r) \leq 1$, so the function $r \mapsto \sup_{0 < r' \leq r} a_A(r')$ takes values in $[0,1]$ and decreases as $r$ decreases. As such its limit as $r \rightarrow 0$, which is $\mathbb{P}\left( A \, || \, \mathcal{M}_u(t_0)\right)$, exists and lies in $[0,1]$. Moreover $a_\Omega(r) = 1$ for all $r$ and so $\mathbb{P}\left( \Omega \, || \, \mathcal{M}_u(t_0)\right) = 1$. If $A \subseteq B$ then $a_A(r) \leq a_B(r)$ for all $r$ and so monotonicity follows by taking the $\limsup$. Finally, given $A_1, \dots, A_N \in \mathcal{F}$, sub-additivity of $\mathbb{P}$ implies that $a_{\cup_n A_n}(r) \leq \sum_{n = 1}^N a_{A_n}(r)$ for all $r$, and so
	\begin{equation*}
		\mathbb{P}\left( \bigcup_{n = 1}^{N} A_n \, \Big|\Big| \, \mathcal{M}_u(t_0)\right) \leq \limsup_{r \rightarrow 0} \sum_{n = 1}^{N} a_{A_n}(r) \leq \sum_{n = 1}^{N} \limsup_{r \rightarrow 0} a_{A_n}(r),
	\end{equation*}
	because the $\limsup$ of a finite sum is at most the sum of the $\limsup$s.
\end{proof}
To establish our general results we have the following generalization of Lemma \ref{lem:order}. 

\begin{lemma}\label{lem:order2}
	Suppose that $ Y $ is a $C^{2+}$ Gaussian random field on $ S \subset \mathbb{R}^D $ which is locally non-degenerate at $t_0 \in \text{int}(S)$. Let $(V_r)_{r \in \mathbb{R}^+} \subset S$ be a collection of open sets such that $\text{diam}(V_r)\rightarrow 0$ and $\cap_{r \in \mathbb{R}^+} V_r = \lbrace t_0 \rbrace$. Then, given $ A \in \mathcal{F}$, as $ r \rightarrow 0 $ we have
	\begin{equation*}
		\mathbb{E}\left[  \mu(V_r)1[A]\right] - \mathbb{P}\left(\mu(V_r) \geq 1, A\right) =  o(\text{diam}(V_r)^{D}).
	\end{equation*}
\end{lemma}
\begin{proof}
	The proof follows that of Lemma \ref{lem:order} with $B_r(t_0)$ replaced by $V_r$. Let $d_r = \text{diam}(V_r)$. Since $t_0 \in V_r$ we have $V_r \subset B_{2d_r}(t_0) \subset U_{4d_r}$, where $U_\epsilon$ is the open cube of side length $\epsilon$ centred at $t_0$, and so $\mu(V_r) \leq N_c(U_{4d_r})$. Applying Lemma 4.1 of \cite{Cheng2015} on the cube $Q$ as in the proof of Lemma \ref{lem:order}, and using that $x \mapsto x(x-1)$ is non-decreasing on $\mathbb{N}_0$, gives
		\begin{equation*}
			 \frac{1}{2}\mathbb{E}\left[ \mu(V_r) (\mu(V_r)  - 1)\right] = o(\text{diam}(V_r)^D).
	\end{equation*}
\end{proof}

\begin{theorem}\label{manpeakheight3}
	Suppose that $ Y $ is an almost surely $C^{2+}$ Gaussian random field on $ S $ which is locally non-degenerate at $t_0 \in \text{int}(S)$. Let $(V_r)_{r \in \mathbb{R}^+} \subset S$ be a collection of open sets such that $\text{diam}(V_r)\rightarrow 0$,  vol$(V_r) \asymp (\text{diam}(V_r))^D$ as $r \rightarrow 0$ and $\cap_{r \in \mathbb{R}^+} V_r = \lbrace t_0 \rbrace$. Define the functional HW probability  $\mathbb{P}\left( \, \cdot \,\, || \, \mathcal{M}_u(t_0)\right)$ based on these sets as in \eqref{statat}. Then for each $ w \in \mathbb{R}$, 
	\begin{equation*}
		\mathbb{P}\left( Y(t_0) >  w\, || \, \mathcal{M}(t_0) \right)= \frac{\mathbb{E} \{ |\det \nabla^2 Y(t_0)| \mathbf{1}_{\{ Y(t_0) > w \}}  \mathbf{1}_{\{ \nabla^2 Y(t_0)) \prec 0\}} | \nabla Y(t_0) = 0 \} }
		{\mathbb{E} \{ |\det \nabla^2 Y(t_0)| \mathbf{1}_{\{\nabla^2 Y(t_0)) \prec 0\}} | \nabla Y(t_0) = 0 \}}.
	\end{equation*}
	Moreover the exceedance HW distribution conditional on there being a maximum of height at least $u$ at $t_0$ is, for $w > 0$, given by
	\begin{equation*}
		\mathbb{P}\left( Y(t_0) > u + w \, || \, \mathcal{M}_u(t_0) \right)= \frac{\mathbb{E} \{ |\det \nabla^2 Y(t_0)| \mathbf{1}_{\{ Y(t_0) > w+u \}} \mathbf{1}_{\{\nabla^2 Y(t_0)) \prec 0\}} | \nabla Y(t_0) = 0 \} }
		{\mathbb{E} \{ |\det \nabla^2 Y(t_0)| \mathbf{1}_{\{ Y(t_0) > u \}} \mathbf{1}_{\{\nabla^2 Y(t_0)) \prec 0\}} | \nabla Y(t_0) = 0 \}}.
	\end{equation*}
	Suppose further that $ Y $ is mean-zero and unit variance. Then for fixed $ w > 0$, there exists $\alpha > 0$ so that as $u \to \infty$, letting $ \phi $ be the density of the standard normal random variable we have 
	\begin{align*}
		\mathbb{P}\left( Y(t_0) > u + w \, || \, \mathcal{M}_u(t_0) \right) &= \frac{\int_{w+u}^{\infty} \phi(x) \mathbb{E} \{ |\det \nabla^2 Y(t_0)| | Y(t_0) = x, \nabla Y(t_0) = 0 \} dx}
		{\int_{u}^{\infty} \phi(x) \mathbb{E} \{ |\det \nabla^2 Y(t_0)| | Y(t_0) = x, \nabla Y(t_0) = 0 \} dx}\\
		&\hspace{6cm}\times (1 + o(e^{-\alpha u^2}))\\
		&= \frac{(w+u)^{D-1} e^{-(w+u)^2/2}}{u^{D-1} e^{-u^2/2}} (1 + O(u^{-2})).
	\end{align*}
\end{theorem}
\begin{proof}
	\begin{align*}
			\mathbb{P}\left( Y(t_0) >  w\, || \, \mathcal{M}(t_0) \right)
			&= \lim_{r\rightarrow 0}  \frac{\mathbb{P}\left( \lbrace Y(t_0) >  w \rbrace \cap \mathcal{M}(V_r) \right)}{\mathbb{P}\left( \mathcal{M}(V_r) \right)}\\
			 &=  \lim_{r\rightarrow 0}  \frac{\mathbb{P}\left(Y(t_0) >  w, \mu(V_r(t_0)) \geq 1\right)}{\mathbb{P}\left( \mu(V_r) \geq 1 \right)} \\
			&= \lim_{r\rightarrow 0}  \frac{\mathbb{E}(\mu(V_r)1[Y(t_0) > w]) +o(\text{diam}(V_r)^D) }{\mathbb{E}(\mu(V_r(t_0))) +o(\text{diam}(V_r)^D)}\\
			&= \lim_{r\rightarrow 0}  \frac{	\frac{1}{\lambda(V_r)}\mathbb{E}(\mu(V_r)1[Y(t_0) > w]) +	\frac{1}{\lambda(V_r)}o(\text{diam}(V_r)^D) }{	\frac{1}{\lambda(V_r)}\mathbb{E}(\mu(V_r(t_0))) +	\frac{1}{\lambda(V_r)}o(\text{diam}(V_r)^D)}
	\end{align*}
	Now by Lemma \ref{lem:KR}, 
	\begin{align*}
		\frac{1}{\lambda(V_r)}\mathbb{E}(\mu(V_r)1[Y(t_0) > w]) &\\
		&\hspace{-3cm}=\frac{1}{\lambda(V_r)}\int_{V_r}
		\mathbb{E} \left\{ \left| \det \nabla^2 Y(t) \right|
		\mathbf{1}_{\{ Y(t_0) > w \}} \mathbf{1}_{\{ \nabla^2 Y(t)) \prec 0 \}}
		\middle| \nabla Y(t) = 0 \right\}
		p_{\nabla Y(t)}(0) \, dt.
	\end{align*}
	Applying Lebesgue's continuity theorem (more precisely, the continuity at $t_0$ which is established in Lemma \ref{lem:KR}), as $r \rightarrow 0$, this converges to 
	\begin{equation*}
		\mathbb{E} \{ |\det \nabla^2 Y(t_0)| \mathbf{1}_{\{ Y(t_0) > w \}}  \mathbf{1}_{\{\nabla^2 Y(t_0)) \prec 0\}} | \nabla Y(t_0) = 0 \}\, p_{\nabla Y(t_0)}(0).
	\end{equation*}
	Arguing similarly it follows that as $ r\rightarrow 0$, 
	\begin{equation*}
		\frac{1}{\lambda(V_r)}\mathbb{E}(\mu(V_r)) \longrightarrow \mathbb{E} \{ |\det \nabla^2 Y(t_0)| \mathbf{1}_{\{\nabla^2 Y(t_0)) \prec 0\}} | \nabla Y(t_0) = 0 \}\, p_{\nabla Y(t_0)}(0).
	\end{equation*}
	So the first result follows because $\frac{1}{\lambda(V_r)}o(\text{diam}(V_r)^D) \rightarrow 0$ (as vol$(V_r) \asymp \text{diam}(V_r)^D$) and because the factor $p_{\nabla Y(t_0)}(0)$ cancels in the ratio. The second result regarding the exceedance probability follows in a similar manner, applying Lemma \ref{lem:order2} and Lemma \ref{lem:KR} with the events $\lbrace Y(t_0) > u + w \rbrace$ and $\lbrace Y(t_0) > u \rbrace$ (note that $\lbrace Y(t_0) > w + u \rbrace \cap \lbrace Y(t_0) > u \rbrace = \lbrace Y(t_0) > w + u \rbrace$ as $w > 0$). For the final asymptotic formulae, write $\Lambda = \Lambda(t_0)$ and let $V$, $\mathbb{E}'$ and $c > 0$ be as in the proof of Proposition \ref{prop:Chenggen}, so that $\mathbb{E} \{ |\det \nabla^2 Y(t_0)| \,|\, Y(t_0) = y, \nabla Y(t_0) = 0 \} = \mathbb{E}'\left[ |\det(V - y\Lambda)| \right]$. That proof shows that removing the indicator $1[V - y\Lambda \prec 0]$ changes this expectation by $O(y^D e^{-cy^2})$, and that the expectation is $\det(\Lambda) y^D (1 + O(y^{-2}))$. Since $\int_v^\infty y^D e^{-cy^2}\phi(y) \,dy = O(v^{D-1} e^{-cv^2}\phi(v))$ while $\int_v^\infty y^D \phi(y) \,dy \geq v^{D-1}\phi(v)$, removing the indicator from both the numerator and the denominator of the second result changes each of them by a factor $1 + O(e^{-cu^2})$ (as $u + w \geq u$), which gives the first display with any $0 < \alpha < c$. The second display then follows from \eqref{eq:Nexp}. 
\end{proof}

\begin{theorem}\label{thm:genthm}
	Suppose that $ Y $ is a mean-zero unit variance $C^{2+}$ Gaussian random field on $ S \subset \mathbb{R}^D $ which is locally non-degenerate at $t_0 \in \text{int}(S)$. Let $V = (V_r)_{r \in \mathbb{R}^+}$ be a collection of open subsets of $S$ such that $\text{diam}(V_r)\rightarrow 0$ and vol$(V_r) \asymp (\text{diam}(V_r))^D$ as $r \rightarrow 0$ and such that $\cap_{r \in \mathbb{R}^+} V_r = \lbrace t_0 \rbrace$. Let $\mathbb{P}_V\left( \cdot \, || \, \mathcal{M}_u(t_0)\right)$ be the HW probability based on these sets, as defined in \eqref{statat}, and let $\mathbb{P}_{V, \inf}\left( \cdot \, || \, \mathcal{M}_u(t_0)\right)$ be the corresponding functional defined with $\liminf$ in place of $\limsup$. Then the following hold.
	\begin{enumerate}
		\item[(a)] For each $x \geq 0$,
		\begin{align*}
			\lim_{u \rightarrow \infty} \mathbb{P}_V\left( u(Y(t_0)-u) > x \, || \, \mathcal{M}_u(t_0) \right) &= \lim_{u \rightarrow \infty} \mathbb{P}_{V, \inf}\left( u(Y(t_0)-u) > x \, || \, \mathcal{M}_u(t_0) \right)\\
			&= e^{-x},
		\end{align*}
		and, for each $\delta > 0$, $\mathbb{P}_V\left( \left| u^{-1}Y(t_0) - 1 \right| > \delta \, || \, \mathcal{M}_u(t_0) \right) \rightarrow 0$ as $u \rightarrow \infty$.
		\item[(b)] If $Y$ is in addition a $C^3$ random field then Propositions \ref{prop:deriv2} and \ref{prop:deriv1}, Lemma \ref{nabla3} and Theorems \ref{thm:flim}, \ref{thm:Cvbound}, \ref{thm:33} and \ref{thm:clustervolume} hold with $\mathbb{P}$ and $\mathbb{P}_{\inf}$ replaced by $\mathbb{P}_V$ and $\mathbb{P}_{V, \inf}$ respectively.
	\end{enumerate}
\end{theorem}

\begin{proof}
	(a) Fix $u \in \mathbb{R}$ and $w \geq 0$. By Theorem \ref{manpeakheight3},
	\begin{equation*}
		\mathbb{P}_V\left( Y(t_0) > u + w \, || \, \mathcal{M}_u(t_0) \right)= \frac{\mathbb{E} \{ |\det \nabla^2 Y(t_0)| \mathbf{1}_{\{ Y(t_0) > w+u \}} \mathbf{1}_{\{\nabla^2 Y(t_0)) \prec 0\}} | \nabla Y(t_0) = 0 \} }
		{\mathbb{E} \{ |\det \nabla^2 Y(t_0)| \mathbf{1}_{\{ Y(t_0) > u \}} \mathbf{1}_{\{\nabla^2 Y(t_0)) \prec 0\}} | \nabla Y(t_0) = 0 \}}
	\end{equation*}
	and the proof of that theorem shows that the $\limsup$ which defines the left hand side is in fact a limit, so that the same identity holds for $\mathbb{P}_{V, \inf}$. The right hand side does not depend on the sets $V$. The balls $(B_r(t_0))_{r \in \mathbb{R}^+}$ also satisfy the conditions of Theorem \ref{manpeakheight3}, and so
	\begin{align*}
		\mathbb{P}_V\left( Y(t_0) > u + w \, || \, \mathcal{M}_u(t_0) \right) &= \mathbb{P}_{V, \inf}\left( Y(t_0) > u + w \, || \, \mathcal{M}_u(t_0) \right)\\
		&= \mathbb{P}\left( Y(t_0) > u + w \, || \, \mathcal{M}_u(t_0) \right),
	\end{align*}
	where the probability on the right is the HW probability of Definition \ref{def:HW}. Taking $w = x/u$ and applying Proposition \ref{lem:expdist} gives the first claim. Taking $w = \delta u$ and applying the second part of Proposition \ref{lem:expdist} gives the second claim, since $Y(t_0) > u$ on the event $\lbrace Y(t_0) > u \rbrace$ on which we condition.

	(b) We first show that there is a constant $C < \infty$, which does not depend on $u$, such that for all $A \in \mathcal{F}$ and all $u \in \mathbb{R}$,
	\begin{equation}\label{eq:compare}
		\mathbb{P}_V\left( A \, || \, \mathcal{M}_u(t_0) \right) \leq C\, \mathbb{P}\left( A \, || \, \mathcal{M}_u(t_0) \right),
	\end{equation}
	where the probability on the right is the HW probability of Definition \ref{def:HW}. To do so let $d_r = \text{diam}(V_r)$. Since $t_0 \in V_r$ we have $V_r \subseteq B_{2d_r}(t_0)$, and so $\mathcal{M}(V_r) \subseteq \mathcal{M}(B_{2d_r}(t_0))$. Moreover, by Lemmas \ref{lem:order2} and \ref{lem:KR}, defining $F_u$ as in Lemma \ref{lem:KR}, as $r \rightarrow 0$,
	\begin{align*}
		\mathbb{P}\left( \mathcal{M}(V_r), Y(t_0) > u \right) &= \text{vol}(V_r)F_u(t_0)(1 + o(1)) \text{ and}\\
		\mathbb{P}\left( \mathcal{M}(B_{2d_r}(t_0)), Y(t_0) > u \right) &= \omega_D (2d_r)^D F_u(t_0)(1 + o(1)),
	\end{align*}
	where $F_u(t_0) > 0$ by local non-degeneracy and we have used the fact that $o(d_r^D) = o(\text{vol}(V_r))$. As such
	\begin{align*}
		\mathbb{P}\left( A \, | \, \mathcal{M}(V_r), Y(t_0) > u \right) &\leq \frac{\mathbb{P}\left( A \cap \mathcal{M}(B_{2d_r}(t_0)), Y(t_0) > u \right)}{\mathbb{P}\left( \mathcal{M}(V_r), Y(t_0) > u \right)}\\
		&= \mathbb{P}\left( A \, | \, \mathcal{M}(B_{2d_r}(t_0)), Y(t_0) > u \right)\frac{\omega_D (2d_r)^D}{\text{vol}(V_r)}(1 + o(1)).
	\end{align*}
	Taking the $\limsup$ as $r \rightarrow 0$, and noting that $2d_r \rightarrow 0$, establishes \eqref{eq:compare} with $C = \limsup_{r \rightarrow 0} \omega_D (2d_r)^D/\text{vol}(V_r)$, which is finite because vol$(V_r) \asymp d_r^D$. Applying \eqref{eq:compare} to the complement of an event and using Lemma \ref{lem:compchar} (which holds for $\mathbb{P}_V$ and $\mathbb{P}_{V, \inf}$ by the same proof) it also follows that $\mathbb{P}_{V, \inf}\left( A \, || \, \mathcal{M}_u(t_0) \right) \geq 1 - C\,\mathbb{P}\left( A^C \, || \, \mathcal{M}_u(t_0) \right)$.

	Each of Propositions \ref{prop:deriv2} and \ref{prop:deriv1}, Lemma \ref{nabla3} and Theorem \ref{thm:flim} states that the HW probability of an event converges to zero as $u \rightarrow \infty$. These results thus hold for $\mathbb{P}_V$ by \eqref{eq:compare}, because $C$ does not depend on $u$. The proof of Theorem \ref{thm:Cvbound} uses Theorem \ref{thm:flim}, Proposition \ref{lem:expdist}, Lemma \ref{lem:compchar} and inclusions between sets which hold surely on the events which are considered. As such it holds for $\mathbb{P}_V$ and $\mathbb{P}_{V, \inf}$, applying Theorem \ref{thm:flim} for $\mathbb{P}_V$ and part (a) in place of Proposition \ref{lem:expdist}. Finally the argument which follows Theorem \ref{thm:Cvbound} and the proofs of Theorems \ref{thm:33} and \ref{thm:clustervolume} use only Theorem \ref{thm:flim}, Theorem \ref{thm:Cvbound}, Proposition \ref{lem:expdist}, Lemma \ref{lem:compchar} and the monotonicity and finite sub-additivity of the HW probability (Lemma \ref{lem:P}), all of which are available for $\mathbb{P}_V$ and $\mathbb{P}_{V, \inf}$. These results therefore also hold with $\mathbb{P}$ and $\mathbb{P}_{\inf}$ replaced by $\mathbb{P}_V$ and $\mathbb{P}_{V, \inf}$.
\end{proof}

\end{document}